\documentclass[11pt]{amsart}
\usepackage[T1]{fontenc}
\usepackage{amsmath,amssymb,amsthm}
\usepackage[margin=1in]{geometry}
\usepackage{tikz}
\usetikzlibrary{arrows.meta,decorations.markings}
\usepackage{hyperref, bbm}
\hypersetup{colorlinks=true,linkcolor=blue,citecolor=blue,urlcolor=blue}

\newtheorem{theorem}{Theorem}[section]
\newtheorem{proposition}[theorem]{Proposition}
\newtheorem{corollary}[theorem]{Corollary}
\newtheorem{lemma}[theorem]{Lemma}
\theoremstyle{definition}

\theoremstyle{remark}
\newtheorem{remark}[theorem]{Remark}

\newcommand{\hyp}{\mathrm{hyp}}
\newcommand{\shyp}{\mathrm{shyp}}
\newcommand{\can}{\mathrm{can}}
\newcommand{\Fal}{\mathrm{Fal}}
\newcommand{\vol}{\mathrm{vol}}
\newcommand{\sys}{\mathrm{sys}}
\newcommand{\InjRad}{\mathrm{inj}}
\newcommand{\Trd}{\mathrm{Trd}}
\newcommand{\Nrd}{\mathrm{Nrd}}
\newcommand{\HTrK}{\mathrm{HTrK}}
\newcommand{\HK}{\mathrm{HK}}

\title[Asymptotics for Faltings's delta function]{Deterministic and probabilistic asymptotics for
Faltings's delta function}
\author[Jay Jorgenson]{Jay Jorgenson\textsuperscript{$\ast$}}
\address{Department of Mathematics, The City College of New York, Convent Avenue at 138th Street,
New York, NY 10031, U.S.A.}
\email{jjorgenson@mindspring.com}
\author[J\"urg Kramer]{J\"urg Kramer\textsuperscript{$\dagger$}}
\address{Institut f\"ur Mathematik, Humboldt-Universit\"at zu Berlin, Unter den Linden 6, D-10099 Berlin, Germany}
\email{kramer@math.hu-berlin.de}
\author{Lejla Smajlovi\'c}
\address{Department of Mathematics and Computer Sciences, University of Sarajevo, Zmaja od Bosne 35,
71 000 Sarajevo, Bosnia and Herzegovina}
\email{lejlas@pmf.unsa.ba}
\author{Polyxeni Spilioti}
\address{Fakult\"at f\"ur Mathematik und Informatik, FernUniversit\"at in Hagen, Universit\"atsstra\ss e 11,
58097 Hagen, Germany}
\email{polyxeni.spilioti@fernuni-hagen.de}
\date{\today}

\begin{document}

\begin{abstract}
We prove that the Faltings's delta function $\delta_\Fal(X)$ satisfies the asymptotic expansion $\delta_\Fal(X)=
Ag_X+o(g_X)$, with an explicit constant $A$, for any sequence of compact hyperbolic Riemann surfaces of 
genus $g_X\to\infty$ with a uniform spectral gap, a uniform lower bound on the systole, and Benjamini--Schramm 
convergence to the hyperbolic plane. The same asymptotic holds for congruence towers of Shimura curves, and 
in probability for random covers of a fixed surface, for Weil--Petersson random surfaces, and for Brooks--Makover 
sequences. For Weil--Petersson random surfaces we also obtain a power-saving in the error term. By comparing 
the uniformizing metric of a compactified modular curve $X$ with the hyperbolic metric of the open curve $Y=
\Gamma\backslash\mathbb H$, we prove $\delta_\Fal(X)=Ag_X+O_\epsilon(g_X\,N^{-1/64+\epsilon})$ uniformly 
for all congruence subgroups $\Gamma\subseteq\Gamma_0(N)$, including those defining $X_0(N)$, $X_1(N)$,
and $X(N)$.
\end{abstract}

\maketitle
{\renewcommand{\thefootnote}{\fnsymbol{footnote}}%
\footnotetext[1]{J.J.\ acknowledges grant support from PSC-CUNY Awards 65400-00-53 and 65400-00-55, which 
are jointly funded by the Professional Staff Congress and The City University of New York.}}
{\renewcommand{\thefootnote}{\fnsymbol{footnote}}%
\footnotetext[2]{J.K.\ acknowledges funding by the Deutsche Forschungsgemeinschaft (DFG, German Research 
Foundation) under Germany's Excellence Strategy -- The Berlin Mathematics Research Center MATH+ (EXC-2046/2, 
project ID: 390685689).}}

\section{Introduction and main results}\label{sec:intro}

\subsection{Background}\label{sec:intro-main}
Faltings's delta function $\delta_\Fal(X)$ of a compact Riemann surface $X$ was introduced in~\cite{Fal84} as the 
archimedean contribution to the arithmetic Noether formula. It has since been studied from several points of view: 
Its asymptotics under degeneration~\cite{Jor1990,Wen1991,dJ2019,Fal2021}, explicit formulas in low genus and for 
hyperelliptic curves~\cite{Bost1987,Wil2017}, and explicit bounds in terms of hyperbolic geometry~\cite{JK2009,JK2014,Avd2021}. 
In this paper we study its size for surfaces of large genus.

For a compact Riemann surface $X$ of genus $g_X>1$ with its hyperbolic metric, Faltings's delta function can be 
expressed exactly in terms of hyperbolic heat kernels by the formula of~\cite{JK2006c,JK2009} as
\begin{equation}
\label{eq:intro-exact}
\delta_\Fal(X)=2\pi\Big(1-\frac1{g_X}\Big)I(X)\;-\;6\log Z_X'(1)\;+\;2c_X\;+\;C(g_X),
\end{equation}
where
\begin{align*}
C(g_X)={}&2g_X\big(-24\zeta_{\mathbb Q}'(-1)-4\log\pi+\log2+2\big)+6\log(4\pi(g_X-1)) \\
&+48\zeta_{\mathbb Q}'(-1)+6\log(2\pi)-2\log4-6,
\end{align*}
$Z_X$ is the Selberg zeta function, $c_X$ is the constant term in the Laurent series expansion of  $Z_X'/Z_X$ at $s=1$, 
and $I(X)$ is the Dirichlet energy of a function $F$ built from the hyperbolic heat kernel. See Proposition~\ref{prop:JK}(2) 
below. For finite covers of a fixed surface with a uniform spectral gap, \eqref{eq:intro-exact} was used in~\cite[Cor.~4.6]{JK2009} 
to prove $\delta_\Fal(X_n)=O(g_{X_n})$. The purpose of this paper is to show that each of the three non-explicit terms 
in~\eqref{eq:intro-exact} is $o(g_{X_n})$ under geometric hypotheses. These are satisfied by congruence towers of Shimura 
curves, by the compactified modular curves, and, with probability tending to one or arbitrarily close to one, by random 
covers of a fixed surface, by Weil--Petersson random surfaces and, in probability by Brooks--Makover surfaces.

\subsection{Main result}\label{sec:main-result}
For a compact hyperbolic Riemann surface $X$ of genus $g_X>1$, let $\mu_\hyp$ denote the hyperbolic area form, 
so that $\vol(X)=4\pi(g_X-1)$, and let $\mu_\shyp=\mu_\hyp/\vol(X)$ be the scaled hyperbolic form of total mass one. 
Let $\Delta$ be the hyperbolic Laplacian and $\lambda_1(X)$ its smallest non-zero eigenvalue. The systole $\sys(X)$ 
is the length of the shortest closed geodesic on $X$. For $x\in X$, the injectivity radius $\InjRad_X(x)$ is the largest 
$r$ such that the open ball of radius $r$ about $x$ is isometric to a ball in $\mathbb H$. Equivalently, it is half the length 
of the shortest non-contractible geodesic loop based at $x$. In particular, $\InjRad_X(x)\ge\frac12\sys(X)$ for all
$x$.

Let $\{X_n\}$ be a sequence of compact hyperbolic surfaces with $g_{X_n}\to\infty$. We consider the following 
conditions.
\begin{itemize}
\item[(H1)] 
\textbf{Uniform spectral gap.} There is $c_0>0$ with $\lambda_1(X_n)\ge c_0$ for all $n$.
\item[(H2)] \textbf{Uniform discreteness.} 
There is $\rho_0>0$ with $\sys(X_n)\ge2\rho_0$ for all $n$. Equivalently, $\InjRad_{X_n}(x)\ge\rho_0$ for all $n$ and 
all $x\in X_n$.
\item[(BS)] 
\textbf{Benjamini--Schramm convergence to $\mathbb H$.} For every $R>0$, we have
$$
\nu_{X_n}(R):=\vol(\{x\in X_n:\InjRad_{X_n}(x)<R\})/\vol(X_{n})\longrightarrow 0\qquad(n\to\infty).
$$
\item[(NCG)] 
\textbf{Bound on the number of closed geodesics.} For given $C>0$, $R>0$, and $\kappa\in(0,1)$, we say that 
hypothesis $\mathcal{H}(C,R,\kappa)$ holds true if
$$
G_{X_n}(R):=|\{[\gamma]:\gamma\in\Gamma_n,\gamma\text{ hyperbolic},\,\ell(\gamma)\leq R\}|\leq C\,\vol(X_n)^
\kappa.
$$
\end{itemize}
Here, we assume that $X_{n}=\Gamma_n\backslash\mathbb H$ with $\Gamma_n$ a cocompact and torsion-free 
subgroup of $\mathrm{PSL}_2(\mathbb R)$, the quantity $[\gamma]$ denotes the $\Gamma_n$-conjugacy class 
of $\gamma$, and $\ell(\gamma)$ is the length of the closed geodesic determined by the fixed points of $\gamma$.

If $\sys(X_n)\to\infty$ then (H2) and (BS) both hold, since then $\nu_{X_n}(R)=0$ as soon as $\sys(X_n)\ge 2R$.

The hypothesis (NCG) is assumed in~\cite{Naud2023} where it was proved that it is fulfilled by a ``typical'' compact 
Riemannian surface for all large enough $L$ with probability one.

\begin{theorem}\label{thm:main}
Let $\{X_n\}$ satisfy \textup{(H1)}, \textup{(H2)}, and \textup{(BS)}. Then,
$$
\log Z'_{X_n}(1)=o(g_{X_n}),\qquad c_{X_n}=o(g_{X_n}),\qquad 0\le I(X_n)=o(g_{X_n}),
$$
and consequently
$$
\delta_\Fal(X_n)=A\,g_{X_n}+o(g_{X_n}),\qquad A=-48\zeta_{\mathbb Q}'(-1)-8\log\pi+2\log2+4.
$$
\end{theorem}

The bounds for $\log Z'_{X_n}(1)$, $c_{X_n}$, and $I(X_n)$ are Propositions~\ref{prop:logZ}, \ref{prop:cX}, 
and~\ref{prop:I}. The first two rest on a heat kernel estimate (Section~\ref{sec:heat}), and the third on an 
elementary sub-mean-value bound for the Bergman kernel of holomorphic $1$-forms (Section~\ref{sec:I}). 
All three bounds are explicit in terms of $c_0$, $\rho_0$, and the proportion of the thin part. Consequently,
Theorem~\ref{thm:main} has a uniform version (Theorem~\ref{thm:uniform}). For a compact hyperbolic surface 
$X=\Gamma\backslash\mathbb H$, put 
\begin{align}
\label{nuXR}
\nu_X(R)&:=\vol(\{x\in X:\InjRad_X(x)<R\})/\vol(X), \\
\label{GG2R}
G_X(R)&:=|\{[\gamma]:\gamma\in\Gamma,\gamma\text{ hyperbolic},\,\ell(\gamma)\leq R\}|.
\end{align}
Then, for every $\eta>0$, $c_0>0$, and $\rho_0>0$, there exist $R\ge\rho_0$, $\epsilon>0$, and $g_0>1$ 
such that every compact hyperbolic surface $X$ of genus $g_X\ge g_0$ with $\lambda_1(X)\ge c_0$, $\sys(X)
\ge 2\rho_0$, and $\nu_X(R)\le\epsilon$ satisfies $|\delta_\Fal(X)-Ag_X|\le\eta g_X$.

In Lemma~\ref{lem: upper bound NU} below we prove that for every $R\ge\rho_0$, we have the inequality
\begin{equation}\label{eq:uppernu}
\nu_{X_n}(R)\leq 4R\sqrt{\frac{\sinh^2 R}{\sinh^2\rho_0}-1}\cdot\,\frac{G_{X_n}(2R)}{\vol(X_n)},
\end{equation}
which yields another uniform version of Theorem~\ref{thm:main}, namely the statement that for every $\eta
>0$, $c_0>0$, and $\rho_0>0$, there exist $R\ge\rho_0$, $\tilde\epsilon>0$, and $g_0>1$ such that every 
compact hyperbolic surface $X$ of genus $g_X\ge g_0$ with $\lambda_1(X)\ge c_0$, $\sys(X)\ge 2\rho_0$, 
and $G_X(2R)/\vol(X)\le\tilde\epsilon$ satisfies $|\delta_\Fal(X)-Ag_X|\le\eta g_X$, see Corollary~\ref{cor:uniform 
version}.

\subsection{Applications of the main theorem}\label{sec:instances}
We have three instances where the conditions (H1), (H2), and (BS) are fulfilled. Let us list them now.

\subsubsection{Congruence towers of Shimura curves}\label{sec:shimura-intro}
Let $\mathcal D$ be a division quaternion algebra over $\mathbb Q$ that is split at $\infty$, let $\mathcal O$ 
be a maximal order, $\mathcal O^1$ its group of units of reduced norm one, and for an integer $N\ge3$ let
$$
\Gamma_{\mathcal D}(N):=\{\gamma\in\mathcal O^1:\gamma-1\in N\mathcal O\},\qquad X_N:=
\Gamma_{\mathcal D}(N)\backslash\mathbb H,
$$
via a fixed isomorphism $\mathcal D\otimes_{\mathbb Q}\mathbb R\cong M_2(\mathbb R)$. Since
$\mathcal D$ is a division algebra, $\mathcal O^1$ is a cocompact Fuchsian group~\cite{GGPS1969}, 
\cite[Ch.~9]{Shi71}, and $X_N$ is a compact Riemann surface. The curves $X_N$ are the Shimura curves 
of level $N$ attached to $\mathcal D$~\cite{Shi67,Shi71}. They are the compact analogues of the modular 
curves $X(N)$.

\begin{theorem}\label{thm:congruence}
For every $N\ge 3$, the following hold.
\begin{enumerate}
\item 
The systole satisfies $\sys(X_N)\ge 4\log N-2\log\tfrac32$.
\item 
The smallest non-zero eigenvalue satisfies $\lambda_1(X_N)\ge\frac{975}{4096}$.
\item 
The energy term satisfies
$$
0\le I(X_N)\le\frac{18\cdot 4096}{975\,\pi}\cdot\frac{g_{X_N}}{N^2}<25\,\frac{g_{X_N}}{N^2},
$$
and since $g_{X_N}\ll_{\mathcal D}N^3\log\log N$, we have $I(X_N)\ll_{\mathcal D,\epsilon}g_{X_N}^
{1/3+\epsilon}$.
\end{enumerate}
In particular $\{X_N\}$ satisfies \textup{(H1)}, \textup{(H2)}, and \textup{(BS)}, and
$$
\delta_\Fal(X_N)=A\,g_{X_N}+o(g_{X_N})\qquad(N\to\infty).
$$
\end{theorem}

\subsubsection{Random surfaces}\label{sec:random-intro}
Theorem~\ref{thm:uniform}, the uniform version of Theorem~\ref{thm:main}, applies to random surfaces. 
For random covers its hypotheses hold with probability tending to one.

\begin{theorem}\label{thm:random}
In each of the following three models of random compact hyperbolic surfaces, the asymptotic $\delta_\Fal=
Ag+o(g)$ holds in probability:
\begin{enumerate}
\item 
Let $X_0$ be a compact hyperbolic surface of genus $g_{X_0}\ge 2$ and let $X_n$ be the uniformly random 
degree-$n$ cover of $X_0$, of genus $g_{X_n}=n(g_{X_0}-1)+1$. Then, we have
$$
\frac{\delta_\Fal(X_n)}{g_{X_n}}\longrightarrow A\qquad\text{in probability as }n\to\infty.
$$
\item 
Let $X_g$ be a random point of the moduli space $\mathcal M_g$ with respect to the normalized Weil--Petersson 
volume. Then, we have
$$
\frac{\delta_\Fal(X_g)}{g}\longrightarrow A\qquad\text{in probability as }g\to\infty,
$$
and moreover for any $\epsilon'>0$ small
$$
\delta_\Fal(X_g)=A\,g+O_{\mathbb P}\big(g^{1-1/13+\epsilon'}\big).
$$
\item 
Let $\{S_n^C\}$ be a Brooks--Makover sequence of compact hyperbolic surfaces of genus $g_n\ge 2$, as 
constructed in~\cite{BM04}. Then, we have
$$
\frac{\delta_\Fal(S_n^C)}{g_n}\longrightarrow A\qquad\text{in probability as }n\to\infty.
$$
\end{enumerate}
\end{theorem}
In Theorem~\ref{thm: BM rate} below we show that a power-saving also holds in the Brooks--Makover model, 
provided that the expected number of closed geodesics of length at most $R$ on $S_n^C$ grows at most like 
$R^ae^{\gamma R}$ with $R$ up to a suitable multiple of $\log n$; here, $a\ge 0$ and $\gamma\ge 1$ are 
suitable constants. In that case, we have for every $\epsilon'>0$ 
$$
\delta_\Fal(S_n^C)=A\,g_n+O_{\mathbb P_n}\big(g_n^{1-\frac1{8\gamma+1}+\epsilon'}\big).
$$
Heuristically, in view of the prime geodesic theorem, one expects $a=-1$ and $\gamma=1$, which would give 
the power-saving $\frac19$.

Part (1) of Theorem~\ref{thm:random} concerns random covers of a fixed surface, part (2) concerns 
Weil--Petersson random surfaces, while part (3) concerns random surfaces constructed using 
compactification of triangles stemming from $3$-regular graphs. Probability spaces and probability 
measures in the three models above are different. We briefly describe these below.

A degree-$n$ cover of $X_0$ is determined, up to relabelling of the sheets, by a monodromy homomorphism 
$\varphi\colon\pi_1(X_0)\to S_n$, so the sample space is the finite set $\mathrm{Hom}(\pi_1(X_0),S_n)$. 
The probability measure, as defined in~\cite{LS2004}, is the uniform probability measure on this set (actually 
restricted to the connected (transitive) covers, which carry probability $1-o(1)$). The cover $X_n$ has the 
pull-back hyperbolic metric, and its genus $g_{X_n}=n(g_{X_0}-1)+1$ is deterministic.

In part (2), the sample space is the moduli space $\mathcal M_g$ of compact hyperbolic surfaces of fixed 
genus $g\ge2$, which is a continuous orbifold carrying the Weil--Petersson symplectic form $\omega_{\mathrm
{WP}}$ (see~\cite{Wo83}). Its volume form $\omega_{\mathrm{WP}}^{3g-3}/(3g-3)!$ has finite total mass $V_
g$, and the random surface $X_g$ is distributed according to the normalized measure $\mathbb P=\mathbb 
P_g=\mathrm{Vol}_{\mathrm{WP}}/V_g$. A statement $Z_g=O_{\mathbb P}(a_g)$ means that for every 
$\epsilon>0$ there are $C_\epsilon$ and $g_\epsilon$ with $\mathbb P(|Z_g|>C_\epsilon a_g)\le\epsilon$ 
for $g\ge g_\epsilon$. The power-saving statement of (2) is proved in Theorem~\ref{thm:WP-rate}. In the 
Weil--Petersson model the systole is not bounded below with high probability: by~\cite{MP2019}, the number 
of closed geodesics of length at most $\epsilon$ converges to a Poisson variable whose mean is of order 
$\epsilon^2$, so the probability that $\sys(X_g)<\epsilon$ tends to a positive limit for every fixed $\epsilon
>0$. This does not affect convergence in probability, because the probability that $\sys(X_g)<2\rho_0$ tends 
to zero as $\rho_0\to0$, uniformly in $g$ (see Subsection~\ref{sec:random}).

In part (3) the sample space is a finite set of oriented $3$-regular graphs $(G_n,\mathcal O)$ with $2n$ 
vertices, from each of which one glues ideal hyperbolic triangles to obtain a cusped surface $S_n^O(G_n,
\mathcal O)$ and its conformal compactification $S_n^C(G_n,\mathcal O)$ with its uniformizing metric
\cite{BM04}. The probability measure $\mathbb P_n$ is the uniform measure coming from the random 
regular graph model of Bollob\'as~\cite{Bo80} (equivalently, a uniformly random pairing of the $6n$ sides 
of the triangles), conditioned on connectedness (which carries probability $1-o(1)$). An event in this space 
is a subset of the set of oriented $3$-regular graphs $(G_n,\mathcal O)$ with $2n$ vertices. Here the 
genus $g_n$ is random, yet $g_n\sim n/2$, as $n\to\infty$ (see~\cite{Ga06, BCP19}). As mentioned 
above, the corresponding power-saving result is proven in Theorem~\ref{thm: BM rate}.

\subsubsection{Modular curves}
Faltings's delta function of a compact Riemann surface is computed with the hyperbolic metric that 
uniformizes the \emph{compact} surface. For a modular curve $X=\Gamma\backslash\mathbb H^*$ 
this is not the metric of the open orbifold $Y=\Gamma\backslash\mathbb H$, which has cusps and 
elliptic points. It is the metric of the compact Riemann surface obtained by adding the cusps and 
reuniformizing at the cusps and elliptic points. This is the metric used for $X_0(N)$ in~\cite[\S5]{JK2009}, 
and Theorem~\ref{thm:main} applies to it as it stands. The work is to verify (H1), (H2), and (BS) for the 
reuniformized metric, which we do in Sections~\ref{sec:filling} and~\ref{sec:modular} by comparing it with 
the metric of $Y$ away from the cusps and elliptic points (Theorem~\ref{thm:filling}).

\begin{theorem}\label{thm:modular}
Let $X(N)$ and $X_0(N)$ be the compactified modular curves with their uniformizing hyperbolic metrics. 
As $N\to\infty$, we have
$$
\delta_\Fal(X(N))=A\,g_{X(N)}+o(g_{X(N)})\qquad\text{and}\qquad\delta_\Fal(X_0(N))=A\,g_{X_0(N)}+
o(g_{X_0(N)}).
$$
Moreover, the error terms are power-savings: for every $\epsilon>0$, we have
$$
\delta_\Fal(X(N))=A\,g_{X(N)}+O_\epsilon\big(g_{X(N)}^{1-1/66+\epsilon}\big)\qquad\text{and}\qquad
\delta_\Fal(X_0(N))=A\,g_{X_0(N)}+O_\epsilon\big(g_{X_0(N)}^{1-1/64+\epsilon}\big).
$$
More generally, uniformly for all congruence subgroups $\Gamma\subseteq\Gamma_0(N)$, including
$\Gamma_1(N)$, we have
$$
\delta_\Fal(X)=A\,g_X+O_\epsilon\big(g_X\,N^{-1/64+\epsilon}\big).
$$
\end{theorem}

The power-savings are proved in Theorem~\ref{thm:power-saving} and Corollary~\ref{cor:explicit-exponents}, 
and the statement for congruence subgroups of $\Gamma_0(N)$ in Theorem~\ref{thm:subgroups-power}.

For $X_0(N)$ the key geometric input is that, although the cusp $\infty$ of $Y_0(N)$ has width $1$, every 
cusp of $Y_0(N)$ has an embedded horocycle of length $\sqrt N$, and these can be chosen pairwise 
disjoint (Lemma~\ref{lem:X0-horoballs}). In addition, the elliptic points of $Y_0(N)$ separate from one 
another and from the cusps as $N\to\infty$
(Lemma~\ref{lem:X0-elliptic}).

\subsection{Comparison with other results}\label{sec:comparison}
Theorem~\ref{thm:main} differs from the approach through covers in~\cite{JK2009} in two respects. First, 
in~\cite{JK2009} the surfaces $X_n$ are finite covers of a fixed surface $X_0$, and the three terms 
in~\eqref{eq:intro-exact} are bounded using the sup-norm of $\mu_\can/\mu_\shyp$, the error term in 
the prime geodesic theorem, and the number of short closed geodesics, each of which is controlled 
through the covering in terms of $X_0$. This yields $\delta_\Fal(X_n)=O(g_{X_n})$. Here the hypotheses 
(H1), (H2), and (BS) are intrinsic to each $X_n$, so no common base surface is needed. This is what 
allows us to treat Weil--Petersson random surfaces and the compactified modular curves, which are not 
unramified covers of a fixed surface. Second, (BS) makes all three terms $o(g_{X_n})$ rather than 
$O(g_{X_n})$: the heat trace terms are controlled by the proportion of the thin part rather than by the 
prime geodesic theorem, and the energy term by a bound for the Bergman kernel in terms of the injectivity 
radius rather than by the sup-norm of $\mu_\can/\mu_\shyp$. This is what identifies the leading term 
$Ag_{X_n}$. Without (BS), the same arguments recover the bound $\delta_\Fal(X_n)=O(g_{X_n})$ of 
\cite{JK2009} with explicit constants (Remark~\ref{rem:noBS}).

For the modular curves, Section~\ref{sec:filling} plays the role of the net of curves in~\cite[\S5]{JK2009}. 
Instead of controlling the compactified curves through covering relations between curves of different 
levels, we compare each compactified curve directly with its own open curve. This gives uniform control 
for arbitrary families of congruence subgroups, and it is fine enough to yield the asymptotic $Ag+o(g)$ 
and the power-savings of Theorem~\ref{thm:modular}.

By the formula of \cite{Sar1987},
$$
\log\det\nolimits^*\Delta_\hyp=\log Z_X'(1)+(g_X-1)\big(4\zeta_{\mathbb Q}'(-1)-\tfrac12+\log2\pi\big),
$$
the bound $\log Z'_{X_n}(1)=o(g_{X_n})$ in Theorem~\ref{thm:main} is equivalent to the limit
$$
\lim_{n\to\infty}\frac{2\pi\log\det^*\Delta_{X_n}}{\vol(X_n)}=2\zeta_{\mathbb Q}'(-1)+\log\sqrt{2\pi}-\tfrac14,
$$
which was proved in~\cite{Naud2023} under a power-saving bound on the number of short closed
geodesics. See also~\cite{JSS2026}. We give an independent heat kernel proof under (BS) in
Proposition~\ref{prop:logZ}, because its explicit form is needed for the power-saving results of
Section~\ref{sec:power-saving}.

\subsection{Outline of the paper}\label{sec:outline}
In Section~\ref{sec:prelim} we fix notation, recall the hyperbolic heat kernel together with an upper 
bound for it, and state the expression for $\delta_\Fal$ in terms of hyperbolic geometry
(Proposition~\ref{prop:JK}). We also prove the heat kernel estimates on which the rest of the paper
relies. In Section~\ref{sec:estimates} we bound the three non-explicit terms in that expression:
$\log Z_X'(1)$ and $c_X$ via the heat trace, and the energy term $I(X)$ via a bound for the Bergman
kernel in terms of the injectivity radius. Section~\ref{sec:proofs} contains the proofs of
Theorem~\ref{thm:main} and its uniform version, and of Theorems~\ref{thm:congruence}
and~\ref{thm:random}. In Section~\ref{sec:filling} we compare the uniformizing metric of a
compactified modular curve, reuniformized at the cusps and elliptic points, with the hyperbolic 
metric of the open curve, using explicit model metrics near these points, and we transfer the 
spectral gap, the systole bound and Benjamini--Schramm convergence from the open to the 
compact curve. Section~\ref{sec:modular} applies this to $X(N)$, to $X_0(N)$, and to all 
congruence subgroups of $\Gamma_0(N)$, proving Theorem~\ref{thm:modular}. Finally, in 
Section~\ref{sec:power-saving} we make the estimates quantitative and obtain power-savings 
in the error term for the modular curves and for Weil--Petersson random surfaces. In the 
companion paper~\cite{JKSS2} we use these results to determine the self-intersection of the 
relative dualizing sheaf of $X_0(N)$ and the Faltings height of its Jacobian up to an error $o(g)$.

\section{Preliminaries: the heat kernel formula for $\delta_\Fal$ and heat kernel estimates}\label{sec:prelim}

\subsection{Setup and notation}\label{sec:setup}
Throughout the paper, $C$ denotes an absolute constant, which may change from place to place. When a 
constant depends on parameters, this is indicated, as in $C(\rho_0)$ or $C_\epsilon$.

Let $\Gamma\subset\mathrm{PSL}_2(\mathbb R)$ be cocompact and torsion-free and $X=\Gamma\backslash
\mathbb H$ of genus $g=g_X>1$. We write $\mu_\hyp$ for the hyperbolic area form, $\vol(X)=4\pi(g-1)$, and 
$\mu_\shyp=\mu_\hyp/\vol(X)$. The hyperbolic Laplacian $\Delta$ is taken non-negative, with eigenvalues 
$0=\lambda_0<\lambda_1\le\lambda_2\le\ldots$, where we also write $\lambda_1(X)=\lambda_1$, and an
orthonormal eigenbasis $\{\phi_k\}$ of $L^2(X,\mu_\hyp)$. For $x\in X$ with lift $\tilde x\in\mathbb H$, we 
write $r_\gamma(x)=d(\tilde x,\gamma\tilde x)$ and $\InjRad_X(x)=\frac12\min_{\gamma\ne1}r_\gamma(x)$. 
Since $r_\gamma(x)$ is at least the translation length of $\gamma$, $\InjRad_X(x)\ge\frac12\sys(X)$ for all $x$.

For $\gamma\in\Gamma$ hyperbolic, we denote by $N(\gamma)=e^{\ell(\gamma)}$ the norm of the element 
$\gamma$, where $\ell(\gamma)$ is the length of the geodesic determined by the fixed points of $\gamma$.

We emphasize that $\Gamma$ is always the uniformizing group of the compact Riemann surface $X$. This 
matters for the modular curves, where $\Gamma$ is not the congruence subgroup defining the curve. See the 
beginning of Section~\ref{sec:filling}. Sections~\ref{sec:prelim}--\ref{sec:proofs} apply to this $\Gamma$.

\subsection{Geometric lemmas}
In this subsection we prove two geometric lemmas related to the count of hyperbolic elements of $\Gamma$ 
with certain properties. We assume that $X$ satisfies $\sys(X)\ge2\rho_0$.

\begin{lemma}\label{lem:count}
For every $x\in X$ and $r\ge0$,
$$
|\{\gamma\in\Gamma:r_\gamma(x)<r\}|\le\frac{\cosh(r+\rho_0)-1}{\cosh\rho_0-1}\le C_{\rho_0}e^{r},\qquad 
C_{\rho_0}:=\frac{e^{\rho_0}}{2(\cosh\rho_0-1)}.
$$
\end{lemma}
\begin{proof}
For $\gamma\ne\delta$ we have
$$
d(\gamma\tilde x,\delta\tilde x)=r_{\gamma^{-1}\delta}(x)\ge\sys(X)\ge2\rho_0,
$$
so the hyperbolic balls $B(\gamma\tilde x,\rho_0)$ centered at the various translates $\gamma\tilde x$ of radius 
$\rho_0$ are pairwise disjoint. Therefore, the translates $\gamma\tilde x$ satisfying $r_\gamma(x)<r$ lie in the 
balls $B(\tilde x,r+\rho_0)$. The claim follows by comparing areas, using $\mathrm{area}\,B(s)=2\pi(\cosh s-1)$.
\end{proof}

\begin{lemma}\label{lem: upper bound NU}
For every $R\ge\rho_0$, we have
\begin{equation}\label{eq:upperBoundNU}
\nu_X(R)\le 4R\sqrt{\frac{\sinh^2 R}{\sinh^2\rho_0}-1}\cdot\frac{G_X(2R)}{\mathrm{vol}(X)},
\end{equation}
where $\nu_X(R)$ and $G_X(2R)$ are defined by~\eqref{nuXR} and~\eqref{GG2R}, respectively.
\end{lemma}
\begin{proof}
If $x$ is such that $\InjRad_{X}(x)<R$, then there is a hyperbolic element $\gamma\in\Gamma$ such that $\tilde x$
satisfies $d(\tilde x,\gamma\tilde x)<2R$, which also gives $\ell(\gamma)<2R$. Therefore, the $R$-thin part $\{x\in 
X:\InjRad_{X}(x)<R\}$ is covered by the images of the corresponding cyclic tubes  $T_R(\gamma):=\{\langle
\gamma\rangle\tilde x:d(\tilde{x},\gamma\tilde{x})<2R\}\subset C_\gamma$, where $C_\gamma:=\langle\gamma
\rangle\backslash\mathbb{H}$ is the cyclic cylinder, parametrized by the $\Gamma$-conjugacy classes $[\gamma]$ 
of hyperbolic elements $\gamma\in\Gamma$. The area of the image of each $T_R(\gamma)$ is at most its area 
in $C_\gamma$ (note that these images are not necessarily disjoint). Hence, we get
$$
\vol(X)\nu_X(R)\leq\sum_{\substack{[\gamma]:\,\gamma\in\Gamma,\,\gamma\text{ hyp.}\\\ell(\gamma)<2R}}\vol_{C_
{\gamma}}(T_R(\gamma)).
$$
Using Fermi coordinates $(t,s)$ about the axes of $\gamma$, with $t$ the signed distance to $\gamma$ and $s
\in\mathbb R/\ell(\gamma)\mathbb Z$ the arc length along $\gamma$, and the fact that $d(\tilde x,\gamma\tilde 
x)<2R$ is equivalent to
$$
|t|<\ell_R(\gamma):=\operatorname{arccosh}\bigg(\frac{\sinh R}{\sinh(\ell(\gamma)/2)}\bigg),
$$
we arrive at
$$
\vol_{C_{\gamma}}(T_R(\gamma))=\int\limits_0^{\ell(\gamma)}\int\limits_{-\ell_R(\gamma)}^{\ell_R(\gamma)}
\cosh t\,dt\,ds=2\ell(\gamma)\sinh\ell_R(\gamma).
$$
After an elementary calculation, we get
$$
\vol(X)\nu_X(R)\leq\sum_{\substack{[\gamma]:\,\gamma\in\Gamma,\,\gamma\text{ hyp.}\\\ell(\gamma)<2R}}2\ell
(\gamma)\sqrt{\frac{\sinh^2 R}{\sinh^2(\ell(\gamma)/2)}-1}.
$$
Recalling $\ell(\gamma)<2R$ and $\sys(X)\ge 2\rho_0$, the latter inequality yields the claim~\eqref{eq:upperBoundNU}.
\end{proof}

\subsection{Heat kernels}\label{sec:heatkernels}
Let $K_{\mathbb H}(t;r)$ be the heat kernel of $\mathbb H$ as a function of $t>0$ and the hyperbolic distance 
$r\ge 0$. It is given by the classical formula (see~\cite{Cha84})
\begin{equation}\label{eq:KH-formula}
K_{\mathbb H}(t;r)=\frac{\sqrt2\,e^{-t/4}}{(4\pi t)^{3/2}}\int_r^\infty\frac{u\,e^{-u^2/(4t)}}{\sqrt{\cosh u-\cosh r}}\,du .
\end{equation}

\begin{lemma}\label{lem:DM}
There is an absolute constant $C_0$ such that
\begin{equation}\label{eq:DM}
K_{\mathbb H}(t;r)\le C_0\,t^{-1}(1+r)\exp\!\Big(-\frac t4-\frac r2-\frac{r^2}{4t}\Big)\qquad(t>0,r\ge 0).
\end{equation}
\end{lemma}
\begin{proof}
Put
$$
\mathcal J(t;r):=\int_r^\infty\frac{u\,e^{-u^2/(4t)}}{\sqrt{\cosh u-\cosh r}}\,du,\qquad\text{so that}\qquad K_{\mathbb 
H}(t;r)=\frac{\sqrt2\,e^{-t/4}}{(4\pi t)^{3/2}}\,\mathcal J(t;r).
$$
We first consider the case $r\le 1$. Since
$$
\cosh u-\cosh r=\int_r^u\sinh x\,dx\ge\tfrac12(u^2-r^2),
$$
the part of $\mathcal J$ with $u\le 2$ is at most
$$
\sqrt2\int_r^\infty\frac{u\,e^{-u^2/(4t)}}{\sqrt{u^2-r^2}}\,du=\sqrt2\,e^{-r^2/(4t)}\sqrt{\pi t},
$$
by the substitution $w=u^2-r^2$. For $u\ge 2$ we have
$$
\cosh u-\cosh r\ge\cosh u-\cosh1\ge\tfrac14e^u\qquad\text{and}\qquad u^2-r^2\ge 3,
$$
so that this part is at most
$$
2e^{-r^2/(4t)}e^{-3/(4t)}\int_2^\infty ue^{-u/2}\,du\le Ce^{-r^2/(4t)}e^{-3/(4t)}.
$$
Hence
$$
K_{\mathbb H}(t;r)\le Ce^{-t/4-r^2/(4t)}\,t^{-3/2}\big(t^{1/2}+e^{-3/(4t)}\big)\le Ct^{-1}e^{-t/4-r^2/(4t)},
$$
since $t^{-1/2}e^{-3/(4t)}$ is bounded. As $e^{-r/2}\ge e^{-1/2}$, this gives \eqref{eq:DM}.

We now consider the case $r\ge 1$. Write $u=r+s$ with $s>0$. Then, we have
$$
\cosh u-\cosh r=2\sinh\Big(r+\frac s2\Big)\sinh\frac s2 .
$$
We bound the two factors from below. Since $r+\frac s2\ge 1$ and $\sinh x=\frac12e^x(1-e^{-2x})$,
$$
\sinh\Big(r+\frac s2\Big)\ge\frac{1-e^{-2}}2\,e^{r+s/2}.
$$
For the second factor we use
$$
\sinh\frac s2\ge\frac s2\quad\text{for }0<s\le 2,\qquad\sinh\frac s2\ge\frac14\,e^{s/2}\quad\text{for }s>2,
$$
the latter because $\sinh\frac s2\ge\frac12e^{s/2}(1-e^{-2})\ge\frac14e^{s/2}$ for $s\ge2$. Combining
the two bounds, for $0<s\le 2$, gives
$$
(\cosh u-\cosh r)^{-1/2}\le\Big((1-e^{-2})\,e^{r+s/2}\,\frac s2\Big)^{-1/2}=C\,e^{-r/2}\,e^{-s/4}\,s^{-1/2},
$$
and for $s>2$,
$$
(\cosh u-\cosh r)^{-1/2}\le\Big((1-e^{-2})\,e^{r+s/2}\,\frac14e^{s/2}\Big)^{-1/2}=C\,e^{-r/2}\,e^{-s/2}.
$$
Hence
$$
(\cosh u-\cosh r)^{-1/2}\le Ce^{-r/2}\psi(s),\qquad\psi(s):=\begin{cases}e^{-s/4}s^{-1/2},&0<s\le 2,\\ 
e^{-s/2},&s>2.\end{cases}
$$
The function $\psi$ has two properties that we use. First, $\psi(s)\le Cs^{-1/2}$ for all $s>0$, since 
$s^{1/2}e^{-s/2}$ is bounded. Second,
$$
\int_0^\infty(1+s)\,\psi(s)\,ds\le\int_0^2(1+s)\,s^{-1/2}\,ds+\int_2^\infty(1+s)\,e^{-s/2}\,ds<\infty.
$$
Next, $u^2=r^2+2rs+s^2$, so $e^{-u^2/(4t)}=e^{-r^2/(4t)}\,e^{-(2rs+s^2)/(4t)}$, and $u=r+s$. Therefore,
we have
$$
\mathcal J(t;r)\le Ce^{-r/2-r^2/(4t)}\,J,\qquad J:=\int_0^\infty(r+s)\,e^{-(2rs+s^2)/(4t)}\,\psi(s)\,ds .
$$
We bound $J$ in two ways. Dropping the Gaussian factor and using the second property of $\psi$,
$$
J\le\int_0^\infty(r+s)\,\psi(s)\,ds\le C(1+r).
$$
Alternatively, keep only the factor $e^{-rs/(2t)}$ and use the first property of $\psi$. With $a=r/(2t)$ and 
the integrals $\int_0^\infty s^{-1/2}e^{-as}ds=\Gamma(\frac12)a^{-1/2}$ and $\int_0^\infty s^{1/2}e^{-as}
ds=\Gamma(\frac32)a^{-3/2}$, this gives
$$
J\le C\int_0^\infty(r+s)\,e^{-rs/(2t)}s^{-1/2}\,ds=C\bigg(\Gamma\Big(\frac12\Big)\,r\Big(\frac{2t}r\Big)^
{1/2}+\Gamma\Big(\frac32\Big)\Big(\frac{2t}r\Big)^{3/2}\bigg).
$$
Since $r\ge1$, we have $r(2t/r)^{1/2}=(2rt)^{1/2}\le(1+r)(2t)^{1/2}$ and $(2t/r)^{3/2}\le(2t)^{3/2}$,
so
$$
J\le C(1+r)\,\big(t^{1/2}+t^{3/2}\big).
$$
For $t\le 1$ this is at most $2C(1+r)\,t^{1/2}$. Together with the first bound, which we use for $t\ge 1$, 
we obtain $J\le C(1+r)\min(1,t^{1/2})$ for all $t>0$. Finally, $t^{-3/2}\min(1,t^{1/2})\le t^{-1}$ for all $t>0$, 
and therefore
$$
K_{\mathbb H}(t;r)\le C\,t^{-3/2}\min(1,t^{1/2})\,(1+r)\,e^{-t/4-r/2-r^2/(4t)}\le C\,t^{-1}(1+r)\,e^{-t/4-r/2-r^2/(4t)}. 
$$
This completes the proof of the lemma.
\end{proof}

The heat kernel of $X$ on the diagonal is
$$
K_X(t;x,x)=\sum_{\gamma\in\Gamma}K_{\mathbb H}(t;r_\gamma(x)).
$$
Following~\cite{JK2009}, we set
$$
\HK(t;x):=K_X(t;x,x)-K_{\mathbb H}(t;0)=\sum_{\gamma\ne 1}K_{\mathbb H}(t;r_\gamma(x)),
$$
which is non-negative, and
$$
\HTrK(t):=\int_X\HK(t;x)\,\mu_\hyp(x),
$$
so that
$$
\int_XK_X(t;x,x)\,\mu_\hyp(x)=\sum_{j\ge 0}e^{-\lambda_jt}=\vol(X)\cdot K_{\mathbb H}(t;0)+\HTrK(t).
$$
Grouping the sum by conjugacy classes gives the familiar expression
\begin{equation}\label{eq:HTrK-geodesic}
\HTrK(t)=\sum_{[\gamma]\ne 1}\frac{\ell(\gamma_0)}{2\sinh(\ell(\gamma)/2)}\,\frac{e^{-t/4}}{\sqrt{4\pi t}}\,
e^{-\ell(\gamma)^2/(4t)},
\end{equation}
where $\ell(\gamma)$ is the length of the geodesic determined by the fixed points of $\gamma$ with
$\Gamma$-conjugacy class $[\gamma]$ and $\gamma_0$ is the underlying primitive element.

\subsection{Faltings's delta function via hyperbolic geometry}\label{sec:delta-hyp}
Define
$$
F(x):=\int_0^\infty\Big(\HK(t;x)-\frac1{\vol(X)}\Big)dt
$$
and
$$
I(X):=\int_XF(x)\Delta F(x)\,\mu_\hyp(x)=\int_X|\nabla F(x)|^2\mu_\hyp(x)=\sum_{j\ge 1}\lambda_j\,\langle 
F,\phi_j\rangle^2\ge 0.
$$
Let
$$
Z_X(s)=\prod_{[\gamma_0]}\,\prod_{j\ge 0}\big(1-e^{-(s+j)\ell(\gamma_0)}\big)\qquad(\mathrm{Re}\,s>1)
$$
be the Selberg zeta function, where the product is taken over all primitive hyperbolic conjugacy classes of
$\Gamma$. It extends meromorphically to $\mathbb C$ and has a simple zero at $s=1$ with $Z_X'(1)>0$. 
Let $c_X$ be the constant term of $Z_X'(s)/Z_X(s)$ at $s=1$, defined at the beginning of Section~\ref{sec:zeta}.
Finally, let $\{\omega_j\}_{j=1}^g$ be an orthonormal basis of holomorphic $1$-forms on $X$ for the inner
product
$$
\langle\omega,\eta\rangle=\frac i2\int_X\omega(x)\wedge\bar\eta(x),
$$
and let
$$
\mathcal B(x):=\sum_{j=1}^g|\omega_j(x)|^2_\hyp,\qquad\mu_\can(x):=\frac1g\,\mathcal B(x)\,\mu_\hyp(x),
$$
where $|\cdot|_\hyp$ is the pointwise norm for the hyperbolic metric. Then, $\mu_\can$ is the canonical 
(Arakelov) form, of total mass one. The function $\mathcal B$ is the Bergman kernel of holomorphic $1$-forms 
on the diagonal. It equals the sup-norm $\mathcal S$ of Section~\ref{sec:I}, see Lemma~\ref{lem:bergman-sup}.

We write
$$
\rho_X:=\frac{\mu_\can}{\mu_\shyp}-1=\frac{\vol(X)}{g}\,\mathcal B-1,\qquad\text{so}\qquad\int_X\rho_X(x)\,
\mu_\shyp(x)=0.
$$

\begin{proposition}\label{prop:JK}\label{thm:exact}\label{thm:can-hyp}
Let $X$ be a compact hyperbolic Riemann surface of genus $g>1$.
\begin{enumerate}
\item 
\cite[Thm.~7.3]{JK2009} We have
$$
\mu_\can=\mu_\shyp+\frac1{2g}\,\Delta F\,\mu_\hyp,\qquad\text{equivalently,}\qquad\Delta F=\frac{2g}{\vol(X)}
\,\rho_X .
$$
\item 
\cite[Thm.~3.8]{JK2009} We have
$$
\delta_\Fal(X)=2\pi\Big(1-\frac1g\Big)I(X)-6\log Z_X'(1)+2c_X+C(g),
$$
where
\begin{align*}
C(g)={}&2g\big(-24\zeta_{\mathbb Q}'(-1)-4\log\pi+\log2+2\big)+6\log(4\pi(g-1)) \\
&+48\zeta_{\mathbb Q}'(-1)+6\log(2\pi)-2\log4-6 .
\end{align*}
\end{enumerate}
\end{proposition}

\subsection{Heat kernel estimates}\label{sec:heat}
In this subsection and in Section~\ref{sec:estimates} we assume that $X$ satisfies $\sys(X)\ge 2\rho_0$ and 
$\lambda_1(X)\ge c_0$.

For $T\ge1$, $R\ge\rho_0$, and $C_{\rho_0}$ from Lemma~\ref{lem:count}, define
$$
\sigma_T(R):=e\,C_{\rho_0}\sum_{j\ge\lfloor2R\rfloor}(2+j)\,e^{j/2-j^2/(8T)}.
$$
The series converges, $\sigma_T(R)$ is non-increasing in $R$, and $\sigma_T(R)\to 0$ as $R\to\infty$ for
fixed $T$.

\begin{lemma}\label{lem:HK-local}
Let $T\ge1$, $R\ge\rho_0$, and let $x\in X$ with $\InjRad_X(x)\ge R$. Then, for $0<t\le T$,
$$
\HK(t;x)\le C_0\,\sigma_T(R)\,t^{-1}e^{-R^2/(2t)}.
$$
\end{lemma}
\begin{proof}
For $\gamma\ne 1$ we have $r=r_\gamma(x)\ge2R$, hence
$$
\frac{r^2}{4t}=\frac{r^2}{8t}+\frac{r^2}{8t}\ge\frac{R^2}{2t}+\frac{r^2}{8T}.
$$
By~\eqref{eq:DM}, we get
$$
K_{\mathbb H}(t;r)\le C_0\,t^{-1}e^{-R^2/(2t)}\,(1+r)\,e^{-r/2-r^2/(8T)}.
$$
Group the $\gamma$ according to $j=\lfloor r_\gamma(x)\rfloor\ge\lfloor2R\rfloor$. By Lemma~\ref{lem:count} 
there are at most $C_{\rho_0}e^{j+1}$ of them, and for each, we have
$$
(1+r)\,e^{-r/2-r^2/(8T)}\le(2+j)\,e^{-j/2-j^2/(8T)}.
$$
Summing over $j$ gives the claim.
\end{proof}

\begin{corollary}\label{cor:HTrK-small}
Let $T\ge 1$, $R\ge\rho_0$, and recall that $\nu_X(R)=\vol(\{x\in X:\InjRad_X(x)<R\})/\vol(X)$. For $0<t\le T$, 
we have
$$
\HTrK(t)\le C_0\,\vol(X)\cdot t^{-1}e^{-\rho_0^2/(2t)}\big[\sigma_T(R)+\sigma_T(\rho_0)\,\nu_X(R)\big].
$$
\end{corollary}
\begin{proof}
Integrate Lemma~\ref{lem:HK-local} over the set $\{x\in X:\InjRad_X(x)\ge R\}$ and over its complement with
$R=\rho_0$. The latter is allowed because every point $x\in X$ satisfies $\InjRad_X(x)\ge\rho_0$. Finally, use 
$e^{-R^2/(2t)}\le e^{-\rho_0^2/(2t)}$.
\end{proof}

\begin{lemma}\label{lem:HTrK-large}
Put
$$
c_1:=\min\{c_0,\tfrac14\}\qquad\text{and}\qquad C_1:=K_{\mathbb H}(1;0)+C_0+\frac{2C_0\,\sigma_1(\rho_0)}
{e\rho_0^2}.
$$
For $t\ge 1$,
$$
|\HTrK(t)-1|\le C_1\,\vol(X)\cdot e^{-c_1(t-1)}.
$$
\end{lemma}
\begin{proof}
We have
$$
\HTrK(t)-1=\sum_{j\ge 1}e^{-\lambda_jt}-\vol(X)\cdot K_{\mathbb H}(t;0),
$$
a difference of two non-negative terms. For $t\ge 1$,
$$
\sum_{j\ge 1}e^{-\lambda_jt}\le e^{-c_0(t-1)}\sum_{j\ge 0}e^{-\lambda_j}=e^{-c_0(t-1)}\big(\vol(X)\cdot K_
{\mathbb H}(1;0)+\HTrK(1)\big).
$$
By Corollary~\ref{cor:HTrK-small} with $R=\rho_0$, and observing that $t^{-1}e^{-\rho_0^2/(2t)}\le2/(e\rho_
0^2)$, we find
$$
\HTrK(1)\le\frac{2C_0\,\sigma_1(\rho_0)}{e\rho_0^2}\,\vol(X) .
$$
Finally, by \eqref{eq:DM},
$$
\vol(X)\cdot K_{\mathbb H}(t;0)\le C_0\,\vol(X)\,e^{-t/4}\le C_0\,\vol(X)\,e^{-(t-1)/4},
$$
which completes the proof of the lemma.
\end{proof}

\section{Estimates for the terms in the formula for $\delta_\Fal$}\label{sec:estimates}

\subsection{The Selberg zeta terms}\label{sec:zeta}
The constant $c_X$ is defined by
$$
c_X:=\lim_{s\to 1}\Big(\frac{Z_X'(s)}{Z_X(s)}-\frac1{s-1}\Big).
$$
Both $c_X$ and $\log Z_X'(1)$ can be written in terms of the hyperbolic heat trace, namely
\begin{align}
\label{eq:cX-heat} 
c_X&=1+\int_0^\infty\big(\HTrK(t)-1\big)\,dt, \\
\label{eq:logZ-heat}
\log Z_X'(1)&=\gamma-\int_0^1\HTrK(t)\,\frac{dt}t-\int_1^\infty\big(\HTrK(t)-1\big)\,\frac{dt}t,
\end{align}
where $\gamma$ is Euler's constant. For a proof see~\cite[(19) and (23)]{JK2009}. Both formulas follow 
from the identity
$$
\frac{Z_X'(s)}{Z_X(s)}=(2s-1)\int_0^\infty e^{-s(s-1)t}\,\HTrK(t)\,dt\qquad(s>1).
$$
The second is~\cite[(23)]{JK2009} rewritten using
$$
\int_0^1(1-e^{-t})\,\frac{dt}t-\int_1^\infty e^{-t}\,\frac{dt}t=\gamma .
$$
Bounds for $c_X$ and $\log Z_X'(1)$ in terms of the spectral gap and the systole were obtained in~\cite
{JK01}.

\begin{proposition}\label{prop:cX}
Let $X$ satisfy $\sys(X)\ge2\rho_0$ and $\lambda_1(X)\ge c_0$. For every $T\ge 1$ and $R\ge\rho_0$,
$$
|c_X-1|\le T+\frac{2C_0T}{e\rho_0^2}\,\vol(X)\,\big[\sigma_T(R)+\sigma_T(\rho_0)\nu_X(R)\big]+\frac
{C_1}{c_1}\,\vol(X)\,e^{-c_1(T-1)}.
$$
In particular, under \textup{(H1)}, \textup{(H2)}, and \textup{(BS)}, we have $c_{X_n}=o(g_{X_n})$.
\end{proposition}
\begin{proof}
Choose $T\ge 1$ and write~\eqref{eq:cX-heat} as the sum of the integrals over $(0,T]$ and $[T,\infty)$. 
Then,
$$
|c_X-1|\le\int_0^T\big(1+\HTrK(t)\big)\,dt+\int_T^\infty|\HTrK(t)-1|\,dt .
$$
Since $t^{-1}e^{-\rho_0^2/(2t)}\le 2/(e\rho_0^2)$ for all $t>0$, Corollary~\ref{cor:HTrK-small} gives
$$
\int_0^T\HTrK(t)\,dt\le\frac{2C_0T}{e\rho_0^2}\,\vol(X)\,\big[\sigma_T(R)+\sigma_T(\rho_0)\nu_X(R)\big],
$$
and Lemma~\ref{lem:HTrK-large} gives
$$
\int_T^\infty|\HTrK(t)-1|\,dt\le C_1\vol(X)\int_T^\infty e^{-c_1(t-1)}\,dt=\frac{C_1}{c_1}\,\vol(X)\,e^
{-c_1(T-1)} .
$$
This proves the inequality.

For the second statement, apply the inequality to $X_n$ and divide by $g_{X_n}$. Since $\vol(X_n)=4\pi
(g_{X_n}-1)\le 4\pi g_{X_n}$, we obtain, for all $T\ge 1$ and $R\ge\rho_0$,
\begin{equation}\label{eq. cX over gn bound}
\frac{|c_{X_n}|}{g_{X_n}}\le\frac{T+1}{g_{X_n}}+\frac{8\pi C_0T}{e\rho_0^2}\,\big[\sigma_T(R)+\sigma_T(\rho_
0)\,\nu_{X_n}(R)\big]+\frac{4\pi C_1}{c_1}\,e^{-c_1(T-1)}.
\end{equation}
The constants $C_0$, $C_1$, $c_1$ depend only on $c_0$ and $\rho_0$, and $\sigma_T(\rho_0)$ is
finite. Fix $T$ and $R$. By (BS), $\nu_{X_n}(R)\to 0$, and $g_{X_n}\to\infty$, so
$$
\limsup_{n\to\infty}\frac{|c_{X_n}|}{g_{X_n}}\le\frac{8\pi C_0T}{e\rho_0^2}\,\sigma_T(R)+\frac{4\pi C_1}
{c_1}\,e^{-c_1(T-1)} .
$$
The left-hand side does not depend on $R$. For fixed $T$, the quantity $\sigma_T(R)$ is the tail
$\sum_{j\ge\lfloor2R\rfloor}\ldots$ of the convergent series $C_{\rho_0}\sum_{j\ge 0}(2+j)e^{j+1}
e^{-j/2-j^2/(8T)}$, so $\sigma_T(R)\to 0$ as $R\to\infty$. Letting $R\to\infty$ gives
$$
\limsup_{n\to\infty}\frac{|c_{X_n}|}{g_{X_n}}\le\frac{4\pi C_1}{c_1}\,e^{-c_1(T-1)},
$$
and letting $T\to\infty$ shows that $c_{X_n}=o(g_{X_n})$.
\end{proof}

In view of Lemma~\ref{lem: upper bound NU}, one can deduce a uniform version of Proposition
\ref{prop:cX}, assuming (NCG) for one value of $R$. Namely, we have the following corollary.

\begin{corollary}
Assume that the sequence $\{X_n\}$ of compact Riemann surfaces of genus $g_{X_n}\to\infty$ satisfies 
\textup{(H1)} and \textup{(H2)}, and let $\delta>0$ be arbitrary. Then, there exists $R=R(\delta)>0$ 
such that, assuming $\mathcal{H}(\widetilde C,e^{2R},\kappa)$ for some $\widetilde C>0$ and $0<
\kappa<1$, there is $n_0$ depending upon $\delta, \widetilde{C},\kappa$ and on the sequence such 
that
$$
\frac{|c_{X_n}|}{g_{X_n}}<\frac{\delta}{4}\qquad\text{ for all }n\geq n_0.
$$
\end{corollary}
\begin{proof}
We use the proof of the above proposition with $X=X_n$ and inequality \eqref{eq:upperBoundNU}; 
more precisely we use~\eqref{eq. cX over gn bound}. For a given $\delta>0$, let us choose $T=
T(\delta)$ so that, with the notation as above
$$
\frac{4\pi C_1}{c_1}\,e^{-c_1(T-1)}<\frac{\delta}{16}.
$$
For this chosen $T=T(\delta)$, let $n_1=n_1(\delta)$ be such that $(T+1)g_{X_n}^{-1}<\delta/16$, and 
choose large enough $R=R(\delta)$ so that
$$
\frac{8\pi C_0T}{e\rho_0^2}\,\sigma_T(R)<\frac{\delta}{16};
$$
this is possible because $\sigma_T(R)\to 0$ as $R\to\infty$. For chosen $R=R(\delta)$ assume  
$\mathcal{H}(\widetilde C,2R,\kappa)$ for some $\widetilde C>0$ and $0<\kappa<1$, and apply
\eqref{eq:upperBoundNU} to deduce
\begin{align*}
\frac{8\pi C_0T}{e\rho_0^2}\,\sigma_T(\rho_0)\,\nu_{X_n}(R)&\leq\frac{32\pi C_0T\sigma_T(\rho_0)}
{e\rho_0^2}\,R\sqrt{\frac{\sinh^2 R}{\sinh^2\rho_0}-1}\cdot\,\frac{G_{X_n}(2R)}{\mathrm{vol}(X_n)} \\
&\leq\frac{32\pi C_0T\sigma_T(\rho_0)}{e\rho_0^2}\, R\sqrt{\frac{\sinh^2 R}{\sinh^2\rho_0}-1} 
\cdot \widetilde C\,\vol(X_n)^{\kappa-1}.
\end{align*}
Since $\vol(X_n)^{\kappa-1}\to 0$ as $n\to\infty$, there exists $n_0\geq n_1(\delta)$ such that
$$
\frac{8\pi C_0T}{e\rho_0^2}\,\sigma_T(\rho_0)\,\nu_{X_n}(R)<\frac{\delta}{16}.
$$
Now we see that for $n_0\geq n_1(\delta)$ all terms on the right-hand side of~\eqref{eq. cX over 
gn bound} are less than $\frac{\delta}{16}$ and the claim is proved.
\end{proof}

\begin{proposition}\label{prop:logZ}
Let $X$ satisfy $\sys(X)\ge2\rho_0$ and $\lambda_1(X)\ge c_0$. For every $T\ge 1$ and $R\ge
\rho_0$,
$$
|\log Z_X'(1)|\le\gamma+\log T+\frac{2C_0}{\rho_0^2}\,\vol(X)\,\big[\sigma_T(R)+\sigma_T
(\rho_0)\nu_X(R)\big]+\frac{C_1}{c_1T}\,\vol(X)\,e^{-c_1(T-1)}.
$$
In particular, under \textup{(H1)}, \textup{(H2)}, and \textup{(BS)}, $\log Z'_{X_n}(1)=o(g_{X_n})$.
\end{proposition}
\begin{proof}
Choose $T\ge 1$ and write the second integral in~\eqref{eq:logZ-heat} as the sum of the integrals 
over $[1,T]$ and $[T,\infty)$. Then,
$$
|\log Z_X'(1)|\le\gamma+\int_0^1\HTrK(t)\,\frac{dt}t+\int_1^T|\HTrK(t)-1|\,\frac{dt}t+\int_T^\infty
|\HTrK(t)-1|\,\frac{dt}t .
$$
The second and third terms together are at most
$$
\log T+\int_0^T\HTrK(t)\,\frac{dt}t,
$$
and by Corollary~\ref{cor:HTrK-small},
\begin{align*}
\int_0^T\HTrK(t)\,\frac{dt}t&\le C_0\vol(X)\,\big[\sigma_T(R)+\sigma_T(\rho_0)\nu_X(R)\big]\int_
0^\infty t^{-2}e^{-\rho_0^2/(2t)}\,dt \\
&=\frac{2C_0}{\rho_0^2}\,\vol(X)\,\big[\sigma_T(R)+\sigma_T(\rho_0)\nu_X(R)\big].
\end{align*}
By Lemma~\ref{lem:HTrK-large}, the last term is at most
$$
\frac{C_1\vol(X)}{T}\int_T^\infty e^{-c_1(t-1)}\,dt=\frac{C_1}{c_1T}\,\vol(X)\,e^{-c_1(T-1)} .
$$
This proves the inequality.

For the second statement, apply the inequality to $X_n$ and divide by $g_{X_n}$. Using $\vol(X_n)
\le 4\pi g_{X_n}$, for all $T\ge 1$ and $R\ge\rho_0$,
$$
\frac{|\log Z_{X_n}'(1)|}{g_{X_n}}\le\frac{\gamma+\log T}{g_{X_n}}+\frac{8\pi C_0}{\rho_0^2}\,
\big[\sigma_T(R)+\sigma_T(\rho_0)\,\nu_{X_n}(R)\big]+\frac{4\pi C_1}{c_1T}\,e^{-c_1(T-1)} .
$$
Fix $T$ and $R$, and let $n\to\infty$. Since $g_{X_n}\to\infty$ and $\nu_{X_n}(R)\to 0$ by (BS),
$$
\limsup_{n\to\infty}\frac{|\log Z_{X_n}'(1)|}{g_{X_n}}\le\frac{8\pi C_0}{\rho_0^2}\,\sigma_T(R)+\frac
{4\pi C_1}{c_1T}\,e^{-c_1(T-1)} .
$$
As in the proof of Proposition~\ref{prop:cX}, $\sigma_T(R)\to 0$ as $R\to\infty$ for fixed $T$. 
Letting first $R\to\infty$ and then $T\to\infty$ shows that $\log Z_{X_n}'(1)=o(g_{X_n})$.
\end{proof}

\begin{remark}
As explained in Section~\ref{sec:comparison}, the bound $\log Z'_{X_n}(1)=o(g_{X_n})$ is equivalent 
to the limit of $2\pi\log\det^*\Delta_{X_n}/\vol(X_n)$ given there. This limit was proved in~\cite
[Thm.~1.1]{Naud2023} under hypotheses that include assumption $\mathcal H(C,L,\kappa)$ 
with $\kappa<1$. It was extended in~\cite[Thm.~B]{JSS2026} to weighted Laplacians $\Delta_
{2k}$ with unitary multiplier systems, under a weak spectral gap assumption. For $k_n\to0$ 
and trivial multiplier system the limit there specializes to the one above~\cite[Rem.~5.4]
{JSS2026}. Proposition~\ref{prop:logZ} replaces the geodesic counting hypothesis by 
Benjamini--Schramm convergence of the thin part, and its proof uses only the heat kernel. 
Note that, in view of inequality~\eqref{eq:upperBoundNU}, (BS) together with (H2) gives 
$o(g_{X_n})$ short closed geodesics, but not necessarily a power-saving $O=(\vol(X_n)^{\kappa})$ 
with $\kappa<1$ in their number, so $\mathcal H(C,L,\kappa)$ need not hold.
\end{remark}

\subsection{The canonical measure and the energy term \texorpdfstring{$I(X)$}{I(X)}}\label{sec:I}
For $z\in X$ we define the \emph{sup-norm at $z$} by
$$
\mathcal S(z):=\sup\big\{|\omega(z)|^2_\hyp:\,\omega\in H^0(X,\Omega^1),\ \|\omega\|=1\big\}.
$$
It is the supremum of the square of the norm of the evaluation map $\omega\mapsto\omega(z)$ 
on the Hilbert space $H^0(X,\Omega^1)$, and it does not refer to any choice of basis.

\begin{lemma}\label{lem:bergman-sup}
For every $z\in X$, we have
\begin{equation}\label{eq:bergman-sup}
\mathcal B(z)=\mathcal S(z).
\end{equation}
In particular, the Bergman kernel $\mathcal B$ does not depend on the choice of orthonormal 
basis.
\end{lemma}
\begin{proof}
We begin with a local description of $\mathcal B$. We work in a local coordinate chart, and denote
the local coordinate, as well as the point of $X$ it represents, by $z$. In the chart we write
$$
\omega_j(z)=h_j(z)\,dz\qquad(j=1,\ldots,g),
$$
where the $h_j$ are holomorphic functions, and we put $\kappa(z)=|dz|^2_\hyp>0$. By definition
of the pointwise norm,
$$
|\omega_j(z)|^2_\hyp=\kappa(z)\,|h_j(z)|^2,\qquad\text{so}\qquad\mathcal B(z)=\sum_{j=1}^g
|\omega_j(z)|^2_\hyp=\kappa(z)\sum_{j=1}^g|h_j(z)|^2 .
$$
We now show that $\mathcal B(z)\ge\mathcal S(z)$ for every $z\in X$. Since $\{\omega_j\}_{j=1}^
g$ is an orthonormal basis of $H^0(X,\Omega^1)$, every $\omega\in H^0(X,\Omega^1)$ can be 
written uniquely as
$$
\omega=\sum_{j=1}^ga_j\,\omega_j\qquad\text{with constants }a_j\in\mathbb C,\qquad\text{and}
\qquad\|\omega\|^2=\sum_{j=1}^g|a_j|^2 .
$$
Let $\|\omega\|=1$, so that $\sum_{j=1}^g|a_j|^2=1$. In the chart under consideration, $\omega(z)
=\big(\sum_{j=1}^ga_jh_j(z)\big)dz$, and the Cauchy--Schwarz inequality in $\mathbb C^g$ gives
$$
|\omega(z)|^2_\hyp=\kappa(z)\,\Big|\sum_{j=1}^ga_jh_j(z)\Big|^2\le\kappa(z)\Big(\sum_{j=1}^g
|a_j|^2\Big)\Big(\sum_{j=1}^g|h_j(z)|^2\Big)=\mathcal B(z).
$$
This holds for every $1$-form $\omega$ of norm one and for every point $z\in X$. Taking the 
supremum over $\omega$, we obtain
\begin{equation}\label{eq:bergman-upper}
\mathcal B(z)\ge\mathcal S(z)\qquad\text{for all }z\in X.
\end{equation}

We now show that equality holds in~\eqref{eq:bergman-upper}. If $\mathcal B(x_0)=0$ at some 
point $x_0$, then all $h_j(x_0)$ must vanish, thus every $\omega$ vanishes at $x_0$, and
$\mathcal B(x_0)=\mathcal S(x_0)=0$. So let $x_0\in X$ be a fixed point with $\mathcal B(x_0)
>0$, and choose the chart to contain $x_0$. For this fixed $x_0$, we can name a particular $1
$-form, which for $z$ near $x_0$ is given by
$$
\omega_{x_0}(z)=\bigg(\sum_{j=1}^g\frac{\overline{h_j(x_0)}}{\big(\sum_{k=1}^g|h_k(x_0)|^2
\big)^{1/2}}\,h_j(z)\bigg)dz ,
$$
that is, $\omega_{x_0}=\sum_ja_j\,\omega_j$ with the constants
$$
a_j:=\frac{\overline{h_j(x_0)}}{\big(\sum_{k=1}^g|h_k(x_0)|^2\big)^{1/2}}\qquad(j=1,\ldots,g).
$$
The coefficients $a_j$ are determined by the values $h_j(x_0)$ at the fixed point, so they 
depend on $x_0$ but not on $z$. We will see that at $z=x_0$ this $1$-form gives equality in 
the Cauchy--Schwarz inequality above.

The form $\omega_{x_0}$ has the following three properties:
\begin{enumerate}
\item 
It is a global holomorphic $1$-form on $X$, because it is a linear combination of the $\omega_
j$ with constant coefficients.
\item 
It has norm one, because
$$
\|\omega_{x_0}\|^2=\sum_{j=1}^g|a_j|^2=\frac{\sum_{j=1}^g|h_j(x_0)|^2}{\sum_{k=1}^g|h_k
(x_0)|^2}=1 .
$$
\item 
At the point $z=x_0$ its coefficient function takes the value
$$
\sum_{j=1}^ga_j\,h_j(x_0)=\frac{\sum_{j=1}^g\overline{h_j(x_0)}\,h_j(x_0)}{\big(\sum_{k=1}^g
|h_k(x_0)|^2\big)^{1/2}}=\Big(\sum_{j=1}^g|h_j(x_0)|^2\Big)^{1/2},
$$
and therefore
$$
|\omega_{x_0}(x_0)|^2_\hyp=\kappa(x_0)\sum_{j=1}^g|h_j(x_0)|^2=\mathcal B(x_0).
$$
\end{enumerate}
By (2) the form $\omega_{x_0}$ is admissible in the definition of $\mathcal S(x_0)$, so $\mathcal 
S(x_0)\ge|\omega_{x_0}(x_0)|^2_\hyp$, and by (3) this equals $\mathcal B(x_0)$. Together with
\eqref{eq:bergman-upper}, we conclude that $\mathcal B(x_0)=\mathcal S(x_0)$.

We emphasize that the coefficients $a_j$, and hence the extremal form $\omega_{x_0}$, depend 
on the point $x_0$. At a different point $x_1$ the vector $(h_j(x_1))_{j=1}^g$ points in a different 
direction in general, and a different linear combination $\omega_{x_1}$ is needed. There is in 
general no single $1$-form that attains the supremum at all points simultaneously, and~\eqref
{eq:bergman-sup} is a statement about each point separately. Since $x_0$ was arbitrary,~\eqref
{eq:bergman-sup} holds for every $z\in X$. Finally, $\mathcal S$ is defined without reference to 
the basis $\{\omega_j\}$, which gives the last assertion.
\end{proof}

\begin{remark}\label{rem:bergman-RR}
Lemma~\ref{lem:bergman-sup} can also be seen as follows. Fix $z\in X$ and let
$$
V_z:=\big\{\omega\in H^0(X,\Omega^1):\,\omega(z)=0\big\}.
$$
Evaluation at $z$ is a linear map to a one-dimensional space, so $V_z$ has codimension at most 
one in $H^0(X,\Omega^1)$. By the Riemann--Roch theorem, $h^0(K_X-z)=g-1$ for $g\ge1$, that 
is, the canonical linear system has no base points, and so $V_z$ has codimension exactly one. 
Choose an orthonormal basis $\eta_2,\ldots,\eta_g$ of $V_z$, and complete it by a unit vector 
$\eta_1$ orthogonal to $V_z$. Then,
$$
\eta_1(z)\ne 0\qquad\text{and}\qquad\eta_j(z)=0\quad(j=2,\ldots,g).
$$
A $1$-form of norm one is $\omega=\sum_{j=1}^ga_j\eta_j$ with $\sum_{j=1}^g|a_j|^2=1$, so 
$\omega(z)=a_1\eta_1(z)$ and
$$
|\omega(z)|^2_\hyp=|a_1|^2\,|\eta_1(z)|^2_\hyp\le|\eta_1(z)|^2_\hyp,
$$
with equality for $\omega=\eta_1$. Hence
$$
\mathcal S(z)=|\eta_1(z)|^2_\hyp=\sum_{j=1}^g|\eta_j(z)|^2_\hyp .
$$
To conclude that this equals $\mathcal B(z)$, one uses that $\sum_{j=1}^g|\omega_j(z)|^2_\hyp$ 
is the same for every orthonormal basis. Namely, if $\omega_j=\sum_{k=1}^gU_{jk}\eta_k$ with 
a unitary matrix $U$, then
$$
\sum_{j=1}^g\Big|\sum_{k=1}^gU_{jk}\,\eta_k(z)\Big|^2_\hyp=\sum_{k=1}^g|\eta_k(z)|^2_\hyp,
$$
because the columns of $U$ are orthonormal. The adapted basis $\{\eta_j\}_{j=1}^g$ depends on 
the point $z$, and the form $\eta_1$ is, up to a unimodular constant, the extremal form $\omega_
{x_0}$ in the proof of Lemma~\ref{lem:bergman-sup} with $x_0=z$.
\end{remark}

Recall from Subsection~\ref{sec:delta-hyp} that
$$
I(X)=\int_XF(x)\,\Delta F(x)\,\mu_\hyp(x)=\int_X|\nabla F(x)|^2\mu_\hyp(x),\quad F(x)=\int_0^\infty
\Big(\HK(t;x)-\frac1{\vol(X)}\Big)dt,
$$
and that, by Proposition~\ref{prop:JK}(1), $\Delta F=2g/\vol(X)\,\rho_X$ with $\rho_X=\mu_\can/
\mu_\shyp-1$. Thus, $I(X)$ measures how far the canonical measure is from the normalized 
hyperbolic measure, and to bound it we bound $\rho_X$.

\begin{lemma}\label{lem:bergman}
For every $x\in X$, we have
$$
\mathcal B(x)\le\frac{1}{4\pi\tanh^2(\InjRad_X(x)/2)},
$$
and consequently
$$
\frac{\mu_\can(x)}{\mu_\shyp(x)}\le\Big(1-\frac1g\Big)\coth^2\!\Big(\frac{\InjRad_X(x)}2\Big).
$$
\end{lemma}
\begin{proof}
Let $r=\InjRad_X(x)$ and let $\omega$ be a holomorphic $1$-form with $\|\omega\|=1$. The open
hyperbolic disc of radius $r$ about $x$ embeds in $X$. In the disc model $\mathbb D$ with $x$ at
$0$ and metric $4|dw|^2/(1-|w|^2)^2$, this hyperbolic disc is described by the euclidean disc $\{w
\in\mathbb D:|w|<\tanh(r/2)\}$. Writing $\omega=h(w)\,dw$, the pointwise norm of $\omega$ with 
respect to the hyperbolic metric is
$$
|\omega(w)|^2_\hyp=|h(w)|^2\,\frac{(1-|w|^2)^2}4,\qquad\text{in particular}\qquad|\omega(x)|^2_\hyp
=\frac{|h(0)|^2}4,
$$
and
$$
|\omega|^2_\hyp\,\mu_\hyp=\frac i2\,\omega\wedge\bar\omega=|h|^2\,\frac i2\,dw\wedge d\bar w
=|h|^2\,\mu_{\mathrm{euc}},
$$
where $\mu_{\mathrm{euc}}$ denotes the Euclidean area form on $\mathbb D$. Put $t=\tanh(r/2)$. 
Since the disc $\{w\in\mathbb D:|w|<t\}$ embeds in $X$, and $\|\omega\|=1$, we find
$$
\int_{|w|<t}|h(w)|^2\,\mu_{\mathrm{euc}}(w)=\int_{|w|<t}|\omega(w)|^2_\hyp\,\mu_\hyp(w)\le\int_X
|\omega(x')|^2_\hyp\,\mu_\hyp(x')=1 .
$$
Since $h$ is holomorphic, the function $|h|^2$ is subharmonic, and the sub-mean-value property 
over the disc of radius $t$ about $0$ gives
$$
|h(0)|^2\le\frac1{\pi t^2}\int_{|w|<t}|h(w)|^2\,\mu_{\mathrm{euc}}(w)\le\frac1{\pi t^2}.
$$
Hence,
$$
|\omega(x)|^2_\hyp=\frac{|h(0)|^2}4\le\frac1{4\pi t^2}=\frac1{4\pi\tanh^2(r/2)}.
$$
Taking the supremum over all $\omega$ with $\|\omega\|=1$ gives the first claim, since $\mathcal 
B(x)$ is this supremum by Lemma~\ref{lem:bergman-sup}. For the second claim, recall that $\mu_
\can=\mathcal B/g\,\mu_\hyp$ and $\mu_\shyp=\mu_\hyp/\vol(X)$, so that
$$
\frac{\mu_\can}{\mu_\shyp}=\frac{\vol(X)}g\,\mathcal B\le\frac{\vol(X)}g\cdot\frac1{4\pi\tanh^2(r/2)}
=\Big(1-\frac1g\Big)\coth^2\Big(\frac r2\Big),
$$
where we used $\vol(X)=4\pi(g-1)$.
\end{proof}

\begin{remark}\label{rem:supnorm}
Lemma~\ref{lem:bergman} gives a new proof of sup-norm bounds for weight two cusp forms. Let
$X=\Gamma\backslash\mathbb H$ and let $f_1,\ldots,f_g$ be an orthonormal basis of the space
$S_2(\Gamma)$ of holomorphic cusp forms of weight two for $\Gamma$ with respect to the 
Petersson inner product. Then, $f_1(z)\,dz,\ldots,f_g(z)\,dz$ is an orthonormal basis of $H^0(X,
\Omega^1)$, and $|f_j(z)\,dz|^2_\hyp=|f_j(z)|^2\,\mathrm{Im}(z)^2$. Hence $\mathcal B(z)=\sum_
{j=1}^g|f_j(z)|^2\,\mathrm{Im}(z)^2$, and Lemma~\ref{lem:bergman} gives
$$
\sum_{j=1}^g|f_j(z)|^2\,\mathrm{Im}(z)^2\le\frac1{4\pi\tanh^2(\InjRad_X(z)/2)}\le\frac{\coth^2(\sys
(X)/4)}{4\pi}.
$$
By Lemma~\ref{lem:bergman-sup}, the same bound holds for $|f(z)|^2\,\mathrm{Im}(z)^2$ for every
single cusp form $f$ of Petersson norm one. The proof uses only the sub-mean-value property on 
an embedded disc. In particular the bound is uniform in any family with systole bounded below, and
it tends to $1/(4\pi)$ at points whose injectivity radius tends to infinity. For sup-norm bounds obtained 
by heat kernel methods, see~\cite{JK04}.
\end{remark}

\begin{proposition}\label{prop:I}
Let $X$ satisfy $\sys(X)\ge 2\rho_0$. For every $R\ge\rho_0$, we have
\begin{equation}\label{eq:rho-L2}
\int_X\rho_X^2(x)\,\mu_\shyp(x)\le\frac1{\sinh^2(R/2)}+\frac{\coth^2(\rho_0/2)}{\sinh^2(\rho_0/2)}
\,\nu_X(R)
\end{equation}
and
\begin{equation}\label{eq:I-rho}
0\le I(X)\le\frac{g^2}{\pi(g-1)\,\lambda_1(X)}\int_X\rho_X^2(x)\,\mu_\shyp(x).
\end{equation}
In particular, we have
\begin{enumerate}
\item 
taking $R=\rho_0$, then
$$
0\le I(X)\le\frac{g^2}{\pi(g-1)\,\lambda_1(X)\,\sinh^2(\rho_0/2)}\le\frac{2g}{\pi\,\lambda_1(X)\,\sinh^
2(\sys(X)/4)};
$$
\item 
under \textup{(H1)}, \textup{(H2)}, and \textup{(BS)}, then $I(X_n)=o(g_{X_n})$.
\end{enumerate}
\end{proposition}
\begin{proof}
Put
$$
q(x):=\frac{\mu_\can(x)}{\mu_\shyp(x)}\qquad\text{and}\qquad u(x):=\coth^2\Big(\frac{\InjRad_X
(x)}2\Big).
$$
By Lemma~\ref{lem:bergman} we have $0\le q(x)\le u(x)$. Recalling that $\rho_X(x)=q(x)-1$ and
$\int_X\rho_X(x)\,\mu_\shyp(x)=0$, then leads to
$$
\int_X\rho_X^2(x)\,\mu_\shyp(x)=\int_Xq^2(x)\,\mu_\shyp(x)-1\le\int_Xq(x)\,(u(x)-1)\,\mu_\shyp(x),
$$
where $u(x)-1=1/\sinh^2(\InjRad_X(x)/2)$. On the set $\{x\in X:\InjRad_X(x)\ge R\}$, we use
$$
u(x)-1\le\frac1{\sinh^2(R/2)}\qquad\text{and}\qquad\int_Xq(x)\,\mu_\shyp(x)\le 1,
$$
and on its complement, which has normalized hyperbolic volume $\nu_X(R)$, we use
$$
q(x)\le\coth^2(\rho_0/2)\qquad\text{and}\qquad u(x)-1\le\frac1{\sinh^2(\rho_0/2)}.
$$
This proves \eqref{eq:rho-L2}.

For~\eqref{eq:I-rho}, expand $F=\sum_{j\ge 0}f_j\phi_j$. Then,
$$
I(X)=\sum_{j\ge 1}\lambda_jf_j^2\le\frac1{\lambda_1}\sum_{j\ge1}\lambda_j^2f_j^2=\frac1
{\lambda_1}\,\|\Delta F\|^2_{L^2(\mu_\hyp)},
$$
and by Proposition~\ref{prop:JK}(1),
\begin{align*}
\|\Delta F\|^2_{L^2(\mu_\hyp)}&=\frac{4g^2}{\vol(X)^2}\int_X\rho_X^2(x)\,\mu_\hyp(x)=\frac{4g^2}
{\vol(X)}\int_X\rho_X^2(x)\,\mu_\shyp(x) \\
&=\frac{g^2}{\pi(g-1)}\int_X\rho_X^2(x)\,\mu_\shyp(x).
\end{align*}
Item (1) is the case $R=\rho_0$, where $\nu_X(\rho_0)=0$, together with $g^2/(g-1)\le2g$ and 
the admissible choice $\rho_0=\sys(X)/2$.

For item (2), combine~\eqref{eq:rho-L2} and~\eqref{eq:I-rho} for $X_n$, using $\lambda_1(X_n)
\ge c_0$ from (H1), $\sys(X_n)\ge2\rho_0$ from (H2), and $g_{X_n}^2/(g_{X_n}-1)\le2g_{X_n}$. 
For every $R\ge\rho_0$, we then have
$$
0\le\frac{I(X_n)}{g_{X_n}}\le\frac2{\pi c_0}\Big(\frac1{\sinh^2(R/2)}+\frac{\coth^2(\rho_0/2)}{\sinh^2
(\rho_0/2)}\,\nu_{X_n}(R)\Big).
$$
Fix $R$ and let $n\to\infty$. By (BS), $\nu_{X_n}(R)\to 0$, so
$$
\limsup_{n\to\infty}\frac{I(X_n)}{g_{X_n}}\le\frac2{\pi c_0\sinh^2(R/2)} .
$$
The left-hand side does not depend on $R$, and the right-hand side tends to $0$ as $R\to\infty$.
Hence $I(X_n)=o(g_{X_n})$.
\end{proof}

\begin{remark}\label{rem:noBS}
Under (H1) and (H2) alone, Proposition~\ref{prop:I}(1) gives
$$
0\le I(X_n)\le\frac{2g_{X_n}}{\pi c_0\sinh^2(\rho_0/2)},
$$
and Propositions~\ref{prop:cX} and~\ref{prop:logZ} with $R=\rho_0$ and $T=1$ give $c_{X_n},
\log Z'_{X_n}(1)=O(g_{X_n})$ with explicit constants. This recovers $\delta_\Fal(X_n)=O(g_{X_n})$ 
from~\cite[Cor.~4.6]{JK2009} without assuming the $X_n$ cover a fixed surface.
\end{remark}

\section{Proofs of the main theorems for compact surfaces}\label{sec:proofs}

In this section we prove the main results for compact surfaces stated in the introduction. We 
are proving the following theorems:
\begin{enumerate}
\item 
Theorem~\ref{thm:main}, the asymptotic $\delta_\Fal(X_n)=Ag_{X_n}+o(g_{X_n})$ under the 
hypotheses (H1), (H2), and (BS), together with its uniform version, Theorem~\ref{thm:uniform};
\item 
Theorem~\ref{thm:congruence}, for the congruence towers of Shimura curves;
\item 
Theorem~\ref{thm:random}, for random covers of a fixed surface and for Weil--Petersson 
and Brooks--Makover random surfaces, apart from the power-saving statement in parts (2) 
and (3), which are proved in Theorem~\ref{thm:WP-rate} and Theorem \ref{thm: BM rate}.
\end{enumerate}
The proofs combine the formula of Proposition~\ref{prop:JK}(2) with the estimates of
Section~\ref{sec:estimates} for the three non-explicit terms.

\subsection{Proof of Theorem~\ref{thm:main}}\label{sec:proof-main}
The formula for $C(g)$ in Proposition~\ref{prop:JK}(2) gives $C(g)=Ag+O(\log g)$, with $A$ 
as in Theorem~\ref{thm:main}. Hence, by Proposition~\ref{prop:JK}(2),
$$
\delta_\Fal(X_n)-Ag_{X_n}=2\pi\Big(1-\frac1{g_{X_n}}\Big)I(X_n)-6\log Z'_{X_n}(1)+2c_{X_n}+
O(\log g_{X_n}).
$$
The three terms on the right are $o(g_{X_n})$ by Propositions~\ref{prop:I},~\ref{prop:logZ}, and
\ref{prop:cX}, respectively. \qed

\medskip
The estimates of Section~\ref{sec:estimates} are explicit in $c_0$, $\rho_0$, and $\nu_X(R)$. 
They therefore yield the following uniform version of Theorem~\ref{thm:main}, which applies 
to a single surface of large genus rather than to a sequence of surfaces.

\begin{theorem}\label{thm:uniform}
For every $\eta>0$, $c_0>0$, and $\rho_0>0$, there exist $R\ge\rho_0$, $\epsilon>0$, and 
$g_0>1$ with the following property. For every compact hyperbolic surface $X$ of genus 
$g\ge g_0$ with
$$
\lambda_1(X)\ge c_0,\qquad\sys(X)\ge 2\rho_0,\qquad\nu_X(R)\le\epsilon,
$$
we have that $|\delta_\Fal(X)-Ag|\le\eta g$.
\end{theorem}
\begin{proof}
By Proposition~\ref{prop:JK}(2), we get
\begin{equation}\label{eq:uniform-start}
\frac{|\delta_\Fal(X)-Ag|}g\le 2\,\frac{|c_X|}g+6\,\frac{|\log Z_X'(1)|}g+2\pi\Big(1-\frac1g\Big)
\frac{I(X)}g+\frac{|C(g)-Ag|}g .
\end{equation}
We choose $T$, $R$, $\epsilon$, and $g_0$ so that each of the four terms on the right
is a small multiple of $\eta$. Recall that $\vol(X)=4\pi(g-1)\le 4\pi g$. The constants $C_0$, 
$C_1$, $c_1$, and the function $\sigma_T$ of Section~\ref{sec:heat} depend only on 
$c_0$ and $\rho_0$. Put
$$
M_T:=8\pi C_0\max\Big\{\frac{T}{e\rho_0^2},\frac1{\rho_0^2}\Big\}.
$$
First choose $T\ge1$ so large that
$$
\frac{4\pi C_1}{c_1}\,e^{-c_1(T-1)}\le\frac\eta{100}.
$$
Next choose $R\ge\rho_0$ so large that
$$
M_T\,\sigma_T(R)\le\frac\eta{100}\qquad\text{and}\qquad\frac{2}{\pi c_0\sinh^2(R/2)}\le
\frac\eta{100}.
$$
This is possible since $\sigma_T(R)\to0$ as $R\to\infty$. Then choose $\epsilon>0$ so 
small that
$$
M_T\,\sigma_T(\rho_0)\,\epsilon\le\frac\eta{100}\qquad\text{and}\qquad\frac{2\coth^2
(\rho_0/2)}{\pi c_0\sinh^2(\rho_0/2)}\,\epsilon\le\frac\eta{100}.
$$
Finally choose $g_0$ so that
$$
\frac{T+\gamma+\log T+1}{g_0}\le\frac\eta{100}\qquad\text{and}\qquad\frac{|C(g)-Ag|}g
\le\frac\eta{100}
$$
for $g\ge g_0$; the latter is possible because $C(g)=Ag+O(\log g)$.

We now add up. Let $X$ be as in the statement. Dividing the bound of Proposition~\ref
{prop:cX} by $g$ and using $\vol(X)\le4\pi g$ and $\nu_X(R)\le\epsilon$, we obtain
$$
\frac{|c_X|}g\le\frac{T+1}g+M_T\,\sigma_T(R)+M_T\,\sigma_T(\rho_0)\,\epsilon+\frac
{4\pi C_1}{c_1}\,e^{-c_1(T-1)}\le 4\cdot\frac\eta{100}=\frac\eta{25}.
$$
In the same way, Proposition~\ref{prop:logZ} and $T\ge 1$ give
$$
\frac{|\log Z_X'(1)|}g\le\frac{\gamma+\log T}g+M_T\,\sigma_T(R)+M_T\,\sigma_T(\rho_0)
\,\epsilon+\frac{4\pi C_1}{c_1T}\,e^{-c_1(T-1)}\le4\cdot\frac\eta{100}=\frac\eta{25}.
$$
Proposition~\ref{prop:I}, with $\lambda_1(X)\ge c_0$ and $g^2/(g-1)\le 2g$, gives
$$
\frac{I(X)}g\le\frac2{\pi c_0}\Big(\frac1{\sinh^2(R/2)}+\frac{\coth^2(\rho_0/2)}{\sinh^2
(\rho_0/2)}\,\epsilon\Big)\le 2\cdot\frac\eta{100}=\frac\eta{50}.
$$
Finally $|C(g)-Ag|/g\le\eta/100$. Inserting these four bounds into~\eqref{eq:uniform-start},
yields
$$
\frac{|\delta_\Fal(X)-Ag|}g\le 2\cdot\frac\eta{25}+6\cdot\frac\eta{25}+2\pi\cdot\frac\eta{50}
+\frac\eta{100}=\Big(\frac8{25}+\frac\pi{25}+\frac1{100}\Big)\eta<0.46\,\eta<\eta .
$$
This completes the proof of the claim.
\end{proof}

\begin{remark}
Effective bounds for $\delta_\Fal(X)$ in terms of geometric and spectral invariants of 
$X$ have also been obtained in~\cite{JK2014} and~\cite{Avd2021}.
\end{remark}

In view of inequality~\eqref{eq:upperBoundNU}, we have the following variant of 
Theorem~\ref{thm:uniform}.

\begin{corollary}\label{cor:uniform version}
For every $\eta>0$, $c_0>0$, and $\rho_0>0$, there exist $R\ge\rho_0$, $\tilde\epsilon
>0$, and $g_0>1$ with the following property. For every compact hyperbolic surface $X$ 
of genus $g\ge g_0$ with
$$
\lambda_1(X)\ge c_0,\qquad\sys(X)\ge 2\rho_0,\qquad G_X(2R)/\vol(X)\le\tilde\epsilon,
$$
we have that $|\delta_\Fal(X)-Ag|\le\eta g$.
\end{corollary}
\begin{proof}
The proof follows from Theorem~\ref{thm:uniform} and~\eqref{eq:upperBoundNU}. 
Namely, for a given $\eta>0$, we choose $R$ and $\epsilon$ as in the proof of 
Theorem~\ref{thm:uniform}, and then take 
$$
\tilde\epsilon=\frac{\epsilon}{4R\sqrt{\frac{\sinh^2R}{\sinh^2\rho_0}-1}}.
$$
This proves the claim.
\end{proof}

\subsection{Proof of Theorem~\ref{thm:congruence}}\label{sec:congruence}
Keep the notation of Subsection~\ref{sec:shimura-intro}, with $N\ge 3$.

\begin{lemma}\label{lem:systole}
Every $\gamma\in\Gamma_{\mathcal D}(N)\setminus\{1\}$ satisfies $|\Trd(\gamma)
-2|\ge N^2$. Hence, $\Gamma_{\mathcal D}(N)$ is torsion-free, does not contain $-1$, 
and $\sys(X_N)\ge 4\log N-2\log\frac32$.
\end{lemma}
\begin{proof}
Write $\gamma=1+Nx$ with $0\ne x\in\mathcal O$. Then,
$$
1=\Nrd(\gamma)=1+N\,\Trd(x)+N^2\,\Nrd(x),
$$
so $\Trd(x)=-N\Nrd(x)$ and
$$
\Trd(\gamma)-2=N\,\Trd(x)=-N^2\,\Nrd(x).
$$
Since $\mathcal D$ is a division algebra, $\Nrd(x)$ is a non-zero integer, so
$$
|\Trd(\gamma)-2|\ge N^2\qquad\text{and}\qquad|\Trd(\gamma)|\ge N^2-2\ge7.
$$
Thus $\gamma$ is hyperbolic. In particular $\gamma\ne -1$ and $\gamma$ 
is not elliptic. Its translation length satisfies $2\cosh(\ell(\gamma)/2)=|\Trd
(\gamma)|$. Using
$$
\operatorname{arccosh}y\ge\log\Big(2y-\frac1y\Big)\qquad(y\ge1)
$$
with $y=(N^2-2)/2$, we obtain
$$
\ell(\gamma)\ge 2\log\Big(N^2-2-\frac2{N^2-2}\Big)\ge 2\log(N^2-3)\ge 4\log 
N-2\log\tfrac32
\qquad(N\ge3),
$$
which proves the last claim.
\end{proof}

\begin{lemma}\label{lem:gap}
For every $N\ge 3$, the smallest non-zero eigenvalue of $X_N$ satisfies
$$
\lambda_1(X_N)\ge\frac14-\Big(\frac7{64}\Big)^2=\frac{975}{4096}.
$$
\end{lemma}
\begin{proof}
We pass to the adelic setting, following~\cite[Ch.~1]{GGPS1969} and~\cite{Gel75}. Let 
$\mathbb A$ be the adele ring of $\mathbb Q$, let $G=\mathcal D^\times$, viewed as an 
algebraic group over $\mathbb Q$, and let $Z$ be its centre. Since $\mathcal D$ is split 
at $\infty$, we have $G(\mathbb R)\cong\mathrm{GL}_2(\mathbb R)$ and $\mathcal D^1
(\mathbb R)\cong\mathrm{SL}_2(\mathbb R)$. Let $K_\infty=\mathrm{SO}_2(\mathbb R)
\cdot Z(\mathbb R)$ and let $K_f(N)\subset G(\mathbb A_f)$ be the open compact subgroup 
defined by the congruence condition $\gamma-1\in N\mathcal O$. The group $\mathcal D^1$
is simply connected and $\mathcal D^1(\mathbb R)$ is non-compact, so strong approximation 
holds for $\mathcal D^1$. It follows that $X_N=\Gamma_{\mathcal D}(N)\backslash\mathbb 
H$ is one of finitely many connected components of
$$
G(\mathbb Q)\backslash G(\mathbb A)/Z(\mathbb A)\,K_\infty\,K_f(N),
$$
and that functions on $X_N$ extend to functions on $G(\mathbb Q)Z(\mathbb A)\backslash 
G(\mathbb A)$ that are right invariant under $K_\infty\,K_f(N)$. See~\cite[Ch.~1]{GGPS1969} 
and~\cite[\S3]{Gel75}. Under this identification, the hyperbolic Laplacian corresponds, up to 
sign and normalization, to the Casimir operator of $G(\mathbb R)\cong\mathrm{GL}_2(\mathbb 
R)$.

Let $\phi$ be a Laplace eigenfunction on $X_N$ with eigenvalue $\lambda>0$. Its extension 
generates, under right translation by $G(\mathbb A)$, a representation of $G(\mathbb A)$ in
$L^2(G(\mathbb Q)Z(\mathbb A)\backslash G(\mathbb A))$. Since the quotient $G(\mathbb Q)
\backslash G(\mathbb A)/Z(\mathbb A)$ is compact, this space decomposes discretely into 
irreducible automorphic representations with finite multiplicities~\cite[Ch.~1]{GGPS1969}. 
Hence $\phi$ has a non-zero component in an irreducible automorphic representation $\pi=
\otimes_v\pi_v$ of $G(\mathbb A)$ with trivial central character, whose archimedean component 
$\pi_\infty$ is a representation of $\mathrm{GL}_2(\mathbb R)$ containing a $K_\infty$-fixed 
vector on which the Casimir operator acts by the scalar corresponding to $\lambda$.

The representation $\pi$ is infinite-dimensional. Indeed, the one-dimensional automorphic
representations of $G(\mathbb A)$ are of the form $\chi\circ\Nrd$ for a Hecke character 
$\chi$. They are trivial on $\mathcal D^1(\mathbb R)\cong\mathrm{SL}_2(\mathbb R)$, so
the corresponding functions on $X_N$ are constant and have eigenvalue $0$.

By the correspondence of~\cite[Thm.~16.1]{JL1970} (see also~\cite[\S10]{Gel75}), an
infinite-dimensional automorphic representation $\pi$ of $G(\mathbb A)$ corresponds to 
a cuspidal automorphic representation $\pi'$ of $\mathrm{GL}_2(\mathbb A)$ such that 
$\pi'_v\cong\pi_v$ at every place $v$ where $\mathcal D$ is split. Since $\mathcal D$ is 
split at $\infty$, we have $\pi'_\infty\cong\pi_\infty$. Thus, $\lambda$ is also the Laplace 
eigenvalue of a Maass cusp form of weight zero for a congruence subgroup of $\mathrm
{SL}_2(\mathbb Z)$ that generates $\pi'$.

Write $\lambda=\frac14+r^2$. If $\lambda<\frac14$, then $r=i\sigma$ with $0<\sigma<
\frac12$, and $\pi'_\infty$ belongs to the complementary series with parameter $\sigma$. 
The bound of~\cite[Prop.~2]{KS2003} towards the Ramanujan--Selberg conjecture gives 
$\sigma\le\frac7{64}$ for every cuspidal automorphic representation of $\mathrm{GL}_2
(\mathbb A)$ over $\mathbb Q$. Therefore, we have
$$
\lambda=\frac14-\sigma^2\ge\frac14-\Big(\frac7{64}\Big)^2=\frac{975}{4096}.
$$
If $\lambda\ge\frac14$ there is nothing to prove.
\end{proof}

\begin{lemma}\label{lem:genus}
The genus $g_{X_N}$ of $X_N$ tends to infinity as $N\to\infty$, and
$$
g_{X_N}\ll_{\mathcal D}N^3\prod_{p\mid N}\big(1+p^{-1}\big)\ll N^3\log\log N.
$$
\end{lemma}
\begin{proof}
A disc of radius $\sys(X_N)/2$ embeds in $X_N$, so
$$
4\pi(g_{X_N}-1)\ge 2\pi\big(\cosh(\sys(X_N)/2)-1\big),
$$
which tends to infinity by Lemma~\ref{lem:systole}. For the upper bound, since $-1\notin
\Gamma_{\mathcal D}(N)$, we get 
$$
4\pi(g_{X_N}-1)=\frac12\,\vol(\mathcal O^1\backslash\mathbb H)\cdot[\mathcal O^1:\Gamma_
{\mathcal D}(N)],
$$
and $[\mathcal O^1:\Gamma_{\mathcal D}(N)]$ is at most the number of elements of 
reduced norm $1$ in $(\mathcal O/N\mathcal O)^\times$. This number is multiplicative in 
$N$. For $p^k\,\|\,N$ it equals
$$
|\mathrm{SL}_2(\mathbb Z/p^k\mathbb Z)|=p^{3k}(1-p^{-2})
$$
if $p$ is unramified in $\mathcal D$, and
$$
\frac{p^{4k}(1-p^{-2})}{p^k(1-p^{-1})}=p^{3k}(1+p^{-1})
$$
if $p$ is ramified, because the reduced norm maps the local unit group onto $\mathbb Z_
p^\times$.
\end{proof}

\begin{proof}[Proof of Theorem~\ref{thm:congruence}]
Items (1) and (2) are Lemmas~\ref{lem:systole} and~\ref{lem:gap}. To prove (3), put
$$
u=\frac{\sys(X_N)}4\ge\log N-\frac12\log\frac32 .
$$
Then, $e^{u}\ge N\sqrt{2/3}\ge\sqrt6$, so
$$
\sinh u=\frac{e^u}2\big(1-e^{-2u}\big)\ge\frac5{12}\,e^u\qquad\text{and}\qquad\sinh^2u\ge
\frac{25}{144}\cdot\frac23\,N^2\ge\frac{N^2}9 .
$$
Proposition~\ref{prop:I}(1) and Lemma~\ref{lem:gap} give
$$
0\le I(X_N)\le\frac{2g_{X_N}}{\pi\cdot\frac{975}{4096}\cdot N^2/9}=\frac{18\cdot4096}{975\,\pi}
\cdot\frac{g_{X_N}}{N^2}\approx24.07\,\frac{g_{X_N}}{N^2}.
$$
By Lemma~\ref{lem:genus}, $N^2\gg_{\mathcal D,\epsilon}g_{X_N}^{2/3-\epsilon}$, which gives
$I(X_N)\ll g_{X_N}^{1/3+\epsilon}$. Since $\sys(X_N)\to\infty$, (H2) and (BS) hold, (H1) holds by
Lemma~\ref{lem:gap}, and Theorem~\ref{thm:main} gives the asymptotic for $\delta_\Fal(X_
N)$.
\end{proof}

\begin{remark}
The same argument applies to any sequence of principal congruence subgroups $\Gamma_
{\mathcal D}(\mathfrak N)$ for two-sided ideals $\mathfrak N$ whose systoles tend to infinity. 
The rates for $c_{X_N}$ and $\log Z'_{X_N}(1)$ obtained from Propositions~\ref{prop:cX} and
\ref{prop:logZ} can also be made explicit by choosing $T$ and $R$ as functions of $\sys(X_N)$. 
We have not optimized them.
\end{remark}

\subsection{Proof of Theorem~\ref{thm:random}}\label{sec:random}
We use the following consequence of Theorem~\ref{thm:uniform}. The probability measure 
$\mathbb P$ below denotes any of the three probability measures on random covers, 
Weil--Petersson, or Brooks--Makover model of random surfaces.

\begin{lemma}\label{lem:prob}
Let $\{X_n\}$ be a sequence of random compact hyperbolic surfaces with $\mathbb P\{g_
{X_n}\geq g\}\to1$ for every integer $g\ge 2$. Suppose that:
\begin{enumerate}
\item 
there is $c_0>0$ with $\mathbb P(\lambda_1(X_n)\ge c_0)\to1$;
\item 
for every $R>0$, $\nu_{X_n}(R)\to 0$ in probability;
\item 
for every $\delta>0$ there is $\rho_0>0$ with
$$
\limsup_{n\to\infty}\mathbb P\big(\sys(X_n)<2\rho_0\big)\le\delta .
$$
\end{enumerate}
Then $\delta_\Fal(X_n)/g_{X_n}\to A$ in probability.
\end{lemma}
\begin{proof}
Fix $\eta,\delta>0$, choose $\rho_0$ as in hypothesis (3), and let $R\ge\rho_0$, $\epsilon>0$, 
and $g_0$ be given
by Theorem~\ref{thm:uniform}. For $g_{X_n}\ge g_0$,
$$
\mathbb P\big(|\delta_\Fal(X_n)/g_{X_n}-A|>\eta\big)\le\mathbb P(\lambda_1(X_n)<c_0)+
\mathbb P(\sys(X_n)<2\rho_0)+\mathbb P(\nu_{X_n}(R)>\epsilon)+\mathbb P\{g_{X_n}<g_0\},
$$
whose $\limsup$ is at most $\delta$. As $\delta$ was arbitrary, the probability tends to $0$.
\end{proof}


\begin{proof}[Proof of Theorem~\ref{thm:random}(1)]
A uniformly random homomorphism $\phi\in\mathrm{Hom}(\pi_1(X_0),S_n)$ defines a cover $X_\phi$
of degree $n$ of $X_0$, which is connected with probability
$$
1-O\big(n^{2-2g_{X_0}}\big)
$$
by~\cite[Thm.~1.12(iv), Thm.~4.7]{LS2004}. We discard the complementary event. We verify the
hypotheses of Lemma~\ref{lem:prob}.

We begin with the systole. A closed geodesic on $X_n$ maps to a closed geodesic of the same length 
on $X_0$ (possibly traversed several times), so $\sys(X_n)\ge\sys(X_0)$ deterministically.

Next, we consider the spectral gap. By~\cite[Thm.~1.5]{MNP}, for every $\epsilon>0$, with probability 
tending to one, $X_n$ has no new eigenvalues below $\frac3{16}-\epsilon$. Hence, with probability
tending to one,
$$
\lambda_1(X_n)\ge c_0:=\min\big\{\lambda_1(X_0),\tfrac18\big\}.
$$

Finally we verify Benjamini--Schramm convergence. Assume $\sys(X_0)\ge 2\rho_0$ and fix $R\ge
\rho_0$. From~\cite[Section 4.1.]{Naud2023}, we quote the inequality $\lim_{n\to\infty}\mathbb E_n
[G_{X_n}(2R)]\le C(R,X_0)$ for some constant $C(R,X_0)$ depending on $X_0$ and $R$.  By 
Lemma~\ref{lem: upper bound NU}, since $\vol(X_n)=n\,\vol(X_0)$,
$$
\mathbb E_n\big[\nu_{X_n}(R)\big]\le 4R\sqrt{\frac{\sinh^2 R}{\sinh^2\rho_0}-1}\cdot\frac{C(R,X_0)}
{n\,\vol(X_0)}\longrightarrow 0,
$$
as $n\to\infty$. Markov's inequality gives $\nu_{X_n}(R)\to0$ in probability. This is~\cite[Cor.~1.6]{MP2023}, 
where the same argument is given.

Now Lemma~\ref{lem:prob} applies to complete the proof.
\end{proof}

We first explain why the failure of (H2) with high probability in the Weil--Petersson model is not a problem. 
Convergence in probability requires that for every $\eta>0$ and every $\epsilon>0$ the event $|\delta_\Fal
(X_g)/g-A|>\eta$ has probability at most $\epsilon$ for large $g$. Given $\epsilon$, we choose $\rho_0$ 
so small that $\sys(X_g)<2\rho_0$ has probability at most $\epsilon/2$ for all large $g$. This is possible 
because the limiting probability is $O(\rho_0^2)$. We then fix this $\rho_0$. On the complementary event, 
together with the spectral gap of~\cite{WX22} and the thin-part estimate of~\cite{Monk2022}, which hold 
with probability tending to one, the hypotheses of Theorem~\ref{thm:uniform} are satisfied with constants 
depending only on $\rho_0$, and hence only on $\epsilon$. Lemma~\ref{lem:prob} formalizes this argument.
Heuristically, a bounded number of short closed geodesics of length at least $2\rho_0$ affects only a region 
of bounded area, which is negligible compared with $\vol(X_g)\asymp g$. This is consistent with the 
degeneration asymptotics of~\cite{Jor1990,Wen1991}, where $\delta_\Fal$ becomes large only as geodesics 
are pinched. What the argument cannot do is let $\rho_0$ tend to zero with $g$, because the constants in 
Theorem~\ref{thm:uniform} grow as $\rho_0\to 0$. For this reason we obtain convergence in probability, but 
no explicit rate for the probability of the exceptional event.

\begin{proof}[Proof of Theorem~\ref{thm:random}(2)]
We begin with the spectral gap. By~\cite[Thm.~1]{WX22}, $\mathbb P_g(\lambda_1(X_g)\ge\frac18)\to1$.

Next we verify Benjamini--Schramm convergence. By~\cite[Thm.~2]{Monk2022}, for every $g\ge2$ and 
$L,M>0$ there is a set $\mathcal A_{g,L,M}\subset\mathcal M_g$ with
$$
1-\mathbb P_g(\mathcal A_{g,L,M})=O\Big(\frac{Le^{2L}}M\Big),
$$
the implied constant being absolute, such that every $X\in\mathcal A_{g,L,M}$ satisfies
$$
\vol\{x\in X:\InjRad_X(x)<L\}\le e^LM .
$$
With $L=R$ fixed and $M=g^{1/2}$ this gives $\nu_{X_g}(R)\to 0$ in probability.

Finally we consider the systole. By~\cite[Thm.~4.1]{MP2019}, for $0\le a<b$ the number of primitive closed 
geodesics on $X_g$ with length in $[a,b]$ converges in distribution to a Poisson variable with mean
$$
\lambda_{[a,b]}=\int_a^b\frac{e^t+e^{-t}-2}{2t}\,dt .
$$
Hence, as stated in~\cite[\S1, \S5]{MP2019}, we have
$$
\lim_{g\to\infty}\mathbb P_g\big(\sys(X_g)\le b\big)=1-e^{-\lambda_{[0,b]}},
$$
which tends to $0$ as $b\to0$ since $\lambda_{[0,b]}\sim b^2/4$. Alternatively, the bound $\mathbb P_g
(\sys(X_g)\le\epsilon)\le C\epsilon^2$, uniform in $g$, suffices (see~\cite{Mir2013}). So for every $\delta>0$ 
there is $\rho_0$ with $\limsup_g\mathbb P_g(\sys(X_g)<2\rho_0)\le\delta$.

Now Lemma~\ref{lem:prob} applies to complete the proof.
\end{proof}

\begin{proof}[Proof of Theorem~\ref{thm:random}(3)]
In the Brooks--Makover random model $g_n\geq n/4 +1$ with probability tending to one (see~\cite{BM04}). 
Moreover, hypotheses~(1) and~(3) of Lemma~\ref{lem:prob} are proved in~\cite[Theorem 2.2.]{BM04}, parts~(a) 
and~(c), respectively (see also~\cite{SW26} for a recent result proving the optimal spectral gap). It remains to 
prove hypothesis~(2). Fix $R>0$ and $\epsilon>0$. We use~\cite[Section 4.2.]{Naud2023}, which is based on 
counting closed geodesics and results of Petri~\cite{Pe17}. Namely, the conclusion right after~\cite[Proposition 
4.1.]{Naud2023} with $L=e^{2R}$ states that the inequality $G_{S_n^C}(2R)\le\tilde{c}\,\vol(S_n^C)^{\vartheta}$ 
holds true with high probability as $n\to\infty$ for any choice of $\vartheta\in(0,1)$ and a constant $\tilde{c}$ that 
is independent of $n$.

Let $\rho_0>0$ be as in~\cite[Theorem 2.2(c)]{BM04}, so that $\mathbb P(\mathrm{sys}(S_n^C)\ge 2\rho_0)
\to 1$. On this event intersected with $\{G_{S_n^C}(2R)\le\tilde c\,\vol(S_n^C)^{\vartheta}\}$ (with probability 
tending to one), inequality~\eqref{eq:upperBoundNU} gives $\nu_{S_n^C}(R)\le\epsilon$ for large $n$. For $R
\le\rho_0$, we have $\nu_{S_n^C}(R)=0$. Thus, hypothesis~(2) of Lemma~\ref{lem:prob} holds true as well.
\end{proof}

\section{Reuniformizing at cusps and elliptic points}\label{sec:filling}

In this section we provide the preparations for the proof of Theorem~\ref{thm:modular} given in Section~\ref
{sec:modular}, as well as the power-saving bounds given in Section~\ref{sec:power-saving}. The construction 
will be local. We are in a situation where disjoint neighborhoods of the cusps and of the elliptic points become 
arbitrarily large as the level grows. We can therefore choose regions around these points that are large, but of 
a fixed size independent of the level, and replace the metric on each of them by an explicit model metric. The 
construction is similar to the computations in~\cite{JL96}, where neighborhoods of the cusps of degenerating 
hyperbolic Riemann surfaces of finite volume are truncated and compared with explicit models. Here more care 
is paid to the precise computations and asymptotics. We also treat elliptic points, we require the interpolating 
metric to be conformal for the complex structure of $X$, and we compute explicitly all constants that enter the 
exponents of the power-savings.

Faltings's delta function of a modular curve is computed with the hyperbolic metric that uniformizes the compact 
Riemann surface. For $\Gamma_0(N)$, say, the open curve $Y_0(N)=\Gamma_0(N)\backslash\mathbb H$ has 
cusps and, for suitable $N$, elliptic points of order $2$ or $3$. The compact surface $X_0(N)$ is obtained by 
adding the cusps and using the local coordinate $\zeta=z^k$ at an elliptic point of order $k$, and its uniformizing 
group is not $\Gamma_0(N)$. This is the convention of~\cite[\S5]{JK2009}. The only restriction on $N$ is that 
$X_0(N)$ has genus at least $2$, so that it carries a hyperbolic metric, and this excludes only finitely many $N$.
Evaluating the expression in Proposition~\ref{prop:JK}(2) for the orbifold metric of $Y_0(N)$ instead, as suggested 
in~\cite[Rem.~3.9]{JK2009}, gives a different quantity, which we do not study here.

The hypotheses (H1), (H2), and (BS) concern the uniformizing metric of $X$, whereas the arithmetic information 
is available for the orbifold metric of $Y=\Gamma\backslash\mathbb H$. In this section we compare the two metrics. 
We construct model metrics near the cusps and elliptic points (Lemmas~\ref{lem:model} and~\ref{lem:conformal}), 
show that the two metrics are uniformly close away from these points (Theorem~\ref{thm:filling}), and deduce that 
the spectral gap, a lower bound for the systole, and Benjamini--Schramm convergence pass from $Y$ to $X$
(Theorem~\ref{thm:filling-criterion}). Section~\ref{sec:modular} applies this to the modular curves, and Section
\ref{sec:power-saving} makes the estimates quantitative to obtain the power-savings.

\subsection{Setup}
Let $\Gamma\subset\mathrm{PSL}_2(\mathbb R)$ be a Fuchsian group of the first kind, possibly with parabolic 
and elliptic elements, and let $Y=\Gamma\backslash\mathbb H$ with its hyperbolic orbifold metric $ds_Y^2$. Let 
$X$ be the compact Riemann surface obtained by adding the cusps (the complex structure at an elliptic point of 
order $k$ is given by the $k$-th power of a local coordinate), and assume $g_X\ge2$, so that $X$ carries its own 
hyperbolic metric $ds_X^2$. We call the cusps and the elliptic points of $Y$ its \emph{singular points}. Let $n_Y$
be their number.

In polar coordinates the standard neighborhoods of singular points are rotationally symmetric, equipped with the
hyperbolic metric
$$
ds_{\mathrm{model}}^2=d\tau^2+F(\tau)^2\,d\phi^2\qquad(\phi\in\mathbb R/2\pi\mathbb Z),
$$
with warping function
$$
F(\tau)=\begin{cases}\dfrac1k\sinh\tau\quad(\tau\in\mathbb R_{>0})&\text{at an elliptic point of order }k, \\[2mm]
\dfrac1{2\pi}e^\tau\quad\quad(\tau\in\mathbb R)&\text{at a cusp}.\end{cases}
$$
The standard neighborhood of an elliptic point of order $k$ with coordinates $(\tau,\phi)$, where $\tau$ is
the hyperbolic distance to the elliptic point and $\phi$ is the angular coordinate, is identified with the part
of the unit disc $\mathbb D=\{z\in\mathbb C:|z|<1\}$ centered at a lift of the elliptic point, where the angle
$\theta=\arg z$ is taken modulo $2\pi/k$. The unit disc $\mathbb{D}$ is equipped with the hyperbolic metric 
$4|dz|^2/(1-|z|^2)^2$. The identification is obtained via
\begin{equation}\label{relA}
|z|=\tanh\frac{\tau}{2},\qquad\theta=\frac{\phi}{k}.
\end{equation}
Observing that $1-\tanh^2(\tau/2)=\cosh^{-2}(\tau/2)$, we compute using the above identifications
$$
\frac{4\,d|z|^2}{(1-|z|^2)^2}=d\tau^2,\qquad\frac{4|z|^2d\theta^2}{(1-|z|^2)^2}=4\sinh^2\frac\tau2\cosh^2\frac
\tau2\,d\theta^2=\frac{\sinh^2\tau}{k^2}\,d\phi^2,
$$
which is the polar form of the hyperbolic metric (see~\cite[\S7.2]{Bea83}) and gives the warping function $F
(\tau)=\frac1k\sinh\tau$. The same radial function appears in the elliptic Eisenstein series of~\cite{vP,JKvP10}.

The standard neighborhood of a cusp of width $h$, conjugated to $\infty$, with coordinates $(\tau,\phi)$, where 
$\tau$ is the hyperbolic distance to the cusp and $\phi$ is the angular coordinate, is identified with the part of 
the upper half-plane $\mathbb H=\{z\in\mathbb C:z=x+iy,\,y>0\}$, where $x\in\mathbb R/h\mathbb Z$. The 
upper half-plane $\mathbb H$ is equipped with the hyperbolic metric $(dx^2+dy^2)/y^2$. The identification is 
obtained via
\begin{equation}\label{relB}
x=\frac{h\,\phi}{2\pi},\qquad y=he^{-\tau}.
\end{equation}
Using the above identifications, we compute
$$
\frac{dy^2}{y^2}=d\tau^2,\qquad\frac{dx^2}{y^2}=\frac{e^{2\tau}}{4\pi^2}\,d\phi^2,
$$
which gives the warping function  $F(\tau)=\frac1{2\pi}e^\tau$. The circle described by keeping $\tau$ constant 
is a horocycle of length $e^\tau$. The cusp itself is obtained as the limit $\tau\to-\infty$.

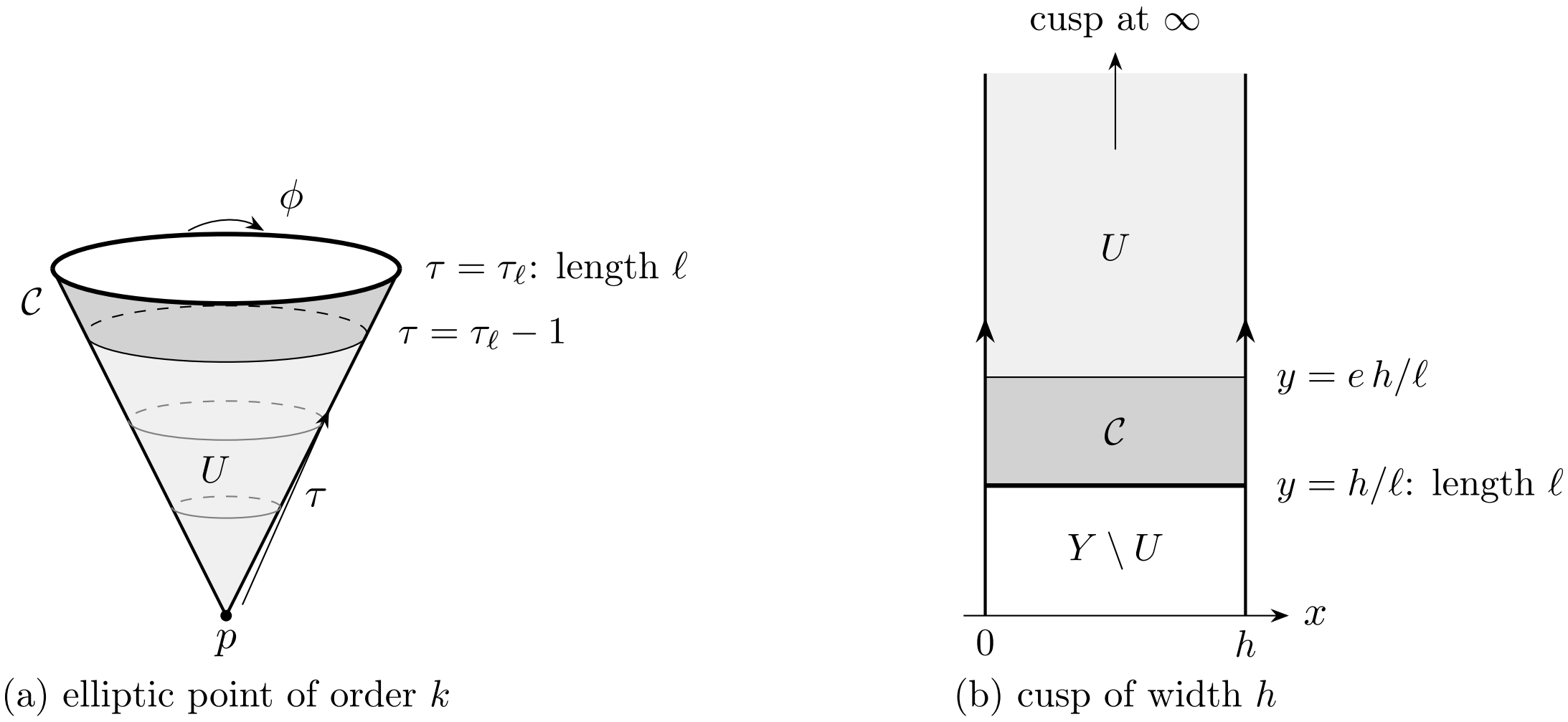
\begin{figure}[ht]
\centering
\begin{tikzpicture}[scale=1,>=Stealth]
\begin{scope}
\fill[gray!35] (-1.6,3.2) arc[start angle=180,end angle=360,x radius=1.6,y radius=0.32]
-- (1.3,2.6) arc[start angle=0,end angle=-180,x radius=1.3,y radius=0.26] -- cycle;
\fill[gray!12] (0,0) -- (-1.3,2.6) arc[start angle=180,end angle=360,x radius=1.3,y radius=0.26] -- cycle;
\draw[thick] (0,0) -- (-1.6,3.2);
\draw[thick] (0,0) -- (1.6,3.2);
\foreach \h/\r in {1.0/0.5,1.8/0.9}{
\draw[gray] (-\r,\h) arc[start angle=180,end angle=360,x radius=\r,y radius=0.2*\r];
\draw[gray,dashed] (\r,\h) arc[start angle=0,end angle=180,x radius=\r,y radius=0.2*\r];}
\draw (-1.3,2.6) arc[start angle=180,end angle=360,x radius=1.3,y radius=0.26];
\draw[dashed] (1.3,2.6) arc[start angle=0,end angle=180,x radius=1.3,y radius=0.26];
\draw[very thick] (-1.6,3.2) arc[start angle=180,end angle=360,x radius=1.6,y radius=0.32];
\draw[very thick] (1.6,3.2) arc[start angle=0,end angle=180,x radius=1.6,y radius=0.32];
\fill (0,0) circle (1.5pt) node[below] {$p$};
\draw[->] (0.15,0.1) -- node[right,pos=0.55] {$\tau$} (0.95,1.9);
\draw[->] (-0.35,3.55) arc[start angle=120,end angle=60,radius=0.7] node[above right] {$\phi$};
\node[anchor=west,font=\small] at (1.7,3.2) {$\tau=\tau_\ell$: length $\ell$};
\node[anchor=west,font=\small] at (1.45,2.6) {$\tau=\tau_\ell-1$};
\node[font=\small] at (0,-0.75) {(a) elliptic point of order $k$};
\node[font=\small] at (-0.1,1.35) {$U$};
\node[anchor=east,font=\small] at (-1.55,2.9) {$\mathcal C$};
\end{scope}
\begin{scope}[xshift=7.0cm]
\def\h{2.4}
\fill[gray!12] (0,1.2) rectangle (\h,5.0);
\fill[gray!35] (0,1.2) rectangle (\h,2.2);
\draw[thick,postaction={decorate},decoration={markings,mark=at position 0.55 with {\arrow{>}}}] (0,0) -- (0,5.0);
\draw[thick,postaction={decorate},decoration={markings,mark=at position 0.55 with {\arrow{>}}}] (\h,0) -- (\h,5.0);
\draw[very thick] (0,1.2) -- (\h,1.2);
\draw (0,2.2) -- (\h,2.2);
\draw[->] (-0.2,0) -- (\h+0.4,0) node[right] {$x$};
\node[below,font=\small] at (0,0) {$0$};
\node[below,font=\small] at (\h,0) {$h$};
\draw[->] (\h/2,4.3) -- (\h/2,5.2) node[above,font=\small] {cusp at $\infty$};
\node[anchor=west,font=\small] at (\h+0.15,1.2) {$y=h/\ell$: length $\ell$};
\node[anchor=west,font=\small] at (\h+0.15,2.2) {$y=e\,h/\ell$};
\node[font=\small] at (\h/2,3.4) {$U$};
\node[font=\small] at (\h/2,1.7) {$\mathcal C$};
\node[font=\small] at (\h/2,0.6) {$Y\setminus U$};
\node[font=\small] at (\h/2,-0.75) {(b) cusp of width $h$};
\end{scope}
\end{tikzpicture}
\caption{The $\ell$-neighborhood $U=\{(\tau,\phi):\tau<\tau_\ell,\,\phi\in\mathbb R/2\pi\mathbb Z\}$ near (a) an 
elliptic point and (b) a cusp, with the collar $\mathcal C=\{(\tau,\phi):\tau_\ell-1<\tau<\tau_\ell,\,\phi\in\mathbb 
R/2\pi\mathbb Z\}$ shaded dark. In (b), the coordinates are those of the upper half-plane, with $y=he^{-\tau}$, 
so that $y=h/\ell$ corresponds to $\tau=\tau_\ell$ and $y=e\,h/\ell$ to $\tau=\tau_\ell-1$, and the sides $x=0$ 
and $x=h$ are identified.}\label{fig:neighborhoods}
\end{figure}

For $\ell>0$, let $\tau_\ell$ be defined by $2\pi F(\tau_\ell)=\ell$, so that the circle $\{(\tau,\phi):\tau=\tau_\ell,\,
\phi\in\mathbb R/2\pi\mathbb Z\}$ has length $\ell$. Explicitly, we have
\begin{equation}\label{eq:tau-ell}
\sinh\tau_\ell=\frac{k\ell}{2\pi}\quad\text{at an elliptic point of order }k,\qquad\tau_\ell=\log\ell\quad\text{at a 
cusp},
\end{equation}
so that $\tau_\ell=\log\ell+O(1)$ in both cases. We call $U=\{(\tau,\phi):\tau<\tau_\ell,\,\phi\in\mathbb R/2\pi
\mathbb Z\}$ the \emph{$\ell$-neighborhood} of the singular point. In both cases it is a neighborhood of the 
singular point, and its boundary circle has length $\ell$ (see Figure~\ref{fig:neighborhoods}). We call the 
annulus $\mathcal C=\{(\tau,\phi):\tau_\ell-1<\tau<\tau_\ell,\,\phi\in\mathbb R/2\pi\mathbb Z\}$ the \emph
{collar} of $U$.

Since the area element of $ds_{\mathrm{model}}^2$ is $F(\tau)\,d\tau\,d\phi$, the areas of $U$ and of its 
collar $\mathcal C$ with respect to the metric of $Y$ are as follows. At an elliptic point of order $k$, by
\eqref{eq:tau-ell},
\begin{align*}
\mathrm{area}(U)&=\frac{2\pi}k\big(\cosh\tau_\ell-1\big)=\frac{2\pi}k\Big(\sqrt{1+\big(\tfrac{k\ell}{2\pi}\big)^
2}-1\Big)\le\ell, \\
\mathrm{area}(\mathcal C)&=\frac{2\pi}k\big(\cosh\tau_\ell-\cosh(\tau_\ell-1)\big).
\end{align*}
At a cusp, by~\eqref{eq:tau-ell},
$$
\mathrm{area}(U)=\int_{-\infty}^{\tau_\ell}e^\tau\,d\tau=\ell,\qquad\mathrm{area}(\mathcal C)=(1-e^{-1})
\,\ell.
$$

In both cases the area of $U$ is at most $\ell$, and the area of the collar $\mathcal C$ is comparable to 
$\ell$ for large $\ell$. Lemma~\ref{lem:model}(3) below shows that this is preserved by the change of metric, 
since the interpolating disc again has area $O(\ell)$. Thus the area of the disc that replaces $U$ and the 
area of its collar $\mathcal C$ are of the same order in $\ell$. Ultimately, we will apply these results with 
$\ell$ large but fixed, independent of the level, so that these areas are bounded while the area of $Y$ tends 
to infinity.

The preceding observations are local, since they concern a single singular point. Globally, the metric is 
changed on the union of the $n_Y$ neighborhoods $U_1,\ldots,U_{n_Y}$, whose total area is $O(n_Y\,
\ell)$. For the modular curves we have $n_Y=o(g_X)$, see Section~\ref{sec:modular}, so that for fixed 
$\ell$ this total area is a vanishing proportion of the area $4\pi(g_X-1)$ of $X$.

Let $\ell\ge1$. We say that $\Gamma$ is \emph{$\ell$-separated} if the $\ell$-neighborhoods $U_1,\ldots,U_
{n_Y}$ of all singular points of $Y$ are embedded and are pairwise at $Y$-distance at least $1$. For an elliptic 
point $p\in Y$ of order $k$ with lift $\tilde p\in\mathbb H$, embeddedness means that
$$
d(\tilde p,\gamma\tilde p)\ge 2\tau_\ell\qquad\text{for all }\gamma\notin\mathrm{Stab}(\tilde p).
$$
We write $U=\bigcup_{j=1}^{n_Y}U_j$ for the union of these neighborhoods and $Y^{\mathrm{th}}=Y\setminus 
U$ for its complement. We call $Y^{\mathrm{th}}$ the \emph{thick part} of $Y$, following the terminology of the 
thick--thin decomposition in the geometry of hyperbolic surfaces (see \cite[Ch.~4]{Bus92}), where $U$ is called 
the thin part .

For $p\in Y$ not an elliptic point with a lift $\tilde p\in\mathbb H$, the injectivity radius of $Y$ at $p$ is
$$
\InjRad_Y(p)=\frac12\min\big\{d(\tilde p,\gamma\tilde p):\gamma\in\Gamma\setminus\{1\}\big\},
$$
and we put
$$
\theta_Y:=\inf_{p\in Y^{\mathrm{th}}}\InjRad_Y(p),
$$
the smallest injectivity radius of the thick part of $Y$.

We derive the comparison between $X$ and $Y$ from first principles, rather than from general results with 
unspecified constants, in order to make the power-saving bounds explicit. Constants that affect the exponents 
in Section~\ref{sec:power-saving} are computed explicitly, and the remaining ones are denoted by $C$.

\subsection{A model metric}
\begin{lemma}\label{lem:model}
There are absolute constants $C,\,\ell_0>0$ with the following property. Let $F$ be one of the warping functions 
above and $\ell\ge\ell_0$. Then, there is $r_2\ge 1$ and a $C^3$ rotationally symmetric metric $ds_{\mathrm{int}}
^2=dr^2+f(r)^2d\phi^2$, with warping function $f$, on the disc $D=\{(r,\phi):r<r_2,\,\phi\in\mathbb R/2\pi\mathbb 
Z\}$ such that the following holds:
\begin{enumerate}
\item 
The annulus $\mathcal C'=\{(r,\phi):r_2-1<r<r_2,\,\phi\in\mathbb R/2\pi\mathbb Z\}$ is isometric to the collar 
$\mathcal C$ of $U$ via the identification $\tau=r-r_2+\tau_\ell$.
\item 
The Gaussian curvature $K_{\mathrm{int}}$ of the metric $ds_{\mathrm{int}}^2$ satisfies $|K_{\mathrm{int}}+1|
\le C\ell^{-2}$.
\item 
For $r_2\ge 3$ the inequality $|r_2-\log\ell|\le C$ holds, and $\mathrm{area}(D)\le C\ell$.
\end{enumerate}
\end{lemma}

\begin{remark}\label{rem:model-idea}
The idea of Lemma~\ref{lem:model} is as follows. On the annulus $\mathcal C'$, the warping function $f$ agrees 
with the shifted model warping function $F(r-r_2+\tau_\ell)$, so that the new metric agrees with the metric of $Y$ 
on the collar $\mathcal C$ of $U$, and hence also on the region of $Y$ beyond it, away from the singular point.  
The change of metric is made only from the annulus $\mathcal C'$  inward, towards the elliptic point or the cusp, 
where the neighborhood $U$ is replaced by a disc which, on $\{(r,\phi):r\le r_2-2,\,\phi\in\mathbb R/2\pi\mathbb Z\}$,
is isometric to a neighborhood of the origin in the hyperbolic disc $\mathbb D$. In between, on $\{(r,\phi):r_2-2<r
<r_2-1,\,\phi\in\mathbb R/2\pi\mathbb Z\}$, the two metrics are interpolated. By (2) and (3), this change is small. 
The curvature stays within $C\ell^{-2}$ of $-1$, and the disc $D$ has radius at most $\log\ell+C$ and area $O(\ell)$, 
of the same order as the area of $U$.

The shift $s=\tau_\ell-r_2$ between the coordinate $r$ of the disc $D$ and the coordinate $\tau$ of the model
$U$, in assertion (1), is bounded. In fact, the proof shows that
$$
s=\log k+O(\ell^{-2})\quad\text{at an elliptic point of order }k,\qquad s=\log\pi+O(\ell^{-2})\quad\text{at a cusp}.
$$
In particular, at an elliptic point the disc $D$ has radius $r_2=\tau_\ell-\log k+O(\ell^{-2})$, slightly less than the 
radius $\tau_\ell$ of $U$, while at a cusp the infinitely long neighborhood $U$ is replaced by the disc $D$ of 
radius $r_2=\tau_\ell-\log\pi+O(\ell^{-2})$.

In summary, the new metric agrees exactly with the metric of $Y$ outside the replaced neighborhoods and on 
their collars, it has a smooth center, near which it is exactly hyperbolic, it is of class $C^3$, and, as we show in 
Lemma~\ref{lem:conformal}, it is conformal for the complex structure of $X$.
\end{remark}

\begin{proof}[Proof of Lemma~\ref{lem:model}]
The constant $\ell_0$ enters only through the two conditions $\tau_\ell\ge 3$ and $F(\tau_\ell-1)\ge 4.4$, which 
we require for all $\ell\ge\ell_0$ and all warping functions $F$ above. The first is used to control the function $b$ 
below, and the second to find the parameter $r_1$. Both conditions hold for $\ell\ge 100$, since for $\ell=100$ 
one has $\tau_\ell\ge 4.15$ and $F(\tau_\ell-1)\ge 5.84$ in all cases, and both quantities increase with $\ell$. 
Thus $\ell_0=100$ suffices.

The construction is as follows. Near the center we keep the hyperbolic metric of $\mathbb D$, written in geodesic 
polar coordinates, that is, $f(r)=\sinh r$. On the collar we use the model warping function $F$, and in between we 
interpolate the logarithmic derivative $u=f'/f$ rather than $f$ itself, which keeps the curvature close to $-1$. In 
terms of $u$, the curvature is
$$
K_{\mathrm{int}}=-\frac{f''}f=-(u'+u^2).
$$
We now define the warping function $f$ precisely. Put $u_F=F'/F$. Thus $u_F(\tau)=\coth\tau$ at an elliptic point 
and $u_F\equiv 1$ at a cusp. Let $\chi:\mathbb R\to[0,1]$ be $0$ on $(-\infty,0]$, $1$ on $[1,\infty)$, and
$$
\chi(x)=6x^5-15x^4+10x^3\qquad(0\le x\le1).\footnotemark
$$
\footnotetext{This polynomial is a convenient example, but certainly not the only possibility. Any $C^2$ function 
with these boundary values and a bounded non-negative derivative would do, and would only change the 
numerical constants below.} \hspace*{-1mm}Then, $\chi\in C^2$ and $0\le\chi'(x)=30x^2(1-x)^2\le\frac{15}8$. 
For a parameter $r_1\ge 1$, define $f$ by $f(r)=\sinh r$ for $r\le r_1$ and, for $r\ge r_1$, by
$$
f(r)=\sinh r_1\cdot\exp\int_{r_1}^r u(r')\,dr',
$$
with
$$
u(r)=\big(1-\chi(r-r_1)\big)\coth r+\chi(r-r_1)\,u_F(r-r_1-2+\tau_\ell).
$$
Then, $u\in C^2$, $f\in C^3$ with $f(r)=\sinh r$ for $r\le r_1$, and, for $r\ge r_1$, we have
$$
u(r)=u_F(r-r_1-2+\tau_\ell)=\frac{F'}F(r-r_1-2+\tau_\ell),
$$
so that $f$ and the shifted model warping function $F(r-r_1-2+\tau_\ell)$ have the same logarithmic derivative
there.

Next we compute the curvature on the interpolation interval $[r_1,r_1+1]$. Write $a(r)=\coth r$ and $b(r)=u_F
(r-r_1-2+\tau_\ell)$. Both $a(r)$ and $b(r)$ satisfy the Riccati equation $y'=1-y^2$, namely $a(r)$ for all $r>0$, 
and $b(r)$ for all $r$ with $r-r_1-2+\tau_\ell>0$, since $\coth\tau$ satisfies it for $\tau>0$. Since $\tau_\ell\ge
3>2$, this includes the interval $[r_1,\infty)$, where we use it. For a cusp, $F(\tau)=e^\tau/2\pi$, so that $u_F=
F'/F\equiv1$ and $b(r)\equiv1$ is the constant solution of this equation. A direct computation gives the identity
\begin{equation}\label{eq:curv-identity}
u'+u^2=1-\chi(1-\chi)(a-b)^2+\chi'\,(b-a)\qquad\text{on }[r_1,r_1+1].
\end{equation}
Since $K_{\mathrm{int}}=-(u'+u^2)$, this gives the formula
$$
K_{\mathrm{int}}+1=\chi(1-\chi)\,(a-b)^2+\chi'\,(a-b)\qquad\text{on }[r_1,r_1+1],
$$
where $\chi$ and $\chi'$ are evaluated at $r-r_1$. On $[r_1,r_1+1]$ both $a$ and $b$ lie in $[1,\coth m]$ with 
$m=\min(r_1,\tau_\ell-2)$, so $|a-b|\le\delta_m:=\coth m-1$. Since $0\le\chi(1-\chi)\le\frac14$ and $0\le\chi'\le
\frac{15}8$, we obtain
\begin{equation}\label{eq:curv-bound}
|K_{\mathrm{int}}+1|\le\tfrac{15}8\,\delta_m+\tfrac14\,\delta_m^2 ,
\end{equation}
while $K_{\mathrm{int}}=-1$ exactly outside $[r_1,r_1+1]$.

We now study the value of $f$ at the end of the interpolation interval, which will determine the
choice of $r_1$. Put
$$
\Lambda(r_1):=f(r_1+1)=\sinh r_1\cdot\exp\int_{r_1}^{r_1+1}u(r)\,dr.
$$
This value depends only on $u$ on the interval $[r_1,r_1+1]$, and it depends continuously on $r_1$. For $r_1\ge
1$ it satisfies
$$
e\sinh r_1\le \Lambda(r_1)\le e^{\coth1}\sinh r_1,
$$
because $u(r)\in[1,\coth1]$ for $r\in[r_1,r_1+1]$. To see this, note that $a(r)=\coth r$ lies in $[1,\coth1]$, since 
$r\ge r_1\ge1$. Similarly, $b(r)$ is either $1$, or $\coth$ evaluated at $r-r_1-2+\tau_\ell\ge\tau_\ell-2\ge 1$, so 
it also lies in $[1,\coth1]$. Since $u(r)$ is a convex combination of $a(r)$ and $b(r)$, the claim follows.

Next we choose $r_1$. By the upper bound, $\Lambda(1)\le e^{\coth1}\sinh1<4.4$, and by the lower bound,
$\Lambda(r_1)\to\infty$ as $r_1\to\infty$. Hence the continuous function $\Lambda$ takes the value $F(\tau_
\ell-1)$ for some $r_1\ge 1$, as soon as $F(\tau_\ell-1)\ge 4.4$. This holds for $\ell$ large, since $F(\tau_\ell-
1)\asymp\ell$. Indeed, at a cusp $F(\tau_\ell-1)=e^{\tau_\ell-1}/2\pi=\ell/(2\pi e)$, since $e^{\tau_\ell}=\ell$. At 
an elliptic point of order $k$, the identity $\sinh(\tau-1)=e^{-1}\sinh\tau-e^{-\tau}\sinh1$ and $\sinh\tau_\ell=k
\ell/2\pi$ give
$$
F(\tau_\ell-1)=\frac1k\sinh(\tau_\ell-1)=\frac{\ell}{2\pi e}-\frac{e^{-\tau_\ell}\sinh1}k,
$$
which differs from $\ell/(2\pi e)$ by less than $1$. We fix such an $r_1$.

We now verify assertion (1). For this choice of $r_1$, the function $f(r)$ and the shifted model warping function 
$F(r-r_1-2+\tau_\ell)$ have the same value at $r=r_1+1$, since $f(r_1+1)=\Lambda(r_1)=F(\tau_\ell-1)$, and 
they have the same logarithmic derivative there. Moreover, both satisfy the equation $y''=\big(u_F^2+u_F'\big)
\,y$ on $[r_1+1,\infty)$, where $u_F$ is evaluated at $r-r_1-2+\tau_\ell$. Therefore, they agree on $[r_1+1,
\infty)$, and assertion (1) holds with $r_2=r_1+2$.

It remains to prove (2) and (3). Since $F(\tau_\ell-1)\asymp\ell$, the bounds for $\Lambda(r_1)$ give $e^{r_1}
\asymp\ell$, so that $r_1=\log\ell+O(1)$. Also $\tau_\ell=\log\ell+O(1)$, so that $m=\min(r_1,\tau_\ell-2)\ge\log
\ell-O(1)$ and $\delta_m=\coth m-1=O(\ell^{-2})$. Now (2) follows from~\eqref{eq:curv-bound}. Finally, $r_2=
r_1+2$ satisfies $|r_2-\log\ell|\le C$ and $r_2\ge 3$, since $r_1\ge1$. The area of the disc $D$ is
$$
\mathrm{area}(D)=2\pi\int_0^{r_2}f(r)\,dr\le C\int_0^{r_2}e^{r}\,dr=O(\ell),
$$
which proves (3).
\end{proof}

The parameter $\ell$ is a length that determines a finite portion of the infinite cone and of the infinite cusp, 
so that we consider a finite truncation of each. Truncations of this kind are also used in~\cite{JL96}, as 
mentioned at the beginning of this section. To obtain explicit constants we have to fix a value of $\ell$. Any 
sufficiently large value would do, and we take $\ell=200$.

\begin{lemma}\label{lem:model200}
Let $\ell=200$. For elliptic points of order $k\in\{2,3\}$ and for the cusp the construction in the proof of 
Lemma~\ref{lem:model} can be carried out with $r_1\in[2,\,2.167]$, so that $r_2=r_1+2\in[4,\,4.167]$. 
Then, with $\delta_2:=\coth2-1<0.03732$, the following hold:
\begin{enumerate}
\item 
$|K_{\mathrm{int}}+1|\le\eta_{200}:=0.0704$.
\item 
The logarithmic derivative $u=f'/f$ from the proof of Lemma~\ref{lem:model} satisfies $1\le u\le1+\delta_2$ 
on $[r_2-2,r_2]$, hence
$$
\sinh(r_2-2)\,e^{r-r_2+2}\le f(r)\le\sinh(r_2-2)\,e^{(1+\delta_2)(r-r_2+2)}\qquad(r\in[r_2-2,r_2]).
$$
\end{enumerate}
\end{lemma}

\begin{proof}
We have $\tau_{200}=\log 200>5.29$ for the cusp, and
$$
\tau_{200}=\operatorname{arcsinh}\Big(\frac{200k}{2\pi}\Big)>4.84
$$
for elliptic points of order $k=2,3$. So $\tau_{200}-2>2$. Recall that the function $\Lambda(r_1)=f(r_1+1)=
\sinh r_1\exp\int_{r_1}^{r_1+1}u(r)\,dr$ from the proof of Lemma~\ref{lem:model} is continuous in $r_1$.

The construction of Lemma~\ref{lem:model} works for every value of the parameter $r_1\ge 1$, and the
only requirement on $r_1$ is the matching condition $\Lambda(r_1)=F(\tau_{200}-1)$. Recall that $r_2=
r_1+2$. We may therefore look for a solution with $r_1\ge 2$, which gives better constants, by which we 
mean better bounds for the curvature error $|K_{\mathrm{int}}+1|$, for the value $\Lambda(r_1)$ and 
hence the range of $r_1$, and for the warping function $f$ and its logarithmic derivative $u=f'/f$ on 
$[r_2-2,r_2]$.

Indeed, for $r_1\ge 2$ and $r\in[r_1,r_1+2]$, we have $a(r)=\coth r\in[1,\coth2]$, since $r\ge 2$, and 
$b(r)\in[1,\coth2]$, since its argument satisfies $r-r_1-2+\tau_{200}\ge\tau_{200}-2>2$. Hence $a$, $b$,
and $u$ take values in $[1,\coth2]$, and
$$
e\sinh r_1\le\Lambda(r_1)\le e^{\coth2}\sinh r_1 .
$$

Next we compute the value $F(\tau_{200}-1)$, which $\Lambda(r_1)$ has to attain. Using $\sinh(\tau-1)=
e^{-1}\sinh\tau-e^{-\tau}\sinh 1$, we obtain
$$
F(\tau_{200}-1)=\frac{200}{2\pi e}-\epsilon_k,\qquad\epsilon_k=\frac{e^{-\tau_{200}}\sinh 1}{k}\ \ (k=2,3),
\qquad\epsilon_{\mathrm{cusp}}=0.
$$
Here $200/(2\pi e)=11.70996\ldots$. To bound $\epsilon_k$, note that $\sinh\tau<e^\tau/2$. By~\eqref
{eq:tau-ell}, this gives $e^{-\tau_{200}}<1/(2\sinh\tau_{200})=\pi/(200k)$. Hence
$$
0\le\epsilon_k<\frac{\pi\sinh 1}{200\,k^2}\le\frac{\pi\sinh 1}{800}<5\cdot 10^{-3},
$$
and therefore
$$
11.70\le F(\tau_{200}-1)\le\frac{200}{2\pi e}<11.71.
$$

We now choose $r_1$. Since $\Lambda(2)\le e^{\coth 2}\sinh 2<10.24<F(\tau_{200}-1)$ and $\Lambda
(r_1)\to\infty$, there is $r_1\ge 2$ with $\Lambda(r_1)=F(\tau_{200}-1)$. Any such $r_1$ satisfies $e
\sinh r_1\le\Lambda(r_1)=F(\tau_{200}-1)<11.71$, by the lower bound for $\Lambda$. Hence $\sinh r_1
<11.71/e<4.308$, that is,
$$
r_1<\operatorname{arcsinh}(4.308)<2.167 .
$$

It remains to bound the curvature and to prove (2). Now $m=\min(r_1,\tau_{200}-2)\ge2$, so~\eqref
{eq:curv-bound} gives
$$
|K_{\mathrm{int}}+1|\le\tfrac{15}8\,(0.03732)+\tfrac14\,(0.03732)^2<0.0704 .
$$
For part (2), recall that $r_2=r_1+2$, so that $[r_2-2,r_2]=[r_1,r_1+2]$ consists of the interpolation 
interval $[r_2-2,r_2-1]$ and the interval $[r_2-1,r_2]$ of Lemma~\ref{lem:model}(1). The function 
$u$ is a convex combination of $a$ and $b$ on $[r_2-2,r_2-1]$, and equals $b$ on $[r_2-1,r_2]$. 
On $[r_2-2,r_2]$ we have $a\in[1,\coth 2]$ since $r\ge r_1\ge 2$, and $b\in[1,\coth(\tau_{200}-1)]
\subseteq[1,\coth2]$. Hence $1\le u\le\coth2=1+\delta_2$ on $[r_2-2,r_2]$. Since $f(r_2-2)=\sinh
(r_2-2)$ and $f(r)=\sinh(r_2-2)\exp\int_{r_2-2}^ru(r')\,dr'$, integrating these bounds from $r_2-2$ to 
$r$ gives the two bounds for $f(r)$ in (2).
\end{proof}

\begin{remark}\label{rem:model200-margins}
Several of the constants in Lemma~\ref{lem:model200} are stated with very little margin. For instance,
the bound $r_1<2.167$ holds with a margin of about $2\cdot10^{-4}$, the bound $\eta_{200}=0.0704$
exceeds the value $\frac{15}8\delta_2+\frac14\delta_2^2$ that is actually established by about $10^
{-4}$, and the value $F(\tau_{200}-1)$ is determined to within $10^{-2}$. The structure of the argument,
however, is not delicate, although the numbers may suggest otherwise. The qualitative results of this 
paper only require some value of $\ell$ that is large enough, and this is provided by Lemma~\ref{lem:model} 
without any numerical computation. The power-saving bounds of Section~\ref{sec:power-saving} depend 
on the constant $\eta_{200}$, and on the constants $P$ and $c_*$ of Proposition~\ref{prop:numerical-gap}, 
only through the size of the exponents, and they depend on them monotonically. A slightly larger value 
of $\eta_{200}$, say, would only lead to slightly weaker exponents, and would not affect the validity of
any statement.
\end{remark}

\begin{lemma}\label{lem:conformal}
Let $p$ be an elliptic point of order $k$ or a cusp of $Y$, let $U$ be its $\ell$-neighborhood, and let
$\hat U=U\cup\{p\}\subset X$ with the complex structure of $X$. Let $D=\{(r,\phi):r<r_2,\,\phi\in\mathbb 
R/2\pi\mathbb Z\}$ carry the metric $ds_{\mathrm{int}}^2=dr^2+f(r)^2d\phi^2$ of Lemma~\ref{lem:model}. 
Then, there is a biholomorphism $\Phi:D\to\hat U$, where $D$ has the conformal structure of $ds_
{\mathrm{int}}^2$, which on the annulus $\mathcal C'=\{(r,\phi):r_2-1<r<r_2,\,\phi\in\mathbb R/2\pi
\mathbb Z\}$ is the isometry of Lemma~\ref{lem:model}(1) onto the collar $\mathcal C=\{(\tau,\phi):
\tau_\ell-1<\tau<\tau_\ell,\,\phi\in\mathbb R/2\pi\mathbb Z\}$, and which maps $(0,\phi)$ to $p$. 
Consequently, $\Phi_*ds_{\mathrm{int}}^2$ is a $C^3$-metric on $\hat U$, conformal for the complex 
structure of $X$ and equal to $ds_Y^2$ near $\partial\hat U$.
\end{lemma}
\begin{proof}
We let $\mathbb D=\{w\in\mathbb C:\,|w|<1\}$ be the unit disc. We start by constructing a conformal
map $w_D:D\rightarrow\mathbb D$ by setting
$$
w_D(r,\phi)=\exp\Big(\int_{r_2}^{r}\frac{dr'}{f(r')}\Big)e^{i\phi}.
$$
Since $d\log|w_D|=dr/f$ and $\arg w_D=\phi$, we have
$$
ds_{\mathrm{int}}^2=dr^2+f^2d\phi^2=f^2\big((d\log|w_D|)^2+(d\arg w_D)^2\big)=\frac{f^2}{|w_D|^2}\,|
dw_D|^2,
$$
which shows that the map $w_D$ is conformal on $D\setminus\{0\}$ onto $\mathbb D\setminus\{0\}$. 
Near $r=0$, we have $f(r)=\sinh r$, hence $|w_D(r,\phi)|=c_D\tanh(r/2)$ for a constant $c_D>0$. Thus, 
$w_D(0,\phi)=0$ and $w_D$ maps $D$ biholomorphically onto $\mathbb D$. Near $0\in\mathbb D$, 
we have
$$
\frac{f^2}{|w_D|^2}=\frac{\sinh^2r}{c_D^2\tanh^2(r/2)}=\frac{4\cosh^4(r/2)}{c_D^2}=\frac{4}{c_D^2(1-|w|^
2/c_D^2)^2},
$$
which is smooth and positive at $w=0$.

Next we construct a conformal map $w_U:\hat U\rightarrow\mathbb D$ by setting
$$
w_U(\tau,\phi)=\exp\Big(\int_{\tau_\ell}^{\tau}\frac{d\tau'}{F(\tau')}\Big)e^{i\phi}.
$$
As before, we compute $ds_Y^2=F^2/|w_U|^2\,|dw_U|^2$, which shows that the map $w_U$ is conformal 
on $\hat U\setminus\{p\}=U$ onto $\mathbb D\setminus\{0\}$. We now check that $w_U(p)=0$ and that 
$w_U$ is holomorphic at $p$.

Consider first an elliptic point. In the unit disc $\mathbb D$ centered at a lift of $p$, the orbifold coordinate 
$z$ satisfies $|z|=\tanh(\tau/2)$ and $\arg z=\phi/k$ taken modulo $2\pi/k$ (see~\eqref{relA}). Thus, the 
local coordinate around $p\in X$ is given by $\zeta=z^k$. Since $F(\tau)=\frac1k\sinh\tau$, we compute 
as before $|w_U(\tau,\phi)|=c_U\tanh(\tau/2)^k$ for a constant $c_U>0$. Therefore, $|w_U(\tau,\phi)|=
c_U|z|^k$ and $\arg w_U(\tau,\phi)=k\arg z$, so that $w_U(\tau,\phi)=c_U\zeta$.

Now consider a cusp. Conjugate the cusp to $\infty$ with width $h$. In the standard neighborhood of the
cusp $\infty$, the orbifold coordinate $z=x+iy$ satisfies $x=h\phi/2\pi$ and $y=he^{-\tau}$ (see~\eqref
{relB}). Since $F(\tau)=e^\tau/2\pi$, we compute $\log|w_U(\tau,\phi)|=2\pi(e^{-\tau_\ell}-e^{-\tau})=-2\pi
y/h+2\pi e^{-\tau_{\ell}}$ and $\arg w_U(\tau,\phi)=2\pi x/h$. Therefore, $w_U(\tau,\phi)=c_Uq$ with $q=
e^{2\pi iz/h}$ and $c_U>0$ a constant, which is by definition the local coordinate of the cusp $p\in X$.

On the annulus $\mathcal C'$ and letting $\tau=r-r_2+\tau_\ell$, we have $f(r)=F(\tau)$ by Lemma~\ref
{lem:model}(1), so that $\int_{r_2}^{r}dr'/f(r')=\int_{\tau_\ell}^{\tau}d\tau'/F(\tau')$ and thus $w_D=w_U$ 
there. Now define the map $\Phi=w_U^{-1}\circ w_D:D\rightarrow\hat U$ mapping $(0,\phi)$ to $p$. It is 
a biholomorphism from $D$ onto $\hat U$, it is an isometry from the annulus $\mathcal C'$ onto the collar
$\mathcal C$, and the metric $\Phi_*ds_{\mathrm{int}}^2=f^2/|w_U|^2|\,dw_U|^2$ is positive and $C^3$, 
as well as smooth near $p$ by the first step.
\end{proof}

\begin{remark}
Lemma~\ref{lem:conformal} is what justifies the use of the maximum principle for the conformal factor on 
all of $X$ in Theorem~\ref{thm:filling}.
\end{remark}

\subsection{Comparison of metrics}
Recall from the beginning of Section~\ref{sec:filling} that $U=\bigcup_{j=1}^{n_Y}U_j$ is the union of 
the $\ell$-neighborhoods of the elliptic points and the cusps, and that $Y^{\mathrm{th}}=Y\setminus U$ 
is its complement. In words, $Y^{\mathrm{th}}$ is the thick part of $Y$, and $U$ is the thin part of $Y$.

\begin{theorem}\label{thm:filling}
Let $\ell\ge\ell_0$ (or $\ell=200$, with Lemma~\ref{lem:model200}), let $\Gamma$ be $\ell$-separated, 
and let $\eta:=\sup|K_{\mathrm{int}}+1|$ for the interpolating metric ($\eta\le C\ell^{-2}$ by Lemma~\ref
{lem:model}, and $\eta\le0.0704$ for $\ell=200$). Assume $\eta\le\frac12$. Then, the following holds:
\begin{enumerate}
\item 
On all of X 
$$
(1-\eta)\,ds_{\mathrm{int}}^2\le ds_X^2\le(1+\eta)\,ds_{\mathrm{int}}^2
$$
and, in particular, on $Y^{\mathrm{th}}$ where $ds_{\mathrm{int}}^2=ds_Y^2$,
$$
(1-\eta)\,ds_Y^2\le ds_X^2\le(1+\eta)\,ds_Y^2.
$$
\item 
Every $p\in Y^{\mathrm{th}}$ with $d_X(p,U)\ge R$ and $\InjRad_Y(p)\ge (1-\eta)^{-1/2}R$ satisfies 
$\InjRad_X(p)\ge R$.
\item 
We have
$$
\sys(X)\ge\frac{c'}{\cosh D_\ell},\qquad c'=\min\big\{\tfrac14,\tfrac12\theta_Y\big\},\qquad D_\ell=
2(1+\eta)^{1/2}(\log\ell+C)+1 .
$$
\end{enumerate}
\end{theorem}
\begin{proof}
(1) Let $ds_{\mathrm{int}}^2$ be the conformal metric on $X$ equal to $ds_Y^2$ on $Y^{\mathrm{th}}$ 
and to the metric of Lemma~\ref{lem:model} on each $U_j$ ($j=1,\ldots,n_Y$). The two agree on the
collars, and by Lemma~\ref{lem:conformal} this is a $C^3$-metric conformal for the complex structure
of $X$. By Lemma~\ref{lem:model}, or by Lemma~\ref{lem:model200} for $\ell=200$, its curvature lies
in $[-1-\eta,-1+\eta]$, since it equals $-1$ on $Y^{\mathrm{th}}$. Recall that $ds_X^2$ denotes the hyperbolic
metric on $X$, that is, the unique metric of constant curvature $-1$ in the conformal class of $X$, which 
exists since $g_X\ge 2$. Since $ds_{\mathrm{int}}^2$ and $ds_X^2$ are conformal, we may write
$$
ds_{\mathrm{int}}^2=e^{2v}ds_X^2,\qquad\text{so that}\qquad K_{\mathrm{int}}\,e^{2v}=-1+\Delta_Xv,
$$
where $\Delta_X$ is the Laplacian relative to the metric $ds_X^2$, which has been normalized so that
its eigenvalues are non-negative, hence $\Delta_Xv\ge 0$ at a maximum of $v$. At a maximum of $v$ 
we therefore have $K_{\mathrm{int}}e^{2v}\ge -1$, and since $K_{\mathrm{int}}\le -(1-\eta)$, this gives
$e^{2v}\le 1/(1-\eta)$. Similarly, at a minimum of $v$ we have $\Delta_Xv\le 0$, hence $K_{\mathrm{int}}
e^{2v}\le -1$, and since $K_{\mathrm{int}}\ge -(1+\eta)$, this gives $e^{2v}\ge 1/(1+\eta)$. Hence
$$
(1-\eta)\,ds_{\mathrm{int}}^2\le ds_X^2\le (1+\eta)\,ds_{\mathrm{int}}^2
$$
on all of $X$, which gives (1).

(2) Let $p\in Y^{\mathrm{th}}$ with $d_X(p,U)\ge R$ and $\InjRad_Y(p)\ge (1-\eta)^{-1/2}R$, and suppose 
that $\InjRad_X(p)<R$. On the compact hyperbolic surface $X$, the injectivity radius at $p$ is half the 
length of a shortest non-trivial geodesic loop based at $p$. Hence, there is such a loop $\gamma$ of 
$X$-length $\ell_X(\gamma)<2R$.

Every point of $\gamma$ has $X$-distance at most $\frac12\ell_X(\gamma)<R$ from $p$, so $\gamma$ 
lies in the $X$-ball of radius $R$ about $p$. Since $d_X(p,U)\ge R$, this ball is contained in $Y^{\mathrm
{th}}$. On $Y^{\mathrm{th}}$ we have $ds_Y^2\le (1-\eta)^{-1}ds_X^2$ by (1), so the $Y$-length of 
$\gamma$ satisfies
$$
\ell_Y(\gamma)\le (1-\eta)^{-1/2}\ell_X(\gamma)< 2(1-\eta)^{-1/2}R\le 2\,\InjRad_Y(p).
$$
Consequently, every point of $\gamma$ has $Y$-distance less than $\InjRad_Y(p)$ from $p$, so 
$\gamma$ lies in the $Y$-ball of radius $\InjRad_Y(p)$ about $p$. By the definition of $\InjRad_Y$, 
this ball is embedded in $Y$, isometric to the disc $\{z\in\mathbb C:\,|z|<\tanh(\InjRad_Y(p)/2)\}\subset
\mathbb D$, and contains no elliptic point, since an elliptic element fixing a point of the ball would move 
$p$ by less than $2\,\InjRad_Y(p)$. It is therefore a topological disc in $X$, and hence $\gamma$ is 
null-homotopic in $X$. But a non-trivial geodesic loop on a hyperbolic surface is never null-homotopic, 
since its lift to the universal cover $\mathbb H$ would be a closed geodesic loop in $\mathbb H$, which 
does not exist. This contradiction shows that $\InjRad_X(p)\ge R$.

(3) We proceed in three steps. Recall that $c'=\min\{\frac14,\frac12\theta_Y\}$. The bound $c'\le\frac12
\theta_Y$ is used in Step~2 to apply part~(2). The bound $c'\le\frac14$ is a convenient choice, and the 
proof only uses that $2c'<(1-\eta)^{1/2}$, in Step~1, and that $2c'\le 1$ and $c'\le 2$, in Steps~2 and~3. 
Any constant less than $2^{-3/2}$ in place of $\frac14$ would do.

\emph{Step~1. The neighborhoods $N_{c'}(U_j)$ are pairwise disjoint.} Let $i\ne j$. A path in $X$ from
$U_i$ to $U_j$ contains a sub-path in $Y^{\mathrm{th}}$ joining two distinct neighborhoods $U_k$, and
since $\Gamma$ is $\ell$-separated, this sub-path has $Y$-length at least $1$. By part~(1), its $X$-length 
is at least $(1-\eta)^{1/2}$. Hence, $d_X(U_i,U_j)\ge (1-\eta)^{1/2}\ge 2^{-1/2}>2c'$, since $\eta\le\frac12$ 
and $c'\le\frac14$. Therefore, the $c'$-neighborhoods $N_{c'}(U_j)$ of the $U_j$'s in $X$ are pairwise 
disjoint.

\emph{Step~2. Each $N_{c'}(U_j)$ has $X$-diameter at most $D_\ell$, and every point $p$ outside $N_
{c'}(U)=\bigcup_{j=1}^{n_Y}N_{c'}(U_j)$ satisfies $\InjRad_X(p)\ge c'$.} With respect to $ds_{\mathrm
{int}}^2$, the set $U_j$ is a disc of radius $r_2\le\log\ell+C$ by Lemma~\ref{lem:model}(3), and hence 
has diameter at most $2(\log\ell+C)$. By part~(1), $ds_X^2\le (1+\eta)\,ds_{\mathrm{int}}^2$, so the 
$X$-diameter of $U_j$ is at most $2(1+\eta)^{1/2}(\log\ell+C)$, and that of $N_{c'}(U_j)$ is at most this 
plus $2c'\le1$, that is, at most $D_\ell$. Next, let $p$ be a point outside $N_{c'}(U)$. Then, $p\in Y^
{\mathrm{th}}$ and $d_X(p,U)\ge c'$. Moreover, $\InjRad_Y(p)\ge\theta_Y\ge(1-\eta)^{-1/2}c'$, since 
$c'\le\frac12\theta_Y$ and $(1-\eta)^{-1/2}\le2^{1/2}$. Hence, part~(2) follows with $r=c'$ gives 
$\InjRad_X(p)\ge c'$.

\emph{Step~3. Short closed simple geodesics.} Let $\gamma$ be a closed simple geodesic on $X$ 
of length $\ell(\gamma)=L$. If $L\ge c'$, then $L\ge c'/\cosh D_\ell$ and there is nothing to prove, so 
assume $L<c'$. By the collar theorem~\cite[Thm.~4.1.1]{Bus92}, the collar
$$
\mathcal C(\gamma)=\{x\in X:d\,_X(x,\gamma)<w\},\qquad w=\operatorname{arcsinh}\Big(\frac1{\sinh
(L/2)}\Big),
$$
is embedded in $X$. More precisely, in Fermi coordinates $(t,s)$ about the axis of $\gamma$, with 
$t\in(-w,w)$ the signed distance to $\gamma$ and $s\in\mathbb R/L\mathbb Z$ the arc length along 
$\gamma$, the metric on $\mathcal C(\gamma)$ is $dt^2+\cosh^2t\,ds^2$ (see \cite[\S4.1]{Bus92}). 
In particular, for $|t|<w$ the equidistant curve $\{t=\mathrm{constant}\}$ is a closed curve of length 
$L\cosh t$, freely homotopic to $\gamma$.

Let $x\in\mathcal C(\gamma)$ with $d_X(x,\gamma)=|t|$. The equidistant curve through $x$ is a loop 
at $x$ of length $L\cosh t$, and it is not null-homotopic, since it is freely homotopic to the closed
geodesic $\gamma$. Hence, $\InjRad_X(x)\le\frac12L\cosh t$. Now let
$$
T=\operatorname{arccosh}\Big(\frac{c'}L\Big),
$$
which is defined since $c'/L>1$. Since
$$
\cosh w=\sqrt{1+\frac1{\sinh^2(L/2)}}=\coth\frac L2\ge\frac2L\ge\frac{c'}L=\cosh T,
$$
we have $T\le w$, where we used $\coth y\ge1/y$ for $y>0$ and $c'\le2$. Every point $x$ with $d_X
(x,\gamma)\le T$ therefore lies in $\mathcal C(\gamma)$ and satisfies
$$
\InjRad_X(x)\le\tfrac12L\cosh T=\tfrac12c'<c',
$$
and so it lies in $N_{c'}(U)$ by Step~2.

Finally, the set $A_T=\{x:d_X(x,\gamma)\le T\}$ is the image of the annulus $[-T,T]\times\mathbb R/
L\mathbb Z$ in Fermi coordinates, and hence connected. Since $A_T\subseteq N_{c'}(U)$ and the 
sets $N_{c'}(U_j)$ are pairwise disjoint and open by Step~1, $A_T$ lies in a single $N_{c'}(U_j)$. 
Now $A_T$ contains a point $x_0$ of $\gamma$ and the point $x_T$ at distance $T$ from $x_0$ 
along the geodesic orthogonal to $\gamma$, so that $d_X(x_0,x_T)=T$. By Step~2, $T\le D_\ell$. 
Hence, we obtain $c'/L=\cosh T\le\cosh D_\ell$, that is, $L\ge c'/\cosh D_\ell$.
\end{proof}

\subsection{Spectral gap and Benjamini--Schramm convergence}
Let $\lambda_*(Y)$ denote the bottom of the spectrum of $\Delta_Y$ on the orthogonal complement 
of the constant functions in $L^2(Y)$. This includes the continuous spectrum, which begins at $\frac14$.

\begin{proposition}\label{prop:filling-gap}
Under the hypotheses of Theorem~\ref{thm:filling}, let $P=P(\ell)$ be the largest of the optimal Poincar\'e 
constants of the model discs (defined in the proof), and let $\eta=\sup_X|K_{\mathrm{int}}+1|$. Then, we
have
$$
\lambda_1(X)\ge\frac{1}{(1+\eta)\big(\max\{1,P\}/\lambda_*(Y)+P\big)}.
$$
\end{proposition}
\begin{proof}
We write $\mu_X$, $\mu_Y$, and $\mu_{\mathrm{int}}$ for the area forms induced by the metrics $ds_
X^2$, $ds_Y^2$, and $ds_{\mathrm{int}}^2$, respectively. For a function $\psi$ in the Sobolev space 
$H^1(X)$, that is, $\psi\in L^2(X)$ with weak gradient in $L^2(X)$, we consider the Dirichlet energy
\begin{equation}\label{eq:dirichlet}
E(\psi)=\int_X|\nabla_X\psi(x)|_X^2\,\mu_X(x),
\end{equation}
where $\nabla_X$ and $|\cdot|_X$ denote the gradient and the pointwise norm with respect to $ds_
X^2$, respectively. In two dimensions, under a conformal change of metric $e^{2v}ds_X^2$ the 
integrand $|\nabla\psi|^2$ is multiplied by $e^{-2v}$ and the area form by $e^{2v}$. Hence the 
Dirichlet energy~\eqref{eq:dirichlet} is conformally invariant, that is, the integral~\eqref{eq:dirichlet} 
takes the same value if $ds_X^2$ is replaced by $ds_{\mathrm{int}}^2$, or, on $X$ minus finitely 
many points, by $ds_Y^2$, where the gradient, the pointwise norm, and the area form are replaced 
correspondingly by those of the new metric. For a subset $V\subseteq X$ we write $E_V(\psi)$ for 
the integral~\eqref{eq:dirichlet} over $V$, which is conformally invariant in the same way. Lemma
\ref{lem:model} gives one model disc for each elliptic point of each order $k$ and for each cusp. 
For congruence subgroups of $\mathrm{PSL}_2(\mathbb Z)$ only the orders $k=2,3$ occur, and 
for the purposes of this paper these are the only cases of interest.

For such a model disc $D=\{(r,\phi):r<r_2,\,\phi\in\mathbb R/2\pi\mathbb Z\}$, its annulus is given 
by
$$
\mathcal C'=\{(r,\phi):r_2-1<r<r_2,\,\phi\in\mathbb R/2\pi\mathbb Z\}\subset D.
$$
By Lemma~\ref{lem:model}(1), the annulus $\mathcal C'$ is isometric to the collar $\mathcal C=
\{(\tau,\phi):\tau_\ell-1<\tau<\tau_\ell,\,\phi\in\mathbb R/2\pi\mathbb Z\}$ of the corresponding $\ell
$-neighborhood $U$ in $Y$, so that $\mu_{\mathrm{int}}=\mu_Y$ on $\mathcal C'$. We now use 
a Poincar\'e inequality of the form
\begin{equation}\label{eq:poincare}
\int_{D}(\psi(x)-c)^2\,\mu_{\mathrm{int}}(x)\le P_D\Big(\int_{\mathcal C'}(\psi(x)-c)^2\,\mu_{\mathrm
{int}}(x)+E_D(\psi)\Big)
\end{equation}
for all $\psi\in H^1(D)$ and all constants $c$. Here $H^1(D)$ denotes the Sobolev space of functions
in $L^2(D)$ whose weak gradient is also in $L^2(D)$, and $P_D$ denotes the optimal constant, that 
is, the smallest constant for which~\eqref{eq:poincare} holds. In words,~\eqref{eq:poincare} says that
the $L^2$-norm of $\psi-c$ on the whole disc $D$ is controlled by its $L^2$-norm on the annulus
$\mathcal C'$ and the Dirichlet energy of $\psi$ on $D$. For the sake of completeness, let us prove
\eqref{eq:poincare}.

We show that $P_D$ is finite by a standard compactness argument. Since $E_D(\psi-c)=E_D(\psi)$, 
it suffices to prove~\eqref{eq:poincare} for $c=0$. If~\eqref{eq:poincare} failed for every constant 
$P_D$, there would be a sequence of functions $\psi_n\in H^1(D)$ with $\int_D\psi_n(x)^2\,\mu_
{\mathrm{int}}(x)=1$ and $\int_{\mathcal C'}\psi_n(x)^2\,\mu_{\mathrm{int}}(x)+E_D(\psi_n)\to 0$. 
These functions are bounded in $H^1(D)$, and since the embedding $H^1(D)\hookrightarrow L^2
(D)$ is compact by the Rellich--Kondrachov theorem (see~\cite{Cha84}), a subsequence converges 
in $L^2(D)$ to some function $\psi$ with $\int_D\psi(x)^2\,\mu_{\mathrm{int}}(x)=1$. Since $E_D
(\psi_n)\to 0$ and $E_D$ is weakly lower semicontinuous on $H^1(D)$, we have $E_D(\psi)=0$,
so the limit $\psi$ is constant on the connected set $D$. Moreover, since $\int_{\mathcal C'}\psi_
n(x)^2\,\mu_{\mathrm{int}}(x)\to~0$, the limit $\psi$ vanishes on $\mathcal C'$. But $\mathcal C'
\subset D$ and $\psi$ is constant on $D$, so $\psi$ vanishes on all of $D$. Then, we cannot 
have $\int_D\psi(x)^2\,\mu_{\mathrm{int}}(x)=1$, which is a contradiction.

As in the statement, $P=P(\ell)$ denotes the largest of the constants $P_D$ over the finitely many 
model discs, so that~\eqref{eq:poincare} holds with $P$ in place of $P_D$ for every $D$. For $\ell=
200$, the constant $P$ is bounded explicitly in Proposition~\ref{prop:numerical-gap}.

We use the variational characterization of the first non-zero eigenvalue,
$$
\lambda_1(X)=\inf\bigg\{\frac{E(\psi)}{\|\psi\|^2_{L^2(X)}}:\,\psi\in C^\infty(X),\,\psi\ne 0,\,\int_X
\psi(x)\,\mu_X(x)=0\bigg\},
$$
and bound the Rayleigh quotient from below. Let $\psi\in C^\infty(X)$ be non-zero with $\int_X
\psi(x)\,\mu_X(x)=0$, and let $c$ be its mean over $Y$, that is,
$$
c=\frac1{\vol(Y)}\int_Y\psi(x)\,\mu_Y(x),
$$
so that $\psi-c$ is orthogonal to the constants in $L^2(Y)$. By Theorem~\ref{thm:filling}(1), we 
have $\mu_X\le (1+\eta)\,\mu_{\mathrm{int}}$, as measures.

We first note that $\|\psi\|^2_{L^2(X)}\le\|\psi-c\|^2_{L^2(X)}$. Indeed, since $\int_X\psi(x)\,\mu_
X(x)=0$, we have
$$
\|\psi-c\|^2_{L^2(X)}=\|\psi\|^2_{L^2(X)}-2c\int_X\psi(x)\,\mu_X(x)+c^2\vol(X)=\|\psi\|^2_{L^2(X)}+
c^2\vol(X)\ge\|\psi\|^2_{L^2(X)}.
$$
Next, we split $X$ into the thick part $Y^{\mathrm{th}}=Y\setminus U$, on which $\mu_{\mathrm
{int}}=\mu_Y$, and the model discs $U_j$ ($j=1,\ldots,n_Y$), on which we apply~\eqref
{eq:poincare}. The collars $\mathcal C_j\subset U_j$ and $Y\setminus U$ are disjoint subsets 
of $Y$, on which we have $\mu_{\mathrm{int}}=\mu_Y$. Hence, we obtain
\begin{align*}
\|\psi-c\|^2_{L^2(X)}&\le(1+\eta)\int_X(\psi(x)-c)^2\,\mu_{\mathrm{int}}(x) \\
&\le(1+\eta)\bigg[\int_{Y\setminus U}(\psi(x)-c)^2\,\mu_Y(x)+P\sum_{j=1}^{n_Y}\Big(\int_
{\mathcal C_j}(\psi(x)-c)^2\,\mu_Y(x)+E_{U_j}(\psi)\Big)\bigg] \\
&\le(1+\eta)\Big[\max\{1,P\}\,\|\psi-c\|^2_{L^2(Y)}+P\,E(\psi)\Big].
\end{align*}
Since $\psi-c$ is orthogonal to the constants in $L^2(Y)$, we have $\|\psi-c\|^2_{L^2(Y)}\le E
(\psi)/\lambda_*(Y)$, and therefore
$$
\|\psi\|^2_{L^2(X)}\le(1+\eta)\Big[\frac{\max\{1,P\}}{\lambda_*(Y)}+P\Big]E(\psi).
$$
Taking the infimum of the Rayleigh quotient $E(\psi)/\|\psi\|^2_{L^2(X)}$ over $\psi$ gives the
 claim.
\end{proof}

We now explain how the constant $P$ can be computed. Recall from~\eqref{eq:poincare} that
the constant $P$ concerns only the model discs $D$, which replace the $\ell$-neighborhoods 
of the cusps and elliptic points. The thick part $Y^{\mathrm{th}}$ is not involved. There are only 
three model discs to consider, one for each elliptic point of each order $k=2,3$ and one for each 
cusp, since all neighborhoods of the same type are isometric. For each of them, $P_D$ is the 
optimal constant in~\eqref{eq:poincare}, and $P$ is the largest of the three.

To compute $P_D$, note that by its definition and by the reduction to $c=0$ above, we have
$$
\frac1{P_D}=\inf\bigg\{\frac{\int_{\mathcal C'}\psi(x)^2\,\mu_{\mathrm{int}}(x)+E_D(\psi)}{\int_D
\psi(x)^2\,\mu_{\mathrm{int}}(x)}:\,\psi\in H^1(D),\,\psi\ne 0\bigg\}.
$$
The infimum on the right is the smallest eigenvalue $\lambda_{\mathrm{Neu}}$ of the operator
$\Delta_{\mathrm{int}}+\mathbf 1_{\mathcal C'}$ on the disc $D$ with von Neumann condition 
at $\partial D$, where $\Delta_{\mathrm{int}}$ is the Laplacian of $ds_{\mathrm{int}}^2$ with 
non-negative eigenvalues, and $\mathbf 1_{\mathcal C'}$ is the indicator function of the annulus
$\mathcal C'$. Thus $P_D=1/\lambda_{\mathrm{Neu}}$.

The infimum can be computed with radial functions. In the polar coordinates $(r,\phi)$ of the 
metric $ds_{\mathrm{int}}^2=dr^2+f(r)^2d\phi^2$ in $D$, the area form is $\mu_{\mathrm{int}}=
f(r)\,dr\,d\phi$ and $|\nabla\psi|^2=|\partial_r\psi|^2+f^{-2}|\partial_\phi\psi|^2$, so that
$$
E_D(\psi)=\int_0^{2\pi}\int_0^{r_2}\Big(|\partial_r\psi(r,\phi)|^2+\frac{|\partial_\phi\psi(r,\phi)|^2}
{f(r)^2}\Big)f(r)\,dr\,d\phi.
$$
Now decompose $\psi(r,\phi)=\sum_{m\in\mathbb Z}v_m(r)e^{im\phi}$ in Fourier modes. By 
Parseval's identity in $\phi$, the mode $m$ contributes
$$
2\pi\int_0^{r_2}|v_m(r)|^2f(r)\,dr
$$
to $\int_D\psi(r,\phi)^2f(r)\,dr\,d\phi$, the analogous integral from $r_2-1$ to $r_2$ to $\int_
{\mathcal C'}\psi(r,\phi)^2f(r)\,dr\,d\phi$, and
$$
2\pi\int_0^{r_2}\big(|v_m'(r)|^2+m^2f(r)^{-2}|v_m(r)|^2\big)f(r)\,dr\,\ge\,2\pi\int_0^{r_2}\big|
|v_m(r)|'\big|^2f(r)\,dr
$$
to the energy $E_D(\psi)$, where we used $\big||v_m|'\big|\le|v_m'|$. Moreover, $|v_m|$ is 
a real radial function with the same contributions to the two $L^2$-norms. The modes are 
orthogonal, so the numerator and the denominator of the Rayleigh quotient of $\psi$ are 
the sums of the contributions of the modes. Hence, the Rayleigh quotient of $\psi$ is at 
least the smallest of the Rayleigh quotients of the radial functions $|v_m|$. Therefore, the
infimum may be taken over real radial functions, and $\lambda_{\mathrm{Neu}}$ is the 
first eigenvalue of the radial problem
$$
-\frac{1}{f(r)}\,(f(r)\,v'(r))'+\mathbf 1_{(r_2-1,r_2)}\,v(r)=\lambda\,v(r)
$$
for $0\le r\le r_{2}$ with $v'(r_2)=0$. This is the problem we analyze in the next proposition.

\begin{proposition}\label{prop:numerical-gap}
Take $\ell=200$. For each of the three model discs of Lemma~\ref{lem:model200}, namely 
the one for elliptic points of order $k=2$ and $k=3$ and for the cusps, the optimal Poincar\'e 
constant satisfies $P\le 5.24$. Consequently, for every congruence subgroup $\Gamma
\subset\mathrm{PSL}_2(\mathbb Z)$ that is $\ell$-separated with $\ell=200$, in particular 
for $\Gamma(N)$ and $\Gamma_0(N)$ with $N\ge N_{200}$ (see the proofs of Theorem
\ref{thm:modular} for $X(N)$ and $X_0(N)$ in Section~\ref{sec:modular}), the compactified 
curve $X=X_\Gamma$ satisfies
$$
\lambda_1(X)\ge c_*:=0.034 .
$$
\end{proposition}
\begin{proof}
Recall that $r_2=r_1+2$ and let
$$
W=\int_0^{r_2}f(r)\,dr,\qquad W_{\mathcal C'}=\int_{r_2-1}^{r_2}f(r)\,dr .
$$
By the reduction to radial functions as proved above, it suffices to prove~\eqref{eq:poincare}
with $c=0$ and $P_D$ replaced by $5.24$, for real radial functions $\psi(r,\phi)=v(r)$. For 
such functions the three integrals in~\eqref{eq:poincare} are
\begin{align*}
\int_D\psi(r,\phi)^2\,\mu_{\mathrm{int}}&=2\pi\int_0^{r_2}v(r)^2f(r)\,dr,\qquad\int_{\mathcal C'}
\psi(r,\phi)^2\,\mu_{\mathrm{int}}=2\pi\int_{r_2-1}^{r_2}v(r)^2f(r)\,dr, \\
E_D(\psi)&=2\pi\int_0^{r_2}v'(r)^2f(r)\,dr,
\end{align*}
by the formulas in polar coordinates above. After dividing by $2\pi$, it therefore suffices 
to show for real functions $v=v(r)$ with $v\in H^1([0,r_2])$ (that is, $v$ and $v'$ are 
square integrable with respect to $f(r)\,dr$ on $[0,r_2]$) that
$$
\int_0^{r_2}v(r)^2f(r)\,dr\le P\Big(\int_{r_2-1}^{r_2}v(r)^2f(r)\,dr+\int_0^{r_2}v'(r)^2f(r)\,dr
\Big)
$$
with $P=5.24$. Let
$$
G(r)=\sup_{\xi\in[r_2-1,r_2]}\Big|\int_r^\xi\frac{dr'}{f(r')}\Big| .
$$
Let $r\in[0,r_2]$ and $\xi\in[r_2-1,r_2]$. By the fundamental theorem of calculus, $v(r)=
v(\xi)-\int_r^\xi v'(r')\,dr'$. Writing $v'=\big(v'\sqrt f\big)\cdot\big(1/\sqrt f\big)$, the
Cauchy--Schwarz inequality gives
$$
\Big(\int_r^\xi v'(r')\,dr'\Big)^2\le\Big|\int_r^\xi\frac{dr'}{f(r')}\Big|\cdot\Big|\int_r^\xi v'(r')^2
f(r')\,dr'\Big|\le G(r)\int_0^{r_2}v'(r)^2f(r)\,dr.
$$
Combining this with the elementary inequality $(a+b)^2\le(1+t)a^2+(1+t^{-1})b^2$, valid 
for all real $a,b$ and $t>0$, we obtain
$$
v(r)^2\le(1+t)\,v(\xi)^2+(1+t^{-1})\,G(r)\int_0^{r_2}v'(r)^2f(r)\,dr .
$$
Averaging over $\xi\in[r_2-1,r_2]$ against $f(\xi)\,d\xi/W_{\mathcal C'}$ and then integrating 
against $f(r)\,dr$ yields
$$
\int_0^{r_2}v(r)^2f(r)\,dr\le(1+t)\frac{W}{W_{\mathcal C'}}\int_{r_2-1}^{r_2}v(r)^2f(r)\,dr+(1+
t^{-1})J\int_0^{r_2}v'(r)^2f(r)\,dr,\,J:=\int_0^{r_2}f(r)\,G(r)\,dr .
$$
We bound $W/W_{\mathcal C'}$ and $J$ using Lemma~\ref{lem:model200}(2), $f(r)=\sinh r$ 
for $r\in[0,r_1]$, $r_1\in[2,2.167]$ and $\delta_2<0.03732$. All quantities below are evaluated 
from closed forms. We first bound the ratio $W/W_{\mathcal C'}$. We have
$$
W\le(\cosh r_1-1)+\sinh r_1\,\frac{e^{2(1+\delta_2)}-1}{1+\delta_2}\qquad\text{and}\qquad W_
{\mathcal C'}\ge\sinh r_1\,(e^2-e),
$$
so that
$$
\frac W{W_{\mathcal C'}}\le\frac{\tanh(r_1/2)}{e^2-e}+\frac{e^{2(1+\delta_2)}-1}{(1+\delta_2)
(e^2-e)}\le\frac{0.7945}{4.6707}+\frac{6.9617}{4.8450}<1.6070.
$$
Next we bound the integral $J$. For $r\le r_1$, we have
$$
G(r)\le\int_r^{r_1}\frac{dr'}{\sinh r'}+\int_{r_1}^{r_1+2}\frac{dr'}{f(r')}\le\log\coth\frac r2-\log\coth
\frac{r_1}2+\frac{1-e^{-2}}{\sinh r_1}.
$$
We then use the antiderivative
$$
\frac{d}{dr}\Big(\cosh r\,\log\coth\frac r2+\log\sinh r\Big)=\sinh r\,\log\coth\frac r2,
$$
whose value tends to $\log2$ as $r\to0$. This gives
$$
\int_0^{r_1}\sinh r\,\,G(r)\,dr\le2\log\cosh\frac{r_1}2+(1-e^{-2})\tanh\frac{r_1}2\le 0.9976+0.6870.
$$
For $r\in[r_1,r_1+1]$ and $ f(r)\le\sinh r_1\,e^{(1+\delta_2)(r-r_1)}$, we get
$$
G(r)\le\frac{e^{-(r-r_1)}-e^{-2}}{\sinh r_1},
$$
so
$$
\int_{r_1}^{r_1+1}f(r)\,G(r)\,dr\le\int_{r_1}^{r_1+1}\big(e^{\delta_2(r-r_1)}-e^{(r-r_1)-2}\big)\,dr=
\frac{e^{\delta_2}-1}{\delta_2}-(e^{-1}-e^{-2})<0.7864.
$$
For $r\in[r_1+1,r_1+2]$, we have
$$
G(r)\le\int_{r_1+1}^{r_1+2}\frac{dr'}{f(r')}\le\frac{e^{-1}-e^{-2}}{\sinh r_1},
$$
hence
$$
\int_{r_1+1}^{r_1+2}f(r)\,G(r)\,dr\le(e^{-1}-e^{-2})\,\frac{e^{2(1+\delta_2)}-e^{1+\delta_2}}{1+
\delta_2}<1.1523.
$$
Altogether $J<3.6233$. Taking $t=J/(W/W_{\mathcal C'})$ balances the two terms and gives
$$
P\le\frac W{W_{\mathcal C'}}+J<1.6070+3.6233<5.24.
$$
Finally, by Proposition~\ref{prop:filling-gap} with $\eta\le 0.0704$ (Lemma~\ref{lem:model200}(1)) 
and $\lambda_*\ge\frac{975}{4096}$, we arrive at
$$
\lambda_1(X)\ge\frac1{1.0704\,\big(5.24\cdot\frac{4096}{975}+5.24\big)}>\frac1{29.18}>0.034,
$$
which completes the proof of the proposition.
\end{proof}

\begin{proposition}\label{prop:filling-BS}
Under the hypotheses of Theorem~\ref{thm:filling}, we have for every $R>0$ the inequality
$$
\vol_X(\{x\in X:\,\InjRad_X(x)<R\})\le C(\ell,R)\,n_Y+(1+\eta)\,\vol_Y(\{p\in Y^{\mathrm{th}}:\,
\InjRad_Y(p)<2R\})
$$
for a suitable constant $C(\ell,R)>0$.
\end{proposition}
\begin{proof}
By Theorem~\ref{thm:filling}(2), a point $p$ with $\InjRad_X(p)<R$ lies in $U=\bigcup_{j=1}^
{n_Y}U_j$, or within $X$-distance $R$ from $U$, or in the set
$$
\big\{p\in Y^{\mathrm{th}}:\,\InjRad_Y(p)<(1-\eta)^{-1/2}R\big\},
$$
with $(1-\eta)^{-1/2}R\le 2R$ since $\eta\le\frac12$. Each $U_j$ has $X$-area $O(\ell)$, since 
its area with respect to $ds_{\mathrm{int}}^2$ is $O(\ell)$ by Lemma~\ref{lem:model}(3), and 
$\mu_X\le(1+\eta)\,\mu_{\mathrm{int}}$ by Theorem~\ref{thm:filling}(1). Similarly, on $Y^
{\mathrm{th}}$ we have $\mu_X\le(1+\eta)\,\mu_Y$. A point of $Y^{\mathrm{th}}$ within $X
$-distance $R$ from $U$ is within $Y$-distance $2R$ from some $U_j$ (follow a shortest path 
back to the last $U_j$ it leaves), and the $2R$-neighborhood of an $\ell$-neighborhood has 
$Y$-area $O(\ell e^{2R})$.
\end{proof}

\begin{theorem}\label{thm:filling-criterion}
Let $\Gamma_n\subset\mathrm{PSL}_2(\mathbb R)$ be Fuchsian groups of the first kind with
$g_{X_n}\to\infty$. Suppose there are $\ell$ and $\eta$ as in Theorem~\ref{thm:filling} with 
$\eta\le\frac12$, as well as $c_0>0$ and $\theta>0$ such that, for all large $n$, $\Gamma_
n$ is $\ell$-separated, $\theta_{Y_n}\ge\theta$, and $\lambda_*(Y_n)\ge c_0$. Suppose 
moreover that for every $R>0$, we have
$$
n_{Y_n}=o(g_{X_n})\qquad\text{and}\qquad\vol_{Y_n}(\{p\in Y_n^{\mathrm{th}}:\,\InjRad_
{Y_n}(p)<R\})=o(g_{X_n}).
$$
Then, $\{X_n\}$ satisfies \textup{(H1)}, \textup{(H2)}, \textup{(BS)}, and hence $\delta_\Fal(X_
n)=Ag_{X_n}+o(g_{X_n})$.
\end{theorem}
\begin{proof}
Condition~(H2) follows from Theorem~\ref{thm:filling}(3), condition~(H1) follows from Proposition
\ref{prop:filling-gap}, and condition~(BS) follows from Proposition~\ref{prop:filling-BS}, since $\vol
(X_n)=4\pi(g_{X_n}-1)$. Finally, apply Theorem~\ref{thm:main} to conclude the proof.
\end{proof}

\section{The modular curves \texorpdfstring{$X(N)$}{X(N)} and \texorpdfstring{$X_0(N)$}{X0(N)}}
\label{sec:modular}

In this section we apply the results of Section~\ref{sec:filling} to the principal congruence subgroups 
$\Gamma(N)$, to the congruence groups $\Gamma_0(N)$, and to all congruence subgroups 
$\Gamma$ of $\Gamma_0(N)$.

\subsection{Congruence subgroups of $\mathrm{PSL}_2(\mathbb Z)$}
We record the facts used for both families. Let $\Gamma\subset\mathrm{PSL}_2(\mathbb Z)$ 
be a congruence subgroup and let $Y=\Gamma\backslash\mathbb H$. If $\Gamma=\Gamma
(N)$ or $\Gamma=\Gamma_0(N)$, we write $Y=Y(N)$ or $Y=Y_0(N)$, respectively.

\begin{lemma}\label{lem:PSL2Z-facts}
The following statements hold:
\begin{enumerate}
\item 
$\lambda_*(Y)\ge\frac{975}{4096}$.
\item 
Every hyperbolic element of $\Gamma$ has translation length at least $2\operatorname{arccosh}
\frac32$.
\item 
If $\Gamma$ is $\ell$-separated with $\ell\ge 10$, then $\theta_{Y}\ge\frac12$.
\item 
If $p\in Y^{\mathrm{th}}$ has $\InjRad_Y(p)<R$, then $p$ lies in a cusp region bounded by a 
horocycle of length $2\sinh R$, or within distance $R+1$ of an elliptic point, or within distance 
$R+2$ of a closed geodesic of length at most $2R$. Consequently, we have
$$
\vol_Y(\{p\in Y^{\mathrm{th}}:\,\InjRad_Y(p)<R\})=O(e^R)\,n_Y+O(Re^R)\,G_Y(2R),
$$
where we recall that $G_Y(2R)$ is defined in~\eqref{GG2R}.
\end{enumerate}
\end{lemma}
\begin{proof}
(1) The residual spectrum of a congruence subgroup of $\mathrm{SL}_2(\mathbb Z)$ consists of 
the constants, the continuous spectrum is $[\frac14,\infty)$ (see~\cite[Ch.~11]{Iwa2002}), and the 
Maass cusp forms satisfy the bound of~\cite{KS2003}. \\
(2) For every hyperbolic element $\gamma\in\mathrm{SL}_2(\mathbb Z)$, we have $|\mathrm{tr}
(\gamma)|\ge3$, from which the claim follows. \\
(3) Let $p\in Y^{\mathrm{th}}$ and $1\ne\gamma\in\Gamma$. If $\gamma$ is hyperbolic, then 
by (2)
$$
d(\tilde p,\gamma\tilde p)\ge 2\operatorname{arccosh}\tfrac32>1.9.
$$
If $\gamma$ is parabolic, the horocycle through $p$ has length $\lambda\ge\ell$, and
$$
d(\tilde p,\gamma\tilde p)=2\operatorname{arcsinh}(\lambda/2)\ge 2\operatorname{arcsinh}(\ell/2)
\ge 2\operatorname{arcsinh}5>4.6.
$$
If $\gamma$ is elliptic of order $k\in\{2,3\}$ with fixed point $q$, then $d(\tilde p,q)\ge\tau_\ell$ 
and 
$$
d(\tilde p,\gamma\tilde p)=2\operatorname{arcsinh}\Big(\sinh d(\tilde p,q)\,\sin\frac\pi k\Big)\ge 2
\operatorname{arcsinh}\Big(\sinh\tau_\ell\,\sin\frac\pi k\Big)>3.7.
$$
In all three cases we thus have $d(\tilde p,\gamma\tilde p)\ge 1$ for $\ell\ge10$. \\
(4) Let $d(\tilde p,\gamma\tilde p)<2R$. If $\gamma$ is parabolic, the horocycle through $p$ has
length less than $2\sinh R$. If $\gamma$ is elliptic with fixed point $q$, then
$$
\sinh d(\tilde p,q)\,\sin\frac\pi k<\sinh R,
$$
so $d(\tilde p,q)<R+1$. If $\gamma$ is hyperbolic, then 
$$
\sinh\frac{d(\tilde p,\gamma\tilde p)}2=\sinh\frac{\ell(\gamma)}2\,\cosh t,
$$
where $t$ is the distance from $\tilde p$ to the axis of $\gamma$, so by (2)
$$
\cosh t\le\frac{\sinh R}{\sinh(\operatorname{arccosh}\frac32)},
$$
and thus $t<R+2$.

The area bound is obtained as follows: A cusp region bounded by a horocycle of length $\lambda$ 
has area $\lambda$, a ball of radius $R+1$ has area $O(e^R)$, and the $(R+2)$-neighbourhood of 
a closed geodesic of length $\le 2R$ has area $O(Re^R)$.
\end{proof}

\begin{lemma}\label{lem:short-count}
Let $\Gamma=\Gamma_0(N)$ or $\Gamma(N)$. For each $R>0$ the number of $\Gamma$-conjugacy 
classes of hyperbolic elements of translation length at most $R$ is $O_{R,\epsilon}(N^\epsilon)$ for any
$\epsilon>0$.
\end{lemma}
\begin{proof}
For $\Gamma(N)$ there are no such $\Gamma$-conjugacy  classes once $N^2-2>2\cosh(R/2)$, by 
Lemma~\ref{lem:X-systole}. For $\Gamma_0(N)$, a hyperbolic element of translation length at most $R$ 
has trace at most $2\cosh(R/2)$ in absolute value. By \cite[p.~66]{Hux90}, as used in \cite[\S5.3]{JK01}, 
the number $F(T)$ of $\Gamma_0(N)$-conjugacy classes of hyperbolic elements of trace at most $T$ 
satisfies
\begin{equation}\label{eq:huxley}
F(T)=O_\epsilon\big(N^\epsilon\,T^{2+\epsilon}\big).
\end{equation}
With $T=2\cosh(R/2)$ the claim follows.
\end{proof}

\subsection{The curves \texorpdfstring{$X(N)$}{X(N)}}\label{sec:XN}
Let $\Gamma(N)\subset\mathrm{PSL}_2(\mathbb Z)$ be the principal congruence subgroup of level 
$N\ge 7$, so that $X(N)$ has genus $g_{X(N)}\ge 3$. Recall that $\Gamma(N)$ is torsion-free, that 
its index in $\mathrm{PSL}_2(\mathbb Z)$ is
$$
\mu_{\Gamma(N)}=[\mathrm{PSL}_2(\mathbb Z):\Gamma(N)]=\frac{N^3}2\prod_{p\mid N}\big(1-p^{-2}\big),
$$
that it has $\mu_{\Gamma(N)}/N$ cusps, each of width $N$, and that
$$
g_{X(N)}-1=\frac{\mu_{\Gamma(N)}}{12}-\frac{\mu_{\Gamma(N)}}{2N},
$$
see~\cite[Ch.~1]{Shi71}.

\begin{lemma}\label{lem:X-systole}
Every hyperbolic $\gamma\in\Gamma(N)$ has $|\mathrm{tr}\,\gamma|\ge N^2-2$.
\end{lemma}
\begin{proof}
Write $\gamma=1+Nx$ with $x\in M_2(\mathbb Z)$. From
$$
1=\det\gamma=1+N\,\mathrm{tr}\,x+N^2\det x,
$$
we get $\mathrm{tr}\,x=-N\det x$, so that
$$
\mathrm{tr}\,\gamma-2=-N^2\det x.
$$
If $\det x=0$, then $\mathrm{tr}\,\gamma=2$ and $\gamma$ is not hyperbolic. Otherwise $|\mathrm
{tr}\,\gamma|\ge N^2-2$. The same argument applies to the representative $-\gamma$ in $\mathrm
{SL}_2(\mathbb Z)$ if $-\gamma\equiv 1\bmod N$, which can only happen for $N\le 2$.
\end{proof}

\begin{proof}[Proof of Theorem~\ref{thm:modular} for $X(N)$]
We check the hypotheses of Theorem~\ref{thm:filling-criterion} with $\ell=200$. We first have to 
check that the principal congruence subgroups $\Gamma(N)$ are $\ell$-separated if $N$ is large 
enough. We obtain the $\ell$-neighborhood of the cusp $\infty$ by shrinking the horocycle of length 
$N$ at $\mathrm{Im}\,z=1$ inward to the horocycle of length $\ell$ at $\mathrm{Im}\,z=N/\ell$, and 
similarly for the other cusps. Thus, the distance of the $\ell$-neighborhood of the cusp $\infty$ to 
the horocycle of length $N$ equals $\log(N/\ell)$, and so the distance between two cuspidal $\ell
$-neighborhoods is at least $2\log(N/\ell)$. Therefore, if we pick $N\ge\sqrt e\,\ell$, i.\,e., $N\ge 330$, 
the principal congruence subgroups $\Gamma(N)$ become $\ell$-separated. Next, By Lemma~\ref
{lem:PSL2Z-facts}, we have $\theta_{Y(N)}\ge\frac12$ and $\lambda_*\ge\frac{975}{4096}$. Moreover, 
we have $n_{Y(N)}=\mu_{\Gamma(N)}/N=o(g_{X(N)})$. Finally, by Lemma~\ref{lem:X-systole} every 
closed geodesic on $Y(N)$ has length at least
$$
2\operatorname{arccosh}\Big(\frac{N^2-2}2\Big)\longrightarrow\infty,
$$
so that $G_{Y(N)}(2R)=0$ for large $N$. Therefore, Lemma~\ref{lem:PSL2Z-facts}(4) shows that
$$
\vol_{Y(N)}(\{p\in Y(N)^{\mathrm{th}}:\,\InjRad_{Y(N)}(p)<R\})=O(e^R)\,\frac{\mu_{\Gamma(N)}}{N}=
o(g_{X(N)}).
$$
Now Theorem~\ref{thm:filling-criterion} applies to complete the proof of Theorem~\ref{thm:modular} 
for $X(N)$.
\end{proof}

\subsection{The curves \texorpdfstring{$X_0(N)$}{X0(N)}}\label{sec:X0N}
Let $\Gamma=\Gamma_0(N)\subset\mathrm{PSL}_2(\mathbb Z)$. Its index in $\mathrm{PSL}_2
(\mathbb Z)$ is given by
$$
\mu_{\Gamma_0(N)}=[\mathrm{PSL}_2(\mathbb Z):\Gamma_0(N)]=N\prod_{p\mid N}\big(1+p^{-1}
\big).
$$
It has $e_2,e_3\le 2^{\omega(N)}$ elliptic points of order $2$, $3$, respectively, and
$$
c=\sum_{d\mid N}\varphi\big(\gcd(d,N/d)\big)=O_\epsilon\big(N^{1/2+\epsilon}\big)
$$
cusps for any $\epsilon>0$. Its genus is given by
$$
g_{X_0(N)}-1=\frac{\mu_{\Gamma_0(N)}}{12}-\frac{e_2}4-\frac{e_3}3-\frac c2,
$$
see \cite[Ch.~1]{Shi71}. In particular, we observe
$$
g_{X_0(N)}\asymp N\prod_{p\mid N}\big(1+p^{-1}\big)\qquad\text{and}\qquad n_{Y_0(N)}=e_2+
e_3+c=O_\epsilon\big(N^{1/2+\epsilon}\big)=o(g_{X_0(N)}).
$$

\begin{remark}
Throughout, $X_0(N)$ denotes the compact Riemann surface obtained from $Y_0(N)$ by adding the 
cusps and re-uniformizing at the elliptic points, as in~\cite[\S5]{JK2009}. Faltings's delta function is an 
invariant of this Riemann surface. What distinguishes the present approach is not the curve but the 
metrics that are compared. We work with two metrics: The hyperbolic metric $ds_{X_0(N)}^2$ uniformizing 
$X_0(N)$, with respect to which $\delta_\Fal(X_0(N))$ is expressed in Proposition~\ref{prop:JK}, and 
the orbifold metric $ds_{Y_0(N)}^2$ of $Y_0(N)$, for which the arithmetic input is available. Section
\ref{sec:filling} relates the two on each curve separately, so no comparison between curves of different 
levels is needed.
\end{remark}

Represent a point of $\mathbb P^1(\mathbb Q)$ as $x/y$ with $\gcd(x,y)=1$, with $\infty=1/0$, and
set
$$
d(x/y):=\gcd(y,N).
$$
The cusp $x/y$ of $Y_0(N)$ has width $N/\gcd(d^2,N)$, and $d$ is constant on $\Gamma_0(N)$-orbits 
(see~\cite[Ch.~1]{Shi71}). For $\sigma\in\mathrm{SL}_2(\mathbb Z)$ with $\sigma(x/y)=\infty$, the 
denominator of $\sigma(x'/y')$ is $\pm\Delta$, where
$$
\Delta=\Delta(x/y,x'/y'):=xy'-x'y .
$$

\begin{lemma}\label{lem:X0-horoballs}
For each $x/y\in\mathbb P^1(\mathbb Q)$ let $B(x/y)$ be the horoball at $x/y$ of Euclidean diameter
$a(d)/y^2$, where
$$
d=d(x/y)\qquad\text{and}\qquad a(d):=\frac{\gcd(d^2,N)}{\sqrt N}.
$$
For $x/y=\infty$ this is the horoball $\{z\in\mathbb H:\,0\le\mathrm{Re}\,z<1,\,\mathrm{Im}\,z>1/a(N)\}$
with $a(N)=\sqrt N$. Then, we have the following statements:
\begin{enumerate}
\item 
The family $\{B(x/y)\}$ is $\Gamma_0(N)$-invariant and its members have pairwise disjoint interiors.
\item
The horocycle $\partial B(x/y)$ has length exactly $\sqrt N$ in $Y_0(N)$.
\item
No elliptic point of $Y_0(N)$ lies in the interior of any $B(x/y)$.
\end{enumerate}
\end{lemma}
\begin{proof}
A horoball at $p\in\mathbb Q\subset\mathbb R$ of Euclidean diameter $D$ is described by
$$
\Big\{z\in\mathbb H:\Big|z-\Big(p+i\frac D2\Big)\Big|<\frac D2\Big\}=\Big\{z\in\mathbb H:\frac{\mathrm
{Im}\,z}{|z-p|^2}>\frac1D\Big\}.
$$
For $g=\left(\begin{smallmatrix}\alpha&\beta\\\gamma&\delta\end{smallmatrix}\right)\in\mathrm{SL}_2
(\mathbb Z)$ one has
$$
\mathrm{Im}\,gz=\frac{\mathrm{Im}\,z}{|\gamma z+\delta|^2}\qquad\text{and}\qquad gz-gp=\frac{z-p}
{(\gamma z+\delta)(\gamma p+\delta)},
$$
so $g$ maps the horoball at $p$ of diameter $D$ to the horoball at $gp$ of diameter $D/(\gamma p+
\delta)^2$. For $p=x/y$ and $D=a(d)/y^2$ this is $a(d)/y'^2$, where $y'=\gamma x+\delta y$ is the 
denominator of $g(x/y)$ in lowest terms, with the obvious reading when $y'=0$ or $y=0$. If $g\in
\Gamma_0(N)$, then
$$
d(x'/y')=\gcd(y',N)=\gcd(\delta y,N)=\gcd(y,N)=d(x/y),
$$
so $a(d)$ remains unchanged, and the invariance in (1) follows. Moving $x/y$ to $\infty$ by $\sigma$, 
the horoball $B(x/y)$ becomes $\{z\in\mathbb H:\,0\le\mathrm{Re}\,z<N/\gcd(d^2,N),\,\mathrm{Im}\,
z>1/a(d)\}$, so that the stabilizer is generated by $z\mapsto z+N/\gcd(d^2,N)$ and the horocycle has 
length
$$
a(d)\cdot\frac N{\gcd(d^2,N)}=\sqrt N,
$$
which is (2).

For disjointness, two horoballs at $x/y\ne x'/y'$ of diameters $a(d)/y^2$ and $a(d')/y'^2$ have disjoint
interiors if and only if $\Delta^2\ge a(d)a(d')$. This includes the case $x/y=\infty$, where $\Delta=\pm 
y'$. So we must show
$$
\Delta^2\ge\frac{\gcd(d^2,N)\,\gcd(d'^2,N)}N.
$$
Fix $p\mid N$, consider the $p$-adic valuations $\nu=v_p(N)$, and $\alpha=v_p(d)$, $\beta=v_p(d')$.
We may assume $\alpha\le\beta$ and then get
$$
v_p(\Delta)\ge\min\big(v_p(y),v_p(y')\big)\ge\alpha,
$$
while the $p$-adic valuation of the right-hand side is
$$
\min(2\alpha,\nu)+\min(2\beta,\nu)-\nu\le\min(2\alpha,\nu)\le2\alpha .
$$
Since $\Delta$ is a non-zero integer, we have
$$
\Delta^2\ge\prod_{p\mid N}p^{2v_p(\Delta)}\ge\frac{\gcd(d^2,N)\,\gcd(d'^2,N)}N,
$$
which we wanted to show.

For (3), let $\gamma\in\Gamma_0(N)$ be elliptic with fixed point $z$, and let $\sigma(x/y)=\infty$.
The lower-left entry of $\sigma\gamma\sigma^{-1}$ is then
$$
c':=\pm\Delta\big(x/y,\gamma(x/y)\big),
$$
and $|c'|\ge a(d)$ by the inequality just proved, since $\gamma(x/y)\ne x/y$ lies in the same orbit. The 
fixed point of $\sigma\gamma\sigma^{-1}$ thus has imaginary part
$$
\frac{\sqrt{4-\mathrm{tr}^2\gamma}}{2|c'|}\le\frac1{|c'|}\le\frac1{a(d)},
$$
so that $\sigma z\notin\{z\in\mathbb H:\,0\le\mathrm{Re}\,z<N/\gcd(d^2,N),\,\mathrm{Im}\,z>1/a(d)\}$, 
which proves the claim.
\end{proof}

\begin{lemma}\label{lem:X0-elliptic}
Let $r>0$. If $N>128\,e^{2r+4}$, then any two distinct elliptic points of $\Gamma_0(N)$ in $\mathbb H$ 
are at distance at least $r$.
\end{lemma}
\begin{proof}
The elliptic points are the points $z=gw$ with $w\in\{i,\varrho\}$, $\varrho=e^{2\pi i/3}$, and $g\in\mathrm
{SL}_2(\mathbb Z)$ with bottom row $(c,d)$ satisfying $N\mid Q_w(c,d)$, where
$$
Q_i(c,d)=c^2+d^2,\qquad Q_\varrho(c,d)=c^2-cd+d^2.
$$
These are the lower-left entries of $gSg^{-1}$ and $gUg^{-1}$, respectively, where
$$
S=\begin{pmatrix}0&-1\\1&0\end{pmatrix}\,\text{fixes }i,\qquad U=\begin{pmatrix}0&-1\\1&1\end{pmatrix}
\,\text{fixes }\varrho .
$$
Such $(c,d)$ are units modulo every $p\mid N$. Let $z_1=g_1w_1$ and $z_2=g_2w_2$ be two elliptic 
points with $d(z_1,z_2)<r$, and put $g=g_1^{-1}g_2=\big(\begin{smallmatrix}a&b\\c&d\end{smallmatrix}
\big)$. Then, we have $d(w_1,gw_2)<r$. Since $d(i,\varrho)<0.55$, we get
$$
d(i,gi)\le d(i,w_1)+d(w_1,gw_2)+d(w_2,i)<r+1.1,
$$
and hence
$$
\|g\|^2:=a^2+b^2+c^2+d^2=2\cosh d(i,gi)\le2e^{r+2}.
$$
The bottom row of $g_2$ is $(c_1,d_1)g$, so $s=d_1/c_1\bmod N$ is a common root modulo $N$ of
the integer polynomials
$$
Q_{w_1}(1,s)\qquad\text{and}\qquad Q^g_{w_2}(1,s)=Q_{w_2}\big((1,s)g\big).
$$
Hence $N$ divides their resultant. The coefficients of $Q_{w_1}(1,s)$ are at most $1$ in absolute value, 
and those of $Q^g_{w_2}(1,s)$ are at most $M:=2\|g\|^2\le4e^{r+2}$. For quadratics $As^2+Bs+C$ and 
$a's^2+b's+c'$ the resultant is $(Ac'-a'C)^2-(Ab'-a'B)(Bc'-b'C)$, so its absolute value is at most $8M^2
\le 128\,e^{2r+4}$. If the resultant is non-zero, this contradicts $N>128\,e^{2r+4}$. Therefore, it has to 
vanish. Then, the two positive definite primitive forms share a root and are therefore equal. Comparing 
discriminants, which are $-4$ and $-3$, gives $w_1=w_2$ and $Q^g_{w_1}=Q_{w_1}$, so $g$ lies in 
the stabilizer of $w_1$ and $z_1=z_2$.
\end{proof}

\begin{remark}
For an arbitrary geometrically finite Fuchsian group $\Gamma$, the minimal hyperbolic distance $\rho$ 
between two distinct elliptic points is bounded below in~\cite{Fri16} in terms of the systole $\ell_0$ of 
$Y$, namely $\rho\ge\min\{\ell_0/2,\,0.151\ldots\}$, and the term $\ell_0/2$ can be omitted if all elliptic 
points have order greater than two. That bound is uniform over all such groups. Lemma~\ref{lem:X0-elliptic} 
is of a different nature: It uses the arithmetic of $\Gamma_0(N)$ to show that the minimal distance tends 
to infinity with $N$, at an explicit rate, which is what the $\ell$-separation in Section~\ref{sec:filling} requires.
\end{remark}

\begin{proof}[Proof of Theorem~\ref{thm:modular} for $X_0(N)$]
We check the hypotheses of Theorem~\ref{thm:filling-criterion} with $\ell=200$. We first have to 
check that the congruence subgroups $\Gamma_0(N)$ are $\ell$-separated if $N$ is large enough. 
We obtain the $\ell$-neighborhood of the cusp $\infty$ by shrinking the horocycle of Lemma~\ref
{lem:X0-horoballs} of length $\sqrt N$ at $\mathrm{Im}\,z=1/\sqrt N$ inward to the horocycle of 
length $\ell$ at $\mathrm{Im}\,z=1/\ell$, and similarly for the other cusps. Thus, the distance of 
the $\ell$-neighborhood of the cusp $\infty$ to the horocycle of length $\sqrt N$ equals $\log(\sqrt 
N/\ell)$, and so the distance between two cuspidal $\ell$-neighborhoods is at least $2\log(\sqrt 
N/\ell)$. Therefore, if we pick $N\ge e\,\ell^2$, the $\ell$-neighborhoods of the cusps of $\Gamma_
0(N)$ become $\ell$-separated. 

Now, consider the elliptic points of order $k=2,3$ of $Y_0(N)$. By Lemma~\ref{lem:X0-horoballs}(3), 
they are at distance at least $\log(\sqrt N/\ell)$ from the $\ell$-neighborhoods of the cusps. Around 
each elliptic point take a ball of radius $\tau_\ell$. So the $\ell$-neighborhoods of the elliptic points 
are at distance at least one from the $\ell$-neighborhoods of the cusps if $\log(\sqrt N/\ell)\ge\tau_
\ell+1$. Using the inequality
$$
e^{\tau_\ell}=2\sinh\tau_\ell+e^{-\tau_\ell}<\frac{k\ell}\pi+\frac\pi{k\ell}\le\frac{3\ell}\pi+\frac\pi{2\ell}\le
\ell
$$
obtained by recalling~\eqref{eq:tau-ell} and observing that $e^{-\tau}<1/(2\sinh\tau)$ for $\tau>0$, 
we find that the $\ell$-neighborhoods of the cusps and the elliptic points are at distance at least one
if $N\ge e^2\,\ell^4$. Finally, by Lemma~\ref{lem:X0-elliptic} with $r=2\tau_\ell+1$, the $\ell$-neighborhoods
of the elliptic points are embedded and pairwise at distance at least one if $N>128\,e^{4\tau_\ell+6}$.
Therefore, if we pick $N\ge 128\,e^6\,\ell^4$, the congruence subgroups $\Gamma_0(N)$ become
$\ell$-separated, with $\theta_{Y_0(N)}\ge\frac12$ and $\lambda_*\ge\frac{975}{4096}$ by Lemma
\ref{lem:PSL2Z-facts}.

It remains to bound the thin part of $Y_0(N)^{\mathrm{th}}$. By Lemma~\ref{lem:PSL2Z-facts}(4) and
Lemma~\ref{lem:short-count}, its area is
$$
\vol_{Y_0(N)}(\{p\in Y_0(N)^{\mathrm{th}}:\,\InjRad_{Y_0(N)}(p)<R\})=O(e^R)\,n_{Y_0}+O_{R,\epsilon}
(N^\epsilon)=O_{R,\epsilon}\big(N^{1/2+\epsilon}\big)=o(g_{X_0(N)}),
$$
since $n_{Y_0}=o(g_{X_0(N)})$ as noted above. Now Theorem~\ref{thm:filling-criterion} applies to 
complete the proof of Theorem~\ref{thm:modular} for $X_0(N)$.
\end{proof}

\subsection{All congruence subgroups of $\Gamma_0(N)$}\label{sec:subgroups}
The arguments given for $X_0(N)$ use only three features of $\Gamma_0(N)$: the invariant family of
horoballs of Lemma~\ref{lem:X0-horoballs}, the separation of elliptic points, and counts that are small 
compared with the index. All three pass to congruence subgroups of $\Gamma_0(N)$.

\begin{lemma}\label{lem:subgroups-of-Gamma0}
Let $\Gamma\subseteq\Gamma_0(N)$ be a congruence subgroup of index $\mu_\Gamma=[\Gamma_0
(N):\Gamma]$ and let $X$ be the compactification of $Y=\Gamma\backslash\mathbb H$. Then, we have 
the following statements:
\begin{enumerate}
\item 
Every cusp of $Y$ has an embedded horocycle of length at least $\sqrt N$, and these horocycles bound 
pairwise disjoint cuspidal neighbourhoods containing no elliptic point of $Y$.
\item
Every elliptic point of $Y$ is an elliptic point of $Y_0(N)$, so Lemma~\ref{lem:X0-elliptic} applies.
\item 
For large enough $N$, we have with $\mu_{\Gamma_0(N)}=[\mathrm{PSL}_2(\mathbb Z):\Gamma_
0(N)]$ that
$$
n_Y\le\mu_\Gamma\,n_{Y_0(N)}=O_\epsilon\big(\mu_\Gamma N^{1/2+\epsilon}\big)\qquad\text{and}
\qquad g_X\ge\frac{\mu_{\Gamma_0(N)}\mu_\Gamma}{12}-n_Y\ge\frac{N\mu_\Gamma}{13}.
$$
\item 
Every $\Gamma_0(N)$-conjugacy class contains at most $\mu_\Gamma$ conjugacy classes of 
$\Gamma$, and hence
$$
G_Y(R)\le\mu_\Gamma\,G_{Y_0(N)}(R)\le C_\epsilon\,\mu_\Gamma\,N^\epsilon e^{(1+\epsilon)R}
\qquad (R\ge 1).
$$
\end{enumerate}
\end{lemma}
\begin{proof}
(1) The family $\{B(x/y)\}$ of horoballs of Lemma~\ref{lem:X0-horoballs} is $\Gamma_0(N)$-invariant, 
hence $\Gamma$-invariant, with pairwise disjoint interiors and no elliptic point in any interior. For a 
cusp of $Y$, its stabilizer in $\Gamma$ has index at least one in the corresponding stabilizer in 
$\Gamma_0(N)$, so the image of $\partial B(x/y)$ in $Y$ has length at least $\sqrt N$.

(2) This claim is trivially true.

(3) Each cusp and each elliptic point of $Y_0(N)$ has at most $\mu_\Gamma$ preimages in $Y$. The 
genus bound thus follows from the formula
$$
g_X-1=\frac{\mu_{\Gamma_0(N)}\mu_\Gamma}{12}-\frac{e_2}4-\frac{e_3}3-\frac c2
$$
together with $\mu_{\Gamma_0(N)}\ge N$ (with the obvious meaning of $e_2,e_3$, and $c$).

(4) Let $\delta\in\Gamma$. The $\Gamma$-conjugacy classes contained in the $\Gamma_0(N)$-conjugacy 
class of $\delta$ are the classes of $\gamma\delta\gamma^{-1}$ with $\gamma\in\Gamma_0(N)$ and 
$\gamma\delta\gamma^{-1}\in\Gamma$, and the class depends only on the coset $\Gamma\gamma$.
Their number is therefore at most $[\Gamma_0(N):\Gamma]=\mu_\Gamma$. The bound for $G_Y(R)$ 
thus follows from Lemma~\ref{lem:G-explicit}.
\end{proof}

\begin{theorem}\label{thm:subgroups-of-Gamma0}
For every $\eta>0$, there is $N_0\in\mathbb N$ such that for every $N\ge N_0$ and every congruence 
subgroup $\Gamma\subseteq\Gamma_0(N)$ (of any level), we have
$$
\big|\delta_\Fal(X)-A\,g_X\big|\le\eta\,g_X,
$$
where $X$ is the compactification of $Y=\Gamma\backslash\mathbb H$ and has genus $g_X$. In
particular, we have $\delta_\Fal(X)=Ag_X+o(g_X)$ uniformly as $N\to\infty$. This covers the modular 
curves $X_0(N)$, $X_1(N)$, all intermediate curves $X_H(N)$, and $X(N)$.
\end{theorem}
\begin{proof}
With $\ell=200$, Lemma~\ref{lem:subgroups-of-Gamma0}(1),(2) and the argument given in the proof 
of Theorem~\ref{thm:modular} for $X_0(N)$ show that $\Gamma$ is $\ell$-separated for $N\ge N_1$ 
with $N_1\ge 128\,e^6\,\ell^4$, which is independent of $\Gamma$. Lemma~\ref{lem:PSL2Z-facts} gives 
$\theta_{Y}\ge\frac12$ and $\lambda_*(Y)\ge\frac{975}{4096}$. Then, Theorem~\ref{thm:filling}(3) leads 
to $\sys(X)\ge 2\rho_*$ with
$$
\rho_*=\frac1{8\cosh D_{200}}>0,
$$ 
since $\theta_{Y}\ge\frac12$, and Proposition~\ref{prop:numerical-gap} gives $\lambda_1(X)\ge 
0.034$. Both constants are independent of $\Gamma$. 

Let $R\ge\rho_*$, $\epsilon>0$, and $g_0$ be given by Theorem~\ref{thm:uniform} for $\eta>0$, 
$c_0=0.034$, and $\rho_0=\rho_*$, which do not depend on $\Gamma$. By Lemma~\ref
{lem:subgroups-of-Gamma0}(3), we have $g_X\ge N\mu_\Gamma/13\ge N/13$, which is 
at least $g_0$ for $N$ being large enough. It remains to show that $\nu_{X}(R)\le\epsilon$ 
for $N$ being large enough, uniformly in $\Gamma$. Since $\eta_{200}\le 1$, we obatin by 
Proposition~\ref{prop:filling-BS} 
$$
\vol_X(\{x\in X:\InjRad_X(x)<R\})\le C(\ell,R)\,n_Y+2\,\vol_Y(\{p\in Y^{\mathrm{th}}:\InjRad_Y(p)
<2R\}).
$$
By Lemma~\ref{lem:PSL2Z-facts}(4), the last term is $O(e^{2R})\,n_Y+O(Re^{2R})\,G_Y(4R)$. 
By Lemma~\ref{lem:subgroups-of-Gamma0}(3),(4), $n_Y=O(\mu_\Gamma N^{3/4})$ and $G_Y
(4R)=O_R(\mu_\Gamma N^{1/4})$. Hence, we get
$$
\vol_X(\{x\in X:\InjRad_X(x)<R\})\le C_R\,\mu_\Gamma\,N^{3/4}
$$
with $C_R$ independent of $\Gamma$. Since $\vol(X)=4\pi(g_X-1)\ge 2\pi N\mu_\Gamma/13$, 
the factor $\mu_\Gamma$ cancels, and we arrive at
$$
\nu_X(R)\le\frac{13\,C_R}{2\pi}\,N^{-1/4}.
$$
In words, passing to a subgroup of index $\mu_\Gamma$ multiplies the numbers of cusps, 
elliptic points, and short closed geodesics by at most $\mu_\Gamma$, but it also multiplies 
the area by $\mu_\Gamma$, so the proportion of the surface that is thin does not increase. 
Choose $N_0\ge N_1$ such that $\frac{13\,C_R}{2\pi}N_0^{-1/4}\le\epsilon$ and $N_0/13
\ge g_0$. Then, Theorem~\ref{thm:uniform} gives $|\delta_\Fal(X)-Ag_X|\le\eta\,g_X$ for all 
$N\ge N_0$ and all $\Gamma$.
\end{proof}

\begin{remark}
Theorem~\ref{thm:subgroups-of-Gamma0} also gives a proof of $\delta_\Fal(X_0(N))=O(g)$
(see~\cite[Thm.~5.6]{JK2009}). In~\cite{JK2009} the geometric invariants of $X_0(N)$ entering 
the bound are controlled by relating $X_0(N)$ to curves $X_0(N')$ of lower level with $N'\mid 
N$. Here the uniformizing metric of each $X_0(N)$ is compared directly with the orbifold metric 
of $Y_0(N)$ (see Section~\ref{sec:filling}), and the required arithmetic input is used on $Y_0(N)$. 
The error term is improved to a power saving in Theorem~\ref{thm:subgroups-power}.
\end{remark}

\section{Power-savings in the error term}
\label{sec:power-saving}

All bounds in Subsections~\ref{sec:heat}--\ref{sec:I} are explicit in the thin-part fraction $\nu_X(R)$ and the 
cut-offs $T$ and $R$. For the modular curves the thin part can be counted explicitly, which turns $o(g)$ into 
a power-saving. To obtain good exponents we first sharpen the local heat kernel estimate of Lemma~\ref
{lem:HK-local}. There, the Gaussian factor $e^{-r^2/4t}$ was split into two halves and the factor $e^{-t/4}$ 
of~\eqref{eq:DM} was not used. If both are kept, the exponential growth $e^r$ of the number of translates 
is exactly compensated, because
$$
r-\frac t4-\frac r2-\frac{r^2}{4t}=-\frac{(r-t)^2}{4t}\le 0 .
$$

\subsection{A refined local estimate}
Throughout this subsection we assume that $X$ satisfies $\sys(X)\ge 2\rho_0$, and we let $0<\epsilon\le
\frac14$. For $j\ge 0$ and $t>0$, we put
$$
E_\epsilon(j,t):=\frac j2-\frac t4-(1-\epsilon)\frac{j^2}{4t}=\frac{\epsilon t}{4(1-\epsilon)}-(1-\epsilon)\frac{\big
(j-t/(1-\epsilon)\big)^2}{4t}.
$$

\begin{lemma}\label{lem:HK-refined}
There is constant $C=C(\rho_0,\epsilon)>0$ with the following properties:
\begin{enumerate}
\item 
For all $x\in X$ and $t>0$, we have
$$
\HK(t;x)\le C\,t^{-1}\,e^{-\epsilon\rho_0^2/t}\,(1+t)^{3/2}\,e^{\epsilon t/2}.
$$
\item 
Let $T\ge 1$ and $R\ge(\frac12+\epsilon)T+1$. For all $x\in X$ with $\InjRad_X(x)\ge R$ and all $0<t\le T$,
we have
$$
\HK(t;x)\le C\,t^{-1}\,e^{-\epsilon R^2/t}\,(1+R)(1+T)\,\exp\Big(R-\frac T4-(1-\epsilon)\frac{R^2}T+\frac RT\Big).
$$
\end{enumerate}
\end{lemma}
\begin{proof}
Let $R'\ge\rho_0$ with $\InjRad_X(x)\ge R'$, so that $r_\gamma(x)\ge 2R'$ for $\gamma\ne1$. For such $r=
r_\gamma(x)$ we write
$$
\frac{r^2}{4t}=\epsilon\,\frac{r^2}{4t}+(1-\epsilon)\frac{r^2}{4t}\ge\epsilon\frac{R'^2}t+(1-\epsilon)\frac{r^2}{4t}.
$$
From~\eqref{eq:DM}, we get
$$
K_{\mathbb H}(t;r)\le C_0\,t^{-1}\,e^{-\epsilon R'^2/t}\,(1+r)\,\exp\Big(-\frac t4-\frac r2-(1-\epsilon)\frac{r^2}
{4t}\Big).
$$
Group the $\gamma$ according to $j=\lfloor r_\gamma(x)\rfloor\ge\lfloor2R'\rfloor$. By Lemma~\ref{lem:count} 
there are at most $C_{\rho_0}\,e^{j+1}$ of them, and for each of them $(1+r)\exp(-r/2-(1-\epsilon)r^2/(4t))\le
(2+j)\exp(-j/2-(1-\epsilon)j^2/(4t))$. Hence
\begin{equation}\label{eq:HK-refined-sum}
\HK(t;x)\le e\,C_0C_{\rho_0}\,t^{-1}\,e^{-\epsilon R'^2/t}\sum_{j\ge\lfloor2R'\rfloor}(2+j)\,e^{E_\epsilon(j,t)}.
\end{equation}

To prove (1), take $R'=\rho_0$. Since $\epsilon\le\frac14$, the second expression for $E_\epsilon(j,t)$ gives
$E_\epsilon(j,t)\le\epsilon t/2-(j-m)^2/(8t)$ with $m=t/(1-\epsilon)\le 2t$. Therefore, we find
$$
\sum_{j\ge 0}(2+j)\,e^{E_\epsilon(j,t)}\le e^{\epsilon t/2}\sum_{j\ge 0}\big(2+m+|j-m|\big)e^{-(j-m)^2/(8t)}\le 
C\,(1+t)^{3/2}e^{\epsilon t/2}.
$$

To prove (2), take $R'=R$ and put $j_0=\lfloor2R\rfloor>2R-1\ge(1+2\epsilon)T+1$. We then use two
monotonicity properties. First, for fixed $j$, we compute
$$
\frac{\partial E_\epsilon}{\partial t}(j,t)=-\frac14+(1-\epsilon)\frac{j^2}{4t^2}>0\qquad\text{if }t<\sqrt{1-\epsilon}
\,j .
$$
For $j\ge j_0$ and $t\le T$ this holds, because $\sqrt{1-\epsilon}\,j_0>(1-\epsilon)(1+2\epsilon)T\ge T$ for 
$0<\epsilon\le\frac14$. Hence $E_\epsilon(j,t)\le E_\epsilon(j,T)$. Second, the assignment $j\mapsto E_
\epsilon(j,T)$ defines a concave quadratic function with maximum at $T/(1-\epsilon)\le(1+2\epsilon)T\le j_0$, 
so for $j\ge j_0$
$$
E_\epsilon(j,T)\le E_\epsilon(j_0,T)-(1-\epsilon)\frac{(j-j_0)^2}{4T}\le E_\epsilon(2R-1,T)-\frac{(j-j_0)^2}{8T}.
$$
Summing over $j\ge j_0$ gives
$$
\sum_{j\ge j_0}(2+j)\,e^{E_\epsilon(j,t)}\le e^{E_\epsilon(2R-1,T)}\sum_{j\ge 0}(2+j_0+j)\,e^{-j^2/8T}\le C
(1+R)(1+T)\,e^{E_\epsilon(2R-1,T)}.
$$
Finally, inserting
$$
E_\epsilon(2R-1,T)=R-\frac12-\frac T4-(1-\epsilon)\frac{(2R-1)^2}{4T}\le R-\frac T4-(1-\epsilon)\frac{R^2}
T+\frac RT
$$
into~\eqref{eq:HK-refined-sum} gives claim (2).
\end{proof}

\subsection{A quantitative form of Theorem~\ref{thm:main}}
\begin{theorem}\label{thm:quantitative}
Let $X$ be a compact hyperbolic surface of genus $g_X\ge 2$ with $\lambda_1(X)\ge c_0$ and $\sys(X)\ge
2\rho_0$. Let
$$
c_1=\min\Big\{c_0,\frac14\Big\},\qquad 0<\epsilon\le\frac14,\qquad\kappa=\frac12+\sqrt{c_1}+2\epsilon.
$$
Then, there are constants $T_0>0$ and $C>0$, depending only on $c_0$, $\rho_0$, and $\epsilon$, such 
that for every $T\ge T_0$, we have
$$
\big|\delta_\Fal(X)-A\,g_X\big|\le C\big(g_X\,T^3\big(e^{\epsilon T}\,\nu_X(\kappa T)+e^{-(c_1-3\epsilon)T}
\big)+T+\log g_X\big).
$$
\end{theorem}
\begin{proof}
Put $R=\kappa T$ and let $T_0=\max\{2\rho_0,\frac1\epsilon\}$. For $T\ge T_0$, we then have $R=\kappa 
T\ge\frac12 T_0\ge\rho_0$, as well as 
$$
R=\kappa T\ge\Big(\frac12+2\epsilon\Big)T\ge\Big(\frac12+\epsilon\Big)T+\epsilon T_0\ge\Big(\frac12+
\epsilon\Big)T+1, 
$$
since $T_0\ge\frac1\epsilon$. Thus, the hypotheses on $R$ in Lemma~\ref{lem:HK-refined} are satisfied. 
In the exponent of the exponential function in Lemma~\ref{lem:HK-refined}(2), we then have with $R=
\kappa T$
$$
R-\frac T4-(1-\epsilon)\frac{R^2}T+\frac RT=-T\Big(\Big(\kappa-\frac12\Big)^2-\epsilon\kappa^2\Big)+
\kappa\le-(c_1-3\epsilon)\,T+\kappa ,
$$
since $(\kappa-\frac12)^2\ge c_1$ and $\kappa^2\le 3$. Integrating the inequality for $\HK(t;x)$ in Lemma
\ref{lem:HK-refined}(2) over the set $\{x\in X:\InjRad_X(x)\ge R\}$ and the one in Lemma~\ref{lem:HK-refined}(1) 
over its complement, we obtain for $0<t\le T$
\begin{equation}\label{eq:HTrK-refined}
\HTrK(t)\le C\,\vol(X)\,t^{-1}\Big(e^{-\epsilon R^2/t}(1+T)^2e^{-(c_1-3\epsilon)T}+e^{-\epsilon\rho_0^2/t}(1+
T)^{3/2}e^{\epsilon T/2}\,\nu_X(R)\Big).
\end{equation}
Since $t^{-1}e^{-\epsilon a/t}\le1/(e\epsilon a)$ and $\int_0^\infty t^{-2}e^{-\epsilon a/t}\,dt=1/(\epsilon a)$ 
for $a>0$, and $R\ge\rho_0$, inequality~\eqref{eq:HTrK-refined} gives
$$
\int_0^T\HTrK(t)\,dt+\int_0^T\HTrK(t)\,\frac{dt}t\le C\,g_X\,T^3\big(e^{-(c_1-3\epsilon)T}+e^{\epsilon T}
\nu_X(R)\big).
$$
We now argue as in the proofs of Propositions~\ref{prop:cX} and~\ref{prop:logZ}, with the above bound in 
place of Corollary~\ref{cor:HTrK-small} on $(0,T]$ and Lemma~\ref{lem:HTrK-large} on $[T,\infty)$ to
obtain
$$
|c_X|+|\log Z_X'(1)|\le C\big(T+\log T+g_X\,T^3\big(e^{-(c_1-3\epsilon)T}+e^{\epsilon T}\nu_X(R)\big)+
g_X\,e^{-c_1(T-1)}\big).
$$
Proposition~\ref{prop:I} with $R\ge\rho_0$ gives
$$
I(X)\le\frac{2g_X}{\pi c_0}\Big(\frac1{\sinh^2(R/2)}+C\nu_X(R)\Big)\le Cg_X\big(e^{-c_1T}+\nu_X(R)\big),
$$
because $R=\kappa T\ge c_1T$. Inserting these bounds into Proposition~\ref{prop:JK}(2) and using 
$C(g_X)=Ag_X+O(\log g_X)$ completes the proof of the theorem.
\end{proof}

\subsection{Counting the thin part}
\begin{lemma}\label{lem:thin-compact}
Let $\Gamma\subset\mathrm{PSL}_2(\mathbb Z)$ be $\ell$-separated with $\ell$ fixed as in Theorem
\ref{thm:filling} and let $\eta$ be as there. Put $Y=\Gamma\backslash\mathbb H$ with compactification
$X$ and $\beta=(1-\eta)^{-1/2}$. Then, we have for $R\ge 1$
$$
\vol_X(\{x\in X:\InjRad_X(x)<R\})\le C\big(e^{\beta R}n_Y+Re^{\beta R}\,G_Y(2\beta R)\big),
$$
with $C$ depending only on $\ell$. For $\ell=200$, we have $\beta\le 1.0372$.
\end{lemma}
\begin{proof}
From the proof of Proposition of~\ref{prop:filling-BS} by working with the quantity $(1-\eta)^{-1/2}R=
\beta R$ instead of using the estimate $(1-\eta)^{-1/2}R<2R$, we get
$$
\vol_X(\{x\in X:\,\InjRad_X(x)<R\})\le C(\ell)\,e^{\beta R}\,n_Y+(1+\eta)\,\vol_Y(\{p\in Y^{\mathrm{th}}:\,
\InjRad_Y(p)<\beta R\})
$$
for a suitable constant $C(\ell)>0$. Now the first part of the claim follows immediately from Lemma~\ref
{lem:PSL2Z-facts}(4).

With regard to the second part, we note that for $\ell=200$, Lemma~\ref{lem:model200} gives $\eta\le
0.0704$, so that $\beta\le(0.9296)^{-1/2}<1.0372$.
\end{proof}

\begin{lemma}\label{lem:G-explicit}
For every $\epsilon>0$, there is $C_\epsilon$ such that
$$
G_{Y_0(N)}(R)\le C_\epsilon N^\epsilon e^{(1+\epsilon)R}
$$
for all $N\in\mathbb N$ and $R\ge 1$.
\end{lemma}
\begin{proof}
A hyperbolic conjugacy class of translation length at most $R$ has trace at most $2\cosh(R/2/2)\le 
2e^{R/2}$. Using~\eqref{eq:huxley} with $T=2e^{R/2}$ gives
$$
G_{Y_0(N)}(R)\le F\big(2e^{R/2}\big)=O_\epsilon\big(N^\epsilon e^{(1+\epsilon/2)R}\big),
$$
which proves the claim.
\end{proof}

\subsection{The power-saving theorem}
By Theorem~\ref{thm:filling} and Proposition~\ref{prop:numerical-gap}, for $N$ being large enough,
the compactified curves $X=X(N)$ and $X=X_0(N)$ satisfy $\lambda_1(X)\ge c_*$ and $\sys(X)\ge 
2\rho_*$ for constants $c_*>0$ and $\rho_*>0$ being independent of $N$. Put $c_1=\min\{c_*,\frac14\}$, 
let $\beta$ be as in Lemma~\ref{lem:thin-compact} for $\ell=200$, and put
$$
\kappa_0:=\frac12+\sqrt{c_1}.
$$

\begin{theorem}\label{thm:power-saving}
For every $\epsilon>0$ and $N$ being large enough, we have
$$
\delta_\Fal(X(N))=A\,g_{X(N)}+O_\epsilon\Big(g_{X(N)}^{1-\frac{c_1}{3(\beta\kappa_0+c_1)}+\epsilon}
\Big)\quad\text{and}\quad\delta_\Fal(X_0(N))=A\,g_{X_0(N)}+O_\epsilon\Big(g_{X_0(N)}^{1-\frac{c_1}
{3\beta\kappa_0+c_1}+\epsilon}\Big).
$$
\end{theorem}
\begin{proof}
Fix $\epsilon'>0$ sufficiently small, let $\kappa=\kappa_0+2\epsilon'$ be as in Theorem~\ref{thm:quantitative}
with $\epsilon'$ in place of $\epsilon$, and put $R=\kappa T$.

We first treat the modular curve $X(N)$. In this case, we have
$$
g_{X(N)}\asymp N^3\prod_{p\mid N}\big(1-p^{-2}\big),\qquad n_{Y(N)}=\frac{\mu_{\Gamma(N)}}N\asymp
\frac{g_{X(N)}}N .
$$
By Lemma~\ref{lem:X-systole} every closed geodesic of $Y(N)$ has length at least $2\operatorname
{arccosh}((N^2-2)/2)\ge 4\log N-2$, so that $G_{Y(N)}(2\beta R)=0$ as long as $\beta R\le 2\log N-1$. 
Now take
$$
T=\frac{\log N}{\beta\kappa+c_1},\qquad\text{so that}\qquad\beta R=\frac{\beta\kappa}{\beta\kappa+
c_1}\log N<\log N .
$$
Lemma~\ref{lem:thin-compact} then gives $\nu_{X(N)}(R)\le Ce^{\beta R}/N=Ce^{-c_1T}$. If we now choose 
$N$ large enough (depending on $\epsilon'$), we have $T\ge T_0$ and Theorem~\ref{thm:quantitative} 
provides an error term of the form
$$
O\big(g_{X(N)}\,T^3\big(e^{\epsilon' T}\,\nu_{X(N)}(R)+e^{-(c_1-3\epsilon')T}\big)+T+\log g_{X(N)}\big)=
O\big(g_{X(N)}\,(\log N)^3N^{-(c_1-3\epsilon')/(\beta\kappa+c_1)}\big).
$$
Since $N\gg g_{X(N)}^{1/3}$ and $\epsilon'$ is arbitrary, this leads to the error term $O_\epsilon\big
(g_{X(N)}^{1-c_1/(3(\beta\kappa_0+c_1))+\epsilon}\big)$.

We next treat the modular curve $X_0(N)$. In this case, we have for $N$ being large enough
$$
N/13\le g_{X_0(N)}\le N^{1+\epsilon'},\qquad n_{Y_0(N)}=O_{\epsilon'}(N^{1/2+\epsilon'}).
$$
By Lemma~\ref{lem:G-explicit} we have $R\,e^{\beta R}G_{Y_0(N)}(2\beta R)=O_{\epsilon'}(N^{\epsilon'}
R\,e^{(3+2\epsilon')\beta R})$ and thus obtain from Lemma~\ref{lem:thin-compact} 
$$
\nu_{X_0(N)}(R)\le C_{\epsilon'}\big(N^{-1/2+\epsilon'}e^{\beta R}+N^{-1+\epsilon'}R\,e^{(3+2\epsilon')
\beta R}\big).
$$
Now take
$$
T=\frac{\log N}{3\beta\kappa+c_1},\qquad\text{so that}\qquad N^{-1}e^{3\beta R}=N^{-c_1/(3\beta\kappa+
c_1)}=e^{-c_1T}.
$$
For the first term we have the bound 
$$
N^{-1/2+\epsilon'}e^{\beta R}=N^{-1/2+\epsilon'+\beta\kappa/(3\beta\kappa+c_1)}\le N^{-1/2+\epsilon'+
1/3}=N^{-1/6+\epsilon'}.
$$
Hence, we get $\nu_{X_0(N)}(R)\le C_{\epsilon'}\,N^{O(\epsilon')}\log N\,e^{-c_1T}=C_{\epsilon'}\,N^{O
(\epsilon')}e^{-c_1T}$. If we now choose $N$ large enough (depending on $\epsilon'$), we have $T\ge 
T_0$ and Theorem~\ref{thm:quantitative} provides an error term of the form
$$
O\big(g_{X_0(N)}\,T^3\big(e^{\epsilon' T}\,\nu_{X_0(N)}(R)+e^{-(c_1-3\epsilon')T}\big)+T+\log g_{X_0(N)}
\big)=O_{\epsilon'}\big(g_{X_0(N)}\,N^{-c_1/(3\beta\kappa+c_1)+O(\epsilon')}\big).
$$
Since $N\ge g_{X_0(N)}^{1-\epsilon'}$ and $\epsilon'$ is arbitrary, this leads to the error term $O_\epsilon
\big(g_{X_0(N)}^{1-c_1/(3\beta\kappa_0+c_1)+\epsilon}\big)$.
\end{proof}

\begin{corollary}\label{cor:explicit-exponents}
For every $\epsilon>0$ and $N$ being large enough, we have
$$
\delta_\Fal(X(N))=A\,g_{X(N)}+O_\epsilon\big(g_{X(N)}^{1-1/66+\epsilon}\big)\qquad\text{and}\qquad\delta_
\Fal(X_0(N))=A\,g_{X_0(N)}+O_\epsilon\big(g_{X_0(N)}^{1-1/64+\epsilon}\big).
$$
\end{corollary}
\begin{proof}
Recall from Proposition~\ref{prop:numerical-gap} that $c_*=0.034$ and from Lemma~\ref{lem:thin-compact}
that $\beta\le1.0372$. Thus, we obtain $c_1=0.034$, $\kappa_0=\frac12+\sqrt{0.034}<0.68440$ and $\beta
\kappa_0<0.70986$. With regard to $X(N)$, we then have the estimate
$$
\frac{c_1}{3(\beta\kappa_0+c_1)}>\frac{0.034}{3\cdot 0.74386}>0.01523>\frac1{66},
$$
and with regard to $X_0(N)$, we get
$$
\frac{c_1}{3\beta\kappa_0+c_1}>\frac{0.034}{2.16358}>0.01571>\frac1{64}. 
$$
This proves the claim.
\end{proof}

\begin{remark}
The energy term alone satisfies much better bounds than those of Corollary~\ref{cor:explicit-exponents}.
Namely, Proposition~\ref{prop:I} with $R=\frac13\log N$ gives
$$
I(X(N))=O\big(g^{8/9}\big),
$$
and with $R=\frac15\log N$, Lemmas~\ref{lem:thin-compact} and~\ref{lem:G-explicit}, it gives
$$
I(X_0(N))=O_\epsilon\big(g^{4/5+\epsilon}\big).
$$
\end{remark}

\begin{theorem}\label{thm:subgroups-power}
For every $\epsilon>0$ and $N$ being large enough, we have for every congruence subgroup 
$\Gamma\subseteq\Gamma_0(N)$ (of any level)
$$
\delta_\Fal(X)=A\,g_X+O_\epsilon\big(g_X\,N^{-1/64+\epsilon}\big),
$$
where $X$ is the compactification of $Y=\Gamma\backslash\mathbb H$ and has genus $g_X$.
\end{theorem}
\begin{proof}
By the proof of Theorem~\ref{thm:subgroups-of-Gamma0}, for $N\ge N_1$ every such $\Gamma$ is
$\ell$-separated with $\ell=200$, and $\lambda_1(X)\ge 0.034$ as well as $\sys(X)\ge 2\rho_*$, both 
constants being independent of $\Gamma$. Hence, Theorem~\ref{thm:quantitative} applies to $X$ 
with $c_0=0.034$ and $\rho_0=\rho_*$, so that $c_1=\min\{c_0,\frac14\}=0.034$. Now, fix $\epsilon'>0$
sufficiently small, let $\kappa=\kappa_0+2\epsilon'$ with $\kappa_0=\frac12+\sqrt{c_1}$ as above, 
and put $R=\kappa T$.

It remains to bound the thin part $\nu_X(R)$ uniformly in $\Gamma$. From Lemma~\ref{lem:thin-compact}, 
we recall
$$
\vol_X(\{x\in X:\InjRad_X(x)<R\})\le C\big(e^{\beta R}\,n_Y+Re^{\beta R}\,G_Y(2\beta R)\big),
$$
where $C$ depends only on $\ell=200$. By Lemma~\ref{lem:subgroups-of-Gamma0}(3),(4) and
Lemma~\ref{lem:G-explicit}, the number of cusps and elliptic points and the number of short closed 
geodesics are at most $\mu_\Gamma=[\Gamma_0(N):\Gamma]$ times the corresponding numbers 
for $Y_0(N)$, more precisely,
$$
n_Y\le C_{\epsilon'}\,\mu_\Gamma\,N^{1/2+\epsilon'},\qquad G_Y(2\beta R)\le C_{\epsilon'}\,\mu_
\Gamma\,N^{\epsilon'}e^{2(1+\epsilon')\beta R}.
$$
Therefore, we obtain
$$
\vol_X(\{x\in X:\InjRad_X(x)<R\})\le C_{\epsilon'}\,\mu_\Gamma\big(N^{1/2+\epsilon'}e^{\beta R}+
N^{\epsilon'}R\,e^{(3+2\epsilon')\beta R}\big).
$$
On the other hand, Lemma~\ref{lem:subgroups-of-Gamma0}(3) gives $\vol(X)=4\pi(g_X-1)\ge 2\pi 
g_X\ge 2\pi N\mu_\Gamma/13$. Thus, division by $\vol(X)$ yields after canceling the factor $\mu_
\Gamma$ the upper bound
\begin{equation}\label{eq:thin-subgroups}
\nu_X(R)\le C_{\epsilon'}\big(N^{-1/2+\epsilon'}e^{\beta R}+N^{-1+\epsilon'}R\,e^{(3+2\epsilon')\beta 
R}\big),
\end{equation}
with $C_{\epsilon'}$ being independent of $\Gamma$. This is the bound for $X_0(N)$ in the proof of
Theorem~\ref{thm:power-saving}, which corresponds to the case $\mu_\Gamma=1$. We now choose 
$T$ as for $X_0(N)$, namely
$$
T=\frac{\log N}{3\beta\kappa+c_1},\qquad\text{so that}\qquad N^{-1}e^{3\beta R}=N^{-c_1/(3\beta
\kappa+c_1)}=e^{-c_1T}.
$$ 
We next estimate the two summands in~\eqref{eq:thin-subgroups}. For the second summand, the two 
inequalities $e^{2\epsilon'\beta R}\le N^{2\epsilon'/3}\le N^{\epsilon'}$ and $R\le
\log N$ give
$$
N^{-1+\epsilon'}R\,e^{(3+2\epsilon')\beta R}=N^{\epsilon'}R\,e^{2\epsilon'\beta R}\cdot N^{-1}e^{3\beta 
R}\le N^{2\epsilon'}\log N\,e^{-c_1T}.
$$
For the first summand, we use $e^{\beta R}\le N^{1/3}$, which gives $N^{-1/2+\epsilon'}e^{\beta R}\le 
N^{-1/6+\epsilon'}$. Since $c_1\le\frac14$ and $3\beta\kappa\ge\frac32$, we have
$$
\frac{c_1}{3\beta\kappa+c_1}\le\frac{1/4}{7/4}=\frac17<\frac16,
$$
so that $N^{-1/6}\le N^{-c_1/(3\beta\kappa+c_1)}=e^{-c_1T}$. Hence $N^{-1/2+\epsilon'}e^{\beta R}
\le N^{\epsilon'}e^{-c_1T}$. Altogether, we get
\begin{equation}\label{eq:sub-thin2}
\nu_X(R)\le 2\,C_{\epsilon'}\,N^{2\epsilon'}\log N\,e^{-c_1T}=2\,C_{\epsilon'}\,N^{2\epsilon'}\log N\,N^
{-c_1/(3\beta\kappa+c_1)}.
\end{equation}
If we now choose $N$ large enough (depending on $\epsilon'$), we have $T\ge T_0$ and Theorem
\ref{thm:quantitative} provides an error term of the form
\begin{align*}
&O\big(g_X\,T^3\big(e^{\epsilon' T}\,\nu_X(R)+e^{-(c_1-3\epsilon')T}\big)+T+\log g_X\big) \\[1mm]
\qquad&=O_{\epsilon'}
\big(g_X(\log N)^4N^{-c_1/(3\beta\kappa+c_1)+3\epsilon'}+g_X(\log N)^3N^{-c_1/(3\beta\kappa+c_1)
+3\epsilon'}+T+\log g_X\big).
\end{align*}
It remains to choose $\epsilon'$ and to deal with the terms $T+\log g_X$. As $\epsilon'\to 0$, we
have $\kappa\to\kappa_0$, and hence
$$
\frac{c_1}{3\beta\kappa+c_1}\longrightarrow\frac{c_1}{3\beta\kappa_0+c_1}>0.01571>\frac1{64},
$$
by the proof of Corollary~\ref{cor:explicit-exponents}. Now, let $\epsilon>0$ be given and fix $0<
\epsilon'\le\frac14$, depending only on $\epsilon$, so small that
$$
\frac{c_1}{3\beta\kappa+c_1}-3\epsilon'\ge\frac1{64}-\frac\epsilon2.
$$
For $N$ being large enough, we then have $(\log N)^4\le N^{\epsilon/2}$, so that the first two 
summands in the above error term are bounded by $O\big(g_X\,N^{-1/64+\epsilon}\big)$.

The sum $T+\log g_X$ in the above error term is bounded by the same quantity. Indeed, since 
$-\frac1{64}+\epsilon>-\frac12$ and $N\le13\,g_X$, we have
$$
g_X\,N^{-1/64+\epsilon}\ge g_X\,N^{-1/2}\ge g_X(13\,g_X)^{-1/2}=13^{-1/2}g_X^{1/2}.
$$
On the other hand, using $T\le\log N\le\log(13\,g_X)\le 2(13 g_X)^{1/2}$, we get
$$
T+\log g_X\le 2\log(13\,g_X)\le 4\,(13\,g_X)^{1/2}=52\cdot 13^{-1/2}g_X^{1/2}\le 52\,g_X\,N^{-1/64+
\epsilon}.
$$
Using these two bounds, we arrive at the error term
$$
O_\epsilon\big(g_X\,N^{-1/64+\epsilon}\big)
$$
for $N$ being large enough, which proves the claim.
\end{proof}

\subsection{Weil--Petersson random surfaces}\label{sec: W-P random surfaces}
The quantitative Benjamini--Schramm estimate of~\cite{Monk2022} makes the Weil--Petersson case 
quantitative as well. The notation $O_{\mathbb P}$ is as in Subsection~\ref{sec:random-intro}.

\begin{theorem}\label{thm:WP-rate}
Let $X_g$ be a Weil--Petersson random surface of genus $g$. For $0<\delta\le\frac18$ and $0<\epsilon
\le\frac14$ satisfying $c_1:=\frac14-\delta>3\epsilon$, put $\kappa=\frac12+\sqrt{c_1}+2\epsilon$ and
$$
\sigma_{\rm WP}(\delta,\epsilon):=\frac{c_1-3\epsilon}{3\kappa+c_1-2\epsilon}.
$$
Then, we have
$$
\delta_\Fal(X_g)=A\,g+O_{\mathbb P}\big(g^{1-\sigma_{\rm WP}(\delta,\epsilon)}(\log g)^{5}\big),
$$
and furthermore, for $\epsilon'>0$ being small enough,
$$
\delta_\Fal(X_g)=A\,g+O_{\mathbb P}\big(g^{1-1/13+\epsilon'}\big)\qquad\text{and}\qquad I(X_g)=
O_{\mathbb P}\big(g^{3/4}(\log g)^2\big).
$$
\end{theorem}
\begin{proof}
Fix $\epsilon'>0$ and $\eta\in(0,1)$. Choose $0<\delta\le\frac18$, $0<\epsilon\le\frac14$  with $\sigma_
{\rm WP}(\delta,\epsilon)\ge\frac1{13}-\frac{\epsilon'}2$. We will use three events. With regard to the first 
event, we have by~\cite{HMT25, AM26b} (see also~\cite[Thm.~1]{WX22, AM26a} for intermediate steps 
towards the optimal spectral gap) that
$$
\mathbb P\big(\lambda_1(X_g)\ge\tfrac14-\delta\big)\to 1;
$$
we put $c_0=c_1=\frac14-\delta\ge\frac18$. For the second event, by~\cite[Thm.~4.2]{Mir2013}, as quoted
in~\cite[Thm.~1]{Monk2022}, there is $C>0$ such that
$$
\mathbb P\big(\sys(X_g)\le 2\rho\big)\le C\rho^2
$$
for all large $g$ and all small $\rho$; we choose $\rho_0=\rho_0(\eta)$ with $C\rho_0^2\le\eta/6$. Finally, 
with $\kappa=\frac12+\sqrt{c_1}+2\epsilon$ (as above and in Theorem~\ref{thm:quantitative}), we  put
$$
T=\frac{\log g}{3\kappa+c_1-2\epsilon},\qquad R=\kappa T,\qquad M=e^{2R}(\log g)^2.
$$
For the third event, we have by~\cite[Thm.~2]{Monk2022} with probability
$$
1-O\Big(\frac{Re^{2R}}M\Big)=1-O\Big(\frac1{\log g}\Big)
$$
that $\vol_{X_g}(\{x\in X_g:\InjRad_{X_g}(x)<R\})\le e^RM=e^{3R}(\log g)^2$, and hence with the same 
probability
$$
\nu_{X_g}(R)\le C\,\frac{e^{3\kappa T}(\log g)^2}g=C(\log g)^2e^{-c_1T}.
$$
For large $g$ all three events hold with probability at least $1-\eta/3$. On their intersection, Theorem~\ref
{thm:quantitative} with $c_0=\frac14-\delta$ and $\rho_0=\rho_0(\eta)$ now provides an error term of the 
form
\begin{align*}
O\big(g\,T^3\big(e^{\epsilon T}\,\nu_{X_g}(R)+e^{-(c_1-3\epsilon)T}\big)+T+\log g\big)&=O_\eta\big(g\,(\log 
g)^5e^{-(c_1-3\epsilon)T}\big) \\
&=O_\eta\big(g^{1-\sigma_{\rm WP}(\delta,\epsilon)}(\log g)^5\big),
\end{align*}
where we have used $e^{-(c_1-3\epsilon)T}=g^{-\sigma_{\rm WP}}$. On the intersection of the three events 
under consideration this gives
$$
\delta_\Fal(X_g)=A\,g+O_\eta\big(g^{1-\sigma_{\rm WP}(\delta,\epsilon)}(\log g)^5\big).
$$
Taking into account that $\sigma_{\rm WP}(\delta,\epsilon)\to\frac{1/4}{3+1/4}=\frac1{13}$ as $\delta,\epsilon
\to 0$, we conclude that
$$
\delta_\Fal(X_g)=A\,g+O_\eta\big(g^{1-1/13+\epsilon'}\big)
$$
by taking $\delta,\epsilon$ small enough.

With regard to the energy $I(X_g)$, take $R=\frac14\log g$ and $M=R^2e^{2R}$ in~\cite[Thm.~2]{Monk2022}. 
With probability $1-O(1/R)=1-O(1/\log g)$, we then have $\vol_{X_g}(\{x\in X_g:\InjRad_{X_g}(x)<R\})\le Me^R=
R^2e^{3R}$, and hence after dividing by $\vol(X_g)=4\pi(g-1)\ge2\pi g$, we get
$$
\nu_{X_g}(R)\le\frac{R^2e^{3R}}{2\pi g}=\frac1{32\pi}g^{-1/4}(\log g)^2.
$$
On the intersection with the first two events, Proposition~\ref{prop:I} gives
$$
I(X_g)\le\frac{2g}{\pi c_0}\Big(\frac1{\sinh^2(R/2)}+C_{\rho_0}g^{-1/4}(\log g)^2\Big)\le C_{\eta}\,g^{3/4}
(\log g)^2.
$$
This proves the second claim.
\end{proof}

\begin{remark}
The exponent $\frac1{13}$ arises from balancing the spectral tail $e^{-c_1T}$ in Theorem~\ref{thm:quantitative} 
against the thin part, which by~\cite[Thm.~2]{Monk2022} is at most of size $e^{3\kappa T}/g$, up to logarithmic
factors. In the Weil--Petersson model the spectral input is optimal, since $c_1\to\frac14$ and hence $\kappa
\to 1$. The constants in Theorem~\ref{thm:WP-rate} depend on $\eta$ through $\rho_0=\rho_0(\eta)$, because 
the constants of Theorem~\ref{thm:quantitative} depend on $\rho_0$, and for every fixed $\rho_0>0$, the 
probability that $\sys(X_g)<2\rho_0$ tends to a positive limit as $g\to\infty$ by~\cite{MP2019}; see Subsections
\ref{sec:random-intro} and~\ref{sec:random}. This is why the statement is formulated in probability $O_{\mathbb 
P}$. Since $\epsilon'>0$ is arbitrary, the second claim nevertheless gives $\delta_\Fal(X_g)=A\,g+O\big(g^{1-
\frac1{13}+\epsilon'}\big)$ with probability tending to one. For random covers of a fixed surface, the same 
argument would require uniform bounds on the expected number of closed lifts of short geodesics, including 
non-primitive ones, of length up to a multiple of $\log n$. Such bounds are available for primitive elements by 
\cite[Thm.~1.11]{MNP}, but not for non-primitive ones.
\end{remark}

\begin{remark}\label{rem:best-exponent}
The exponents in Theorems~\ref{thm:power-saving},~\ref{thm:subgroups-power}, and~\ref{thm:WP-rate}  
depend on three quantities: the decay rate $c_1=\min\{c_0,\frac14\}$ of the spectral tail, the constant $\kappa_
0=\frac12+\sqrt{c_1}$, and the exponential growth rate of the thin part in $R$, which is $\beta$ for $X(N)$, 
$3\beta$ for $X_0(N)$ and its congruence subgroups, and $3$ in the Weil--Petersson model. Because of the 
factor $e^{-t/4}$ in the heat kernel on $\mathbb H$, the method cannot give $c_1>\frac14$. With the optimal 
values $c_1=\frac14$ and $\kappa_0=1$, and with $\beta\to 1$ as $\ell\to\infty$, the argument would give the 
power-savings $\frac1{15}$ for $X(N)$ and $\frac1{13}$ for $X_0(N)$, the latter being the Weil--Petersson 
exponent. For the modular curves, the bottleneck is the spectral-gap constant $c_*=0.034$ obtained after
reuniformization; the Poincar\'e bound $P\le 5.24$ of Proposition~\ref{prop:numerical-gap} exceeds the true 
value, which is about $2.1$, by a factor of roughly $2.5$. Going beyond these exponents would require 
exploiting cancellation between the three terms in~\eqref{eq:intro-exact}, rather than bounding each of them 
separately.
\end{remark}

\subsection{Brooks--Makover random surfaces}

Recall from~\eqref{GG2R} that $G_X(R)$ is the number of closed geodesics on $X=\Gamma\backslash
\mathbb H$ of length at most $R$, including non-primitive ones. For the Brooks--Makover surfaces $S_n
^C$, the number $G_{S_n^C}(R)$ depends on the underlying graph $(G_n,\mathcal O)$, so it is a random 
variable with respect to the probability measure $\mathbb P_n$ of Subsection~\ref{sec:random-intro}. For 
an event $\mathcal G_n$, the expected value $\mathbb E_n[G_{S_n^C}(R)\,\mathbbm 1_{\mathcal G_n}]$ 
is, heuristically, the average number of closed geodesics of length at most $R$ on the surfaces in $\mathcal 
G_n$.

Our theorem below is a power-saving estimate for Faltings's delta function in the Brooks--Makover model. It 
assumes a bound of the form
$$
\mathbb E_n[G_{S_n^C}(R)\,\mathbbm 1_{\mathcal G_n}]\le K_0R^ae^{\gamma R}
$$
for suitable constants $K_0$, $a$, and $\gamma$, and for $R$ up to a multiple of $\log n$. The motivation for
this bound comes from viewing $S_n^O$ as a random cover of the modular surface. By \cite[Proposition~3.8]
{SW26}, each primitive closed geodesic on the modular surface lifts, on average and to leading order as $n\to
\infty$, to exactly one closed geodesic of the same length on $S_n^O$. Hence, the expected number of closed 
geodesics of length at most $R$ on $S_n^O$ agrees, to leading order, with the number of closed geodesics of 
length at most $R$ on the modular surface. By the prime geodesic theorem, the number of closed geodesics of 
length at most $R$ on the modular surface grows like $e^R/R$. This suggests that the bound holds with $a=
-1$ and $\gamma=1$ with a constant $K_0$ depending, heuristically, on the Huber constant of $\mathrm{PSL}_
2(\mathbb Z)$ (see \cite{FJK11, Avd2021}). For our purposes, we can assume a weaker bound, namely with any 
constants $K_0\ge 1$, $a\ge 0$, $\gamma\ge 1$, and for $R$ up to $\theta\log n$ with some $\theta>\frac8{8
\gamma+1}$. The larger $\gamma$ is, the weaker the assumption, and the smaller the resulting power-saving 
$\frac1{8\gamma+1}$. The optimal bound is with $\gamma=1$, so then the power-saving would be $\frac19$.

\begin{theorem}\label{thm: BM rate}
Let $\{S_n^C\}$ be a Brooks--Makover sequence of compact hyperbolic surfaces of genus $g_n\ge 2$, as
constructed in~\cite{BM04}. Assume further that there is a sequence of events $\{\mathcal G_n\}$ with
$\mathbb P_n(\mathcal G_n)\to~1$ as $n\to\infty$ and constants $K_0\ge 1$, $a\ge 0$, $\gamma\ge 1$, 
$\theta>\frac8{8\gamma+1}$, and $R_0\ge 1$ such that for all large $n$ and all $R\in[R_0,\theta\log n]$, 
we have $\mathbb E_n[G_{S_n^C}(R)\,\mathbbm 1_{\mathcal G_n}]\le K_0R^ae^{\gamma R}$. Then, for 
every $\epsilon'>0$, we have
$$
\delta_\Fal(S_n^C)=A\,g_n+O_{\mathbb P_n}\big(g_n^{1-\frac1{8\gamma+1}+\epsilon'}\big).
$$
\end{theorem}
\begin{proof}
Since the claim for a given $\epsilon'$ implies the claim for every larger $\epsilon'$, we may assume that 
$0<\epsilon'<\frac1{8\gamma+1}$.

We begin with the systole and the genus. Let $\rho_0>0$ be as in~\cite[Theorem~2.2(c)]{BM04}, so that 
$\mathbb P_n(\sys(S_n^C)\ge 2\rho_0)\to 1$. Moreover, in the Brooks--Makover random model, $g_n\ge 
n/4+1$ with probability tending to one (see~\cite{BM04}). Let $\mathcal G_n'$ be the event
$$
\mathcal G_n':=\mathcal G_n\cap\big\{\sys(S_n^C)\ge 2\rho_0\big\}\cap\big\{g_n\ge\tfrac n4+1\big\},
$$
so that $\mathbb P_n(\mathcal G_n')\to 1$ as $n\to\infty$. On the other hand, the upper bound $g_n\le
(n+1)/2\le n$ holds always. Indeed, the cusped surface $S_n^O$ is glued from $2n$ ideal triangles, each 
of area $\pi$, so by the Gauss--Bonnet theorem its Euler characteristic is $-n$, that is, $2-2g_n-c_n=-n$, 
where $c_n\ge 1$ is the number of its cusps. Hence, on $\mathcal G_n'$, we have
\begin{equation}\label{eq:BM-genus}
\frac n4\le g_n\le n,\qquad\vol(S_n^C)=4\pi(g_n-1)\ge\pi n .
\end{equation}

Next, we refine the upper bound~\eqref{eq:upperBoundNU} of Lemma~\ref{lem: upper bound NU} for a
single surface. Let $X=\Gamma\backslash\mathbb H$ be a compact hyperbolic surface with $\sys(X)\ge
2\rho_0$, and let $R'\ge\rho_0$. The proof of Lemma~\ref{lem: upper bound NU} gives the inequality
\begin{equation}\label{eq:thin-lemma22}
\vol(X)\,\nu_X(R')\le\sum_{\substack{[\gamma]:\ \gamma\in\Gamma,\ \gamma\ \mathrm{hyp.}\\ \ell
(\gamma)<2R'}}2\ell(\gamma)\sqrt{\frac{\sinh^2R'}{\sinh^2(\ell(\gamma)/2)}-1},
\end{equation}
where the sum runs over all conjugacy classes of hyperbolic elements $\gamma\in\Gamma$ with $\ell
(\gamma)<2R'$. We bound each summand. Since $\ell(\gamma)\ge\sys(X)\ge 2\rho_0$, we have
$$
\sinh(\ell(\gamma)/2)=\frac{e^{\ell(\gamma)/2}}2(1-e^{-\ell(\gamma)})\ge\frac{e^{\ell(\gamma)/2}}2(1-e^
{-2\rho_0}),
$$
and furthermore we note $\sinh R'\le e^{R'}/2$. Hence, we get
$$
2\ell(\gamma)\sqrt{\frac{\sinh^2R'}{\sinh^2(\ell(\gamma)/2)}-1}\le\frac{2\ell(\gamma)\sinh R'}{\sinh(\ell
(\gamma)/2)}\le c_{\rho_0}\,\ell(\gamma)\,e^{R'-\ell(\gamma)/2},\qquad\text{where}\quad c_{\rho_0}:=
\frac2{1-e^{-2\rho_0}}.
$$
We now group the summands in~\eqref{eq:thin-lemma22} according to the integer $j:=\lfloor\ell(\gamma)
\rfloor$. Since $\ell(\gamma)<2R'$, we have $j\in\{0,\ldots,J\}$ with $J:=\lceil2R'\rceil-1$. For a conjugacy
class $[\gamma]$ with $\lfloor\ell(\gamma)\rfloor=j$, we have $\ell(\gamma)e^{-\ell(\gamma)/2}\le(j+1)
e^{-j/2}$, and by the definition~\eqref{GG2R} of the function $G_X$, the number of such conjugacy 
classes is at most $G_X(j+1)$. Therefore, we obtain
\begin{equation}\label{eq:thin-refined}
\vol(X)\,\nu_X(R')\le c_{\rho_0}\,e^{R'}\sum_{j=0}^J(j+1)\,e^{-j/2}\,G_X(j+1).
\end{equation}

Let us now return to the Brooks--Makover surfaces. We apply~\eqref{eq:thin-refined} with $X=S_n^
C$ for the event $\mathcal G_n'$, where we recall $\vol(S_n^C)\ge\pi n$ from~\eqref{eq:BM-genus}. 
Multiplying by $\mathbbm 1_{\mathcal G_n'}\le\mathbbm 1_{\mathcal G_n}$ and taking expectation 
values, we get
\begin{equation}\label{eq:BM-expect1}
\pi n\,\mathbb E_n\big[\nu_{S_n^C}(R')\,\mathbbm 1_{\mathcal G_n'}\big]\le c_{\rho_0}\,e^{R'}\sum_
{j=0}^J(j+1)\,e^{-j/2}\,\mathbb E_n\big[G_{S_n^C}(j+1)\,\mathbbm 1_{\mathcal G_n}\big].
\end{equation}
We now bound the expectations on the right-hand side of~\eqref{eq:BM-expect1} by means of the
hypothesis of the theorem. To this end, we split the sum over $j\in\{0,\ldots,J\}$ into two portions:
the indices $j$ with $j+1\ge R_0$, for which we apply the hypothesis with $R=j+1$, and the indices 
$j$ with $j+1<R_0$, for which we use that $G_{S_n^C}$ is non-decreasing and apply the hypothesis 
with $R=R_0$. For these applications to be admissible, the arguments $j+1$ in the first portion, as 
well as $R_0$, must lie in the interval $[R_0,\theta\log n]$. We therefore assume that $n$ is large
enough so that $R_0\le\theta\log n$ and so that $R'\ge\rho_0$ satisfies $2R'+1\le\theta\log n$. 
Since $J+1=\lceil2R'\rceil\le 2R'+1$, we then have
$$
j+1\le J+1\le 2R'+1\le\theta\log n\qquad\text{for all }j\in\{0,\ldots,J\}.
$$
For the first portion, where $j+1\ge R_0$, the hypothesis gives
$$
\mathbb E_n\big[G_{S_n^C}(j+1)\,\mathbbm 1_{\mathcal G_n}\big]\le K_0(j+1)^ae^{\gamma(j+1)}.
$$
For the second portion, where $j+1<R_0$, the hypothesis cannot be applied directly, since $j+1$ lies 
outside the interval $[R_0,\theta\log n]$. For these $j$, we use that $G_{S_n^C}$ is non-decreasing,
so that $G_{S_n^C}(j+1)\le G_{S_n^C}(R_0)$, and the hypothesis applied at $R_0$ gives $\mathbb 
E_n\big[G_{S_n^C}\,(j+1)\mathbbm 1_{\mathcal G_n}\big]\le K_0R_0^ae^{\gamma R_0}$. Putting 
$K_1:=K_0R_0^ae^{\gamma R_0}$ and using $K_0\le K_1$, as well as $(j+1)^ae^{\gamma(j+1)}
\ge 1$, we obtain in both cases
$$
\mathbb E_n\big[G_{S_n^C}(j+1)\,\mathbbm 1_{\mathcal G_n}\big]\le K_1\,(j+1)^ae^{\gamma(j+1)}.
$$
Inserting this into~\eqref{eq:BM-expect1}, we are left with the sum
\begin{align*}
\sum_{j=0}^J(j+1)^{a+1}e^{\gamma(j+1)-j/2}&=e^\gamma\sum_{j=0}^J(j+1)^{a+1}e^{(\gamma-\frac12)j}
\le e^\gamma(J+1)^{a+1}\sum_{j=0}^Je^{(\gamma-\frac12)j} \\
&\le\frac{e^\gamma}{1-e^{-(\gamma-\frac12)}}\,(J+1)^{a+1}e^{(\gamma-\frac12)J},
\end{align*}
where we observe that $\gamma-\frac12>0$. Since $J+1\le 2R'+1$, we have $e^{R'}\,e^{(\gamma-
\frac12)J}\le e^{2\gamma R'}$, and thus obtain
\begin{equation}\label{eq:exp bound}
\mathbb E_n\big[\nu_{S_n^C}(R')\,\mathbbm 1_{\mathcal G_n'}\big]\le c_{\rho_0}K_2\,\frac{(2R'+1)^
{a+1}e^{2\gamma R'}}{\pi n},\qquad\text{where}\quad K_2:=\frac{K_1e^\gamma}{1-e^{-(\gamma-
\frac12)}},
\end{equation}
assuming that $n$ is so large that $R'\ge\rho_0$ satisfies $2R'+1\le\theta\log n$. Here, the constant 
$K_2$ depends only on $K_0$, $a$, $\gamma$, and $R_0$.

We now choose the parameters. For $\xi\in(0,\frac14)$ and $\epsilon\in(0,\frac14]$, we put
$$
c_1:=\frac14-\xi,\qquad\kappa:=\frac12+\sqrt{c_1}+2\epsilon,\qquad D:=2\gamma\kappa+c_1-2
\epsilon,\qquad\sigma:=\frac{c_1-3\epsilon}D.
$$
As $(\xi,\epsilon)\to(0,0)$, we have $c_1\to\frac14$ and $\kappa\to 1$, hence
$$
\sigma\longrightarrow\frac{1/4}{2\gamma+1/4}=\frac1{8\gamma+1}\qquad\text{and}\qquad\frac{2
\kappa}D\longrightarrow\frac2{2\gamma+1/4}=\frac8{8\gamma+1}<\theta.
$$
We can therefore fix $\xi$ and $\epsilon$, depending only on $\gamma$, $\theta$, and $\epsilon'$, 
so small that
\begin{equation}\label{eq:params}
c_1-3\epsilon>0,\qquad\sigma\ge\frac1{8\gamma+1}-\frac{\epsilon'}2,\qquad\frac{2\kappa}D<\theta .
\end{equation}
With these choices, we take
$$
T=T_n:=\frac{\log n}D\qquad\text{and}\qquad R'=R_n:=\kappa T_n .
$$
Then, we have $e^{DT_n}=n$, and since $D-(c_1-3\epsilon)=2\gamma\kappa+\epsilon$, we find
\begin{equation}\label{eq:BM-exponents}
e^{-(c_1-3\epsilon)T_n}=n^{-\sigma}\qquad\text{and}\qquad e^{(2\gamma\kappa+\epsilon)T_n}=
n^{1-\sigma}.
\end{equation}
Moreover, since $\gamma\ge 1$ and $\kappa\ge\frac12$, we have $D\ge 2\gamma\kappa\ge 1$, 
so that $T_n\le\log n$. By the third condition in~\eqref{eq:params}, we have $2R_n+1=\frac{2\kappa}
D\log n+1\le\theta\log n$ for $n$ being large enough, and also $R_n\ge\rho_0$ for $n$ being large
enough. Thus, the bound~\eqref{eq:exp bound} applies with $R'=R_n$.

Now, fix $\eta\in(0,1)$. In the sequel, ``$n$ being large enough'' then means for all $n\ge n_\eta$, 
where $n_\eta$ depends only on the constants stated in the theorem, as well as  on $\rho_0$, 
$\epsilon'$, and on $\eta$; this is exactly what the definition of $O_{\mathbb P_n}$ allows.

We now add the spectral gap. By~\cite[Theorem~1.1]{SW26}, the surfaces $S_n^C$, which are 
random Belyi surfaces, have a nearly optimal spectral gap; in particular, we have $\mathbb P_n
(\lambda_1(S_n^C)\ge\frac14-\xi)\to1$ as $n\to\infty$. Thus, let
$$
\mathcal G_n^{''}:=\mathcal G_n'\cap\big\{\lambda_1(S_n^C)\ge\tfrac14-\xi\big\}.
$$
Then, we have $\mathbb P_n(\mathcal G_n^{''})\to 1$ as $n\to\infty$, and hence $\mathbb P_n
(\mathcal G_n^{''})\ge1-\frac\eta4$ for $n$ being large enough. We put
$$
M_n:=\frac4\eta\,c_{\rho_0}K_2\,\frac{(2R_n+1)^{a+1}e^{2\gamma R_n}}{\pi n},
$$
which is a deterministic number. By Markov's inequality, the inequality $\mathbbm 1_{\mathcal 
G_n^{''}}\le\mathbbm 1_{\mathcal G_n'}$, and~\eqref{eq:exp bound}, we obtain
$$
\mathbb P_n\big(\mathcal G_n^{''}\cap\{\nu_{S_n^C}(R_n)>M_n\}\big)\le\frac{\mathbb E_n\big
[\nu_{S_n^C}(R_n)\,\mathbbm 1_{\mathcal G_n'}\big]}{M_n}\le\frac\eta4.
$$
Hence, the event
$$
\mathcal G_n^*:=\mathcal G_n^{''}\cap\big\{\nu_{S_n^C}(R_n)\le M_n\big\}
$$
satisfies $\mathbb P_n(\mathcal G_n^*)\ge 1-\frac\eta2\ge 1-\eta$ for $n$ being large enough,
since its complement is contained in $(\mathcal G_n^{''})^c\cup\big(\mathcal G_n^{''}\cap\{\nu_
{S_n^C}(R_n)>M_n\}\big)$, and each of these two events has probability at most $\frac\eta4$. 
It remains to prove the claimed bound for the event $\mathcal G_n^*$.

For the event $\mathcal G_n^*$, we have $\lambda_1(S_n^C)\ge\frac14-\xi=c_1$ and $\sys(S_
n^C)\ge2\rho_0$. Theorem~\ref{thm:quantitative} with $c_0=c_1$ and $\rho_0$ as above now
provides for $n$ being large enough an error term of the form
$$
O\big(g_n\,T_n^3\big(e^{\epsilon T_n}\nu_{S_n^C}(R_n)+e^{-(c_1-3\epsilon)T_n}\big)+T_n+\log 
g_n\big).
$$
We bound the summands of the above error term using $g_n\le n$ from~\eqref{eq:BM-genus}, 
$T_n\le\log n$, and the formulas from~\eqref{eq:BM-exponents}. For the first term, we use $\nu_
{S_n^C}(R_n)\le M_n$, $e^{2\gamma R_n}=e^{2\gamma\kappa T_n}$, and $2R_n+1\le\theta
\log n$, which give for the first summand
$$
g_n\,T_n^3e^{\epsilon T_n}\nu_{S_n^C}(R_n)\le\frac{4c_{\rho_0}K_2}{\pi\eta}\cdot\frac{g_n}n
\cdot T_n^3\,(2R_n+1)^{a+1}e^{(2\gamma\kappa+\epsilon)T_n}\le\frac{4c_{\rho_0}K_2\,\theta^
{a+1}}{\pi\eta}\,(\log n)^{a+4}\,n^{1-\sigma}.
$$
The second summand satisfies
$$
g_n\,T_n^3e^{-(c_1-3\epsilon)T_n}\le n\,(\log n)^3\,n^{-\sigma}=(\log n)^3\,n^{1-\sigma}.
$$
Finally, since $\sigma<1$, we have $T_n+\log g_n\le2\log n\le n^{1-\sigma}$ for $n$ being large
enough. Since $\log n\ge 1$ for $n\ge 3$, we altogether obtain for the error term in question for  
the event $\mathcal G_n^*$
$$
O\big(C(\eta)\,(\log n)^{a+4}\,n^{1-\sigma}\big),\qquad\text{where}\quad C(\eta):=\frac{4c_{\rho_
0}K_2\,\theta^{a+1}}{\pi\eta}+2.
$$

It remains to express this bound in terms of $g_n$. For $n$ being large enough, we have $(\log 
n)^{a+4}\le n^{\epsilon'/2}$, and by~\eqref{eq:params}, we have
$$
1-\sigma+\frac{\epsilon'}2\le1-\frac1{8\gamma+1}+\epsilon'=:x .
$$
Since $0<x\le1$ by our assumption on $\epsilon'$, and since $n\le 4g_n$ for the event $\mathcal 
G_n^{''}$ by~\eqref{eq:BM-genus}, we have $n^x\le 4^xg_n^x\le 4g_n^x$. Hence, for the event 
$\mathcal G_n^*$, we obtain
$$
\delta_\Fal(S_n^C)=A\,g_n+O\big(C(\eta)\,n^x\big)=A\,g_n+O\big(C(\eta)\,g_n^{1-\frac1{8\gamma
+1}+\epsilon'}\big)
$$
for $n$ being large enough. Since $\mathbb P_n(\mathcal G_n^*)\ge 1-\eta$ for $n$ being large 
enough, and $\eta\in(0,1)$ was arbitrary, this proves the claim.
\end{proof}

\subsection*{Acknowledgments}
We thank Peter Sarnak for posing the question of the asymptotic behaviour of Faltings's delta function in 
large genus to the second named author (J.K.) when they met at ICM 2026,  and more generally for his 
interest in the behavior of Arakelov invariants of hyperbolic Riemann surfaces of large genus. See, in 
particular, his addendum on an archimedean McKay law to the lecture~\cite{Sar25}.

\end{document}